\documentclass[reqno, 11pt, letterpaper ]{amsart}

\allowdisplaybreaks

\usepackage{amsmath}
\usepackage{amsfonts}
\usepackage{amssymb}
\usepackage{graphicx}
\usepackage{amsthm,color,yfonts,cite}
\usepackage{paralist}
\usepackage{latexsym}
\usepackage{mathrsfs}
\usepackage{hyperref}
\usepackage{physics}
\usepackage{bbm}
\usepackage{xcolor}
\usepackage{bm}

\usepackage{mathtools}
 
\newtheorem{theorem}{Theorem}
\newtheorem{definition}[theorem]{Definition}
\newtheorem{proposition}[theorem]{Proposition}
\newtheorem{lemma}[theorem]{Lemma}
\newtheorem{corollary}[theorem]{Corollary}
\newtheorem{assumption}[theorem]{Assumption}

\theoremstyle{remark}
\newtheorem{remark}[theorem]{Remark}

\makeatletter
\newcommand*{\rom}[1]{\expandafter\@slowromancap\romannumeral #1@}
\makeatother

\newcommand{\ls}{\lesssim}

\newcommand{\R}{\mathbb{R}}

\newcommand{\Z}{\mathbb{Z}}

\newcommand{\al}{\alpha}
\newcommand{\be}{\beta}

\renewcommand{\lg}{\langle}
\newcommand{\rg}{\rangle}

\newcommand{\CB}{\mathcal{B}}

\newcommand{\CU}{\mathcal{U}}

\newcommand{\CW}{\mathcal{W}}

\newcommand{\FW}{\mathfrak{W}}

\newcommand{\ga}{\gamma}

\newcommand{\si}{\sigma}

\newcommand{\rh}{\rho}

\newcommand{\De}{\Delta}

\newcommand{\pl}{\partial}

\newcommand{\Ck}[1]{\left\{#1\right\}}
\newcommand{\Dk}[1]{\left[#1\right]}

\newcommand{\I}{\infty}

\newcommand{\na}{\nabla}
\newcommand{\hb}{\hbar}

\newcommand{\Weyl}{\mathbf{Weyl}^\hbar}
\newcommand{\Wig}{\mathbf{Wig}^\hbar}

\newcommand{\gah}{\ga^\hb}
\newcommand{\rhh}{\rh^\hb}

\newcommand{\Id}{\textup{Id}}

\renewcommand{\Tr}{\operatorname{Tr}}

\newcommand{\sa}{\textup{sa}}

\newcommand{\bna}{{\bm\na}}

\usepackage{wrapfig}
\usepackage{tikz}
\usetikzlibrary{arrows,calc,decorations.pathreplacing}
\definecolor{light-gray1}{gray}{0.90}
\definecolor{light-gray2}{gray}{0.80}
\definecolor{light-gray3}{gray}{0.60}

\numberwithin{equation}{section}

\numberwithin{theorem}{section}

\numberwithin{table}{section}

\numberwithin{figure}{section}

\ifx\pdfoutput\undefined
  \DeclareGraphicsExtensions{.pstex, .eps}
\else
  \ifx\pdfoutput\relax
    \DeclareGraphicsExtensions{.pstex, .eps}
  \else
    \ifnum\pdfoutput>0
      \DeclareGraphicsExtensions{.pdf}
    \else
      \DeclareGraphicsExtensions{.pstex, .eps}
    \fi
  \fi
\fi

\makeatletter
\def\l@section{\@tocline{1}{0pt}{0pt}{}{}}%

\def\l@subsection{\@tocline{2}{0pt}{2.5em}{}{}}%

\def\l@subsubsection{\@tocline{3}{0pt}{3.0em}{}{}}%

\makeatother

\title[Semiclassical limit of the scattering states for the Hartree equation]{Strong semiclassical limit of the scattering states for the Hartree equation}

\date{\today}
\author[S. Hadama \and Y. Hong]{Sonae Hadama \and Younghun Hong}
\address{The University of Osaka, Japan}
\email{hadama.sonae.sci@osaka-u.ac.jp}
\address{Department of Mathematics, Chung-Ang University, Seoul 06974, Korea}
\email{yhhong@cau.ac.kr}

\begin{document}

\begin{abstract}
We consider the semiclassical limit of scattering states for the three-dimensional nonlinear Hartree equation in the density-matrix formulation. For sufficiently small initial data and short-range interactions $w(x)=\pm|x|^{-a}$ with $1<a<\frac53$, we establish strong $L^2$ comparison estimates between the Wigner transforms of Hartree solutions and the corresponding Vlasov solutions, uniformly in time. We also obtain quantitative estimates for their scattering states. Both errors are controlled by the initial Wigner difference in a suitable weighted Sobolev norm and a dynamical remainder of order $O(\hb^2)$. These results strengthen the previously established weak correspondence between quantum and classical scattering states and provide a quantitative justification of the compatibility between the semiclassical and scattering limits.
\end{abstract}

\maketitle

\tableofcontents

\section{Introduction}

The nonlinear Hartree equation (NLH) describes the mean-field dynamics of a large system of interacting quantum particles, while the Vlasov equation is its classical counterpart. For short-range interactions, both exhibit small-data scattering. In this article, we study the correspondence between quantum and classical scattering in the semiclassical limit.

\subsection{Quantum and classical mean-field models}

We consider the NLH in the density-matrix formulation
\begin{equation}\label{eq: NLH}
\boxed{\quad
i\hb\pl_t\gah
=
\Dk{-\frac{\hb^2}{2}\De+V^\hb,\gah}
\quad}
\end{equation}
where $\hb>0$ is a semiclassical parameter tending to zero, and $[A,B]:=AB-BA$ denotes the commutator. The unknown is a map $\gah\colon[0,\I)\to\CB_{\sa}(L^2(\R^3))$, where $\CB_{\sa}(L^2(\R^3))$ is the space of bounded self-adjoint operators on $L^2(\R^3)$. For the solutions considered below, $\gah(t)$ has an integral kernel $\gah(t,x,x')$ so that for $\phi\in L^2(\R^3)$,
\[
\bigl(\gah(t)\phi\bigr)(x)
=
\int_{\R^3}\gah(t,x,x')\phi(x')dx'.
\]
For smooth kernels, the associated spatial density is given by
\[
\rhh(t,x)=\rhh_{\gah}(t,x):=(2\pi\hb)^3\gah(t,x,x).
\]
For general data in the weighted operator spaces considered below, the density is defined by continuous extension from smooth kernels using \eqref{eq:density embedding 2}.
The real-valued pair interaction potential $w:\R^3\to\R$ determines the self-consistent mean-field potential
\[
V^\hb(t,x):=(w*\rhh)(t,x)=\int_{\R^3}w(x-y)\rhh(t,y)dy,
\]
which acts by multiplication on $L^2(\R^3)$ in \eqref{eq: NLH}.

The NLH~\eqref{eq: NLH} describes the effective dynamics of bosonic many-body systems in the mean-field regime \cite{Graffi 2003, Golse 2016}. The corresponding model for fermionic systems is the Hartree--Fock equation, which includes an exchange term \cite{Benedikter et al 2014, Benedikter et al 2016 derivation, Chong et al 2024}. In suitable semiclassical regimes, the exchange term is of lower order, and the Hartree and Hartree--Fock equations have the same Vlasov limit; see \cite{Lafleche Saffirio 2023}.

If the initial datum $\gah_0$ is a finite-rank orthogonal projection, then $\gah(t)$ remains an orthogonal projection of the same rank. In this case, \eqref{eq: NLH} is equivalent to a coupled system of Hartree equations for orthonormal wave functions. For rank-one data, this system reduces to the scalar Hartree equation. A family of such projections with uniformly bounded rank cannot yield a nontrivial Vlasov limit in this normalization, since the number of occupied states must grow as $\hb\to0$.  The density-matrix formulation is therefore essential for the semiclassical framework considered here. It has also been used to study systems with infinitely many particles and their dynamics near translation-invariant stationary states \cite{Chen et al 2017, Chen et al 2018, Lewin Sabin 2014, Lewin Sabin 2015, Lewin Sabin 2020, Hadama 2023, Hadama Hong 2024, Smith 2024, You 2024, Nguyen You 2023, Nguyen You 2024, Smith 2026, Bian et al 2026}.

The classical counterpart of the NLH~\eqref{eq: NLH} is the Vlasov equation
\begin{equation}\label{eq: Vlasov}
\boxed{\quad
\pl_t f+p\cdot\na_x f-\na_x V\cdot\na_p f=0
\quad}
\end{equation}
where $f=f(t,x,p):[0,\I)\times\R_x^3\times\R_p^3\to[0,\I)$ is a phase-space distribution function, with $x$ and $p$ denoting position and momentum, respectively. Its spatial density is
\begin{equation*}
\rh_f(t,x):=\int_{\R^3}f(t,x,p)dp,
\end{equation*}
and the self-consistent mean-field potential is
\begin{equation*}
V(t,x):=(w*\rh_f)(t,x)=\int_{\R^3}w(x-y)\rh_f(t,y)dy.
\end{equation*}
The equation~\eqref{eq: Vlasov} describes the mean-field dynamics of classical collisionless particles and arises in plasma physics and astrophysics. It is the Vlasov--Poisson system with the Coulomb or gravitational interaction $w(x)=\pm\frac{1}{|x|}$.

\subsection{Semiclassical limit of scattering states}

The semiclassical limit describes the transition from quantum to classical dynamics as $\hb\to0$. We compare the two evolutions in phase space by representing a solution $\gah(t)$ of the NLH~\eqref{eq: NLH} through its Wigner transform $f_{\textup{wig}}^\hb(t,x,p)$, defined in \eqref{eq: Wigner transform}. The central question is whether $f_{\textup{wig}}^\hb$ converges in a suitable topology to a distribution function $f(t,x,p)$ solving the Vlasov equation~\eqref{eq: Vlasov}.

The first rigorous results on this limit were obtained independently by Lions and Paul \cite{Lions Paul 1993} and Markowich and Mauser \cite{Markowich Mauser 1993}. Using compactness arguments, they showed that the Wigner transforms converge weakly along subsequences to solutions to the Vlasov equation; see also \cite{Gasser et al 1998, Figalli et al 2012}. A more delicate problem is to establish strong convergence with an explicit rate in $\hb$. For sufficiently regular interactions, quantitative estimates were obtained in \cite{Pezzotti Pulvirenti 2009, Athanassoulis et al 2011, Amour et al 2013a, Amour et al 2013b, Benedikter et al 2016 semiclassical, Golse Paul 2017}. Singular interactions require additional control of quantum regularity and the self-consistent force; see \cite{Chong et al 2022, Chong et al 2023, Chong et al 2024, Lafleche 2019, Lafleche 2021, Lafleche Saffirio 2023, Saffirio 2020a, Saffirio 2020b}. Recently, Lafleche and Saffirio \cite{Lafleche Saffirio 2023} obtained quantitative bounds in Schatten norms for the convergence of Hartree and Hartree--Fock dynamics to the Vlasov equation for singular potentials, including the Coulomb and gravitational potentials. Chong, Lafleche, and Saffirio \cite{Chong et al 2023} proved $L^2$ convergence of the Wigner transforms of Hartree solutions to Vlasov--Poisson solutions with an $O(\hb)$ rate. For related results at positive density and on phase mixing, see \cite{Lewin Sabin 2020, Smith 2024, Smith 2026, Bian et al 2026}.

For the short-range interactions specified in \eqref{eq:w}, both the quantum model~\eqref{eq: NLH} and its classical counterpart~\eqref{eq: Vlasov} admit global small-data solutions that scatter to their respective free flows as $t\to\I$; see \cite{Hayashi Tsutsumi 1987} for the scalar Hartree equation and \cite{Choi Ha 2011} for the Vlasov equation. For long-range interactions, standard scattering can fail, and the asymptotic dynamics generally require a correction to the free evolution; see \cite{Choi Kwon 2016, Hayashi Naumkin 1998}.

The semiclassical correspondence between quantum and classical dynamics naturally raises the question of how their scattering states are related. Such a comparison requires estimates that remain effective in both limits
\[
\hb\to0
\qquad\text{and}\qquad
t\to\I.
\]
These limits have been studied together in several settings; see, for instance, \cite{Gasser et al 1998}. For a nonlinear Schr\"odinger equation with a short-range external potential, Carles \cite{Carles 2016} obtained a uniform-in-time semiclassical approximation for finitely many coherent states and used it to describe the semiclassical behavior of the nonlinear scattering operator.
Recently, Smith \cite{Smith 2026} proved strong, uniform-in-time semiclassical convergence from the Hartree equation to the Vlasov equation near Penrose-stable homogeneous equilibria of positive density. The proof draws on ideas from kinetic theory, using phase-mixing estimates to control the long-time dynamics.

In this article, we consider families of density matrices whose semiclassical limits are general phase-space distributions governed by the Vlasov equation. In our previous work \cite{Hadama Hong 2025}, we showed that weak semiclassical limits of the Wigner transforms of Hartree scattering states are scattering states for the corresponding Vlasov equation. The present paper strengthens this result to strong convergence and establishes an error bound with a semiclassical remainder of order $\hb^2$. This bound provides a quantitative justification for interchanging the semiclassical and scattering limits.

\subsection{Basic notation}

We recall the operator spaces used throughout the paper and fix our conventions for Weyl quantization and the Wigner transform; see also \cite[Sections~1.4 and~5.1]{Hadama Hong 2025} and \cite{Lafleche 2024}.

For $u,v\in L^2(\R^3)$, the ket $|u\rg$ denotes the vector $u$, and the bra $\lg v|$ denotes the linear functional $\phi\mapsto\lg v|\phi\rg$, where 
\[
\lg u|v\rg:=\int_{\R^3}\overline{u(x)}v(x)dx
\]
denotes the inner product which is conjugate-linear in the first argument and linear in the second. The operator $|u\rg\lg v|$ acts by $(|u\rg\lg v|)\phi=u\lg v|\phi\rg$ for $\phi\in L^2(\R^3)$ and has integral kernel $(|u\rg\lg v|)(x,x')=u(x)\overline{v(x')}$. It has rank one when $u$ and $v$ are nonzero. In particular, if $\|u\|_{L^2}=1$, then $|u\rg\lg u|$ is the orthogonal projection onto the span of $u$.

\begin{definition}[Semiclassically scaled Schatten spaces]
We denote by $\CB(L^2(\R^3))$ the space of bounded linear operators on $L^2(\R^3)$, and by $\CB_{\sa}(L^2(\R^3))$ its real subspace of self-adjoint operators. For $1\leq r<\I$, the Schatten class $\mathfrak{S}^r$ consists of compact operators $A$ satisfying
\[
\|A\|_{\mathfrak{S}^r}:=\bigl(\Tr|A|^r\bigr)^{\frac{1}{r}}<\I,
\]
where $|A|:=(A^*A)^{\frac{1}{2}}$ and $\Tr$ denotes the operator trace. We write $\mathfrak{L}^r$ for the same space equipped with the semiclassically scaled norm
\[
\|A\|_{\mathfrak{L}^r}
:=
(2\pi\hb)^{\frac{3}{r}}\|A\|_{\mathfrak{S}^r}
=
\bigl((2\pi\hb)^3\Tr|A|^r\bigr)^{\frac{1}{r}}.
\]
At $r=\I$, we set $\mathfrak{L}^\I:=\CB(L^2(\R^3))$ with the norm
\[
\|A\|_{\mathfrak{L}^\I}:=\|A\|_{\CB(L^2(\R^3))}.
\]
The cases $r=1$ and $r=2$ correspond to the trace class and the Hilbert--Schmidt class, respectively. In particular, every $A\in\mathfrak{L}^2$ has an integral kernel in $L_{x,x'}^2(\R^6)$, and
\[
\|A\|_{\mathfrak{L}^2}
=
(2\pi\hb)^{3/2}\|A(x,x')\|_{L_{x,x'}^2(\R^6)}.
\]
\end{definition}

We next introduce Weyl quantization and its inverse, the Wigner transform.

\begin{definition}
\noindent\textup{(i) (Weyl quantization)}
For $f\in L^2(\R^6)$, its \textit{Weyl quantization} $\Weyl[f]\in\mathfrak{L}^2$ is the integral operator with kernel
\begin{equation}\label{eq: Weyl quantization}
\Weyl[f](x,x')
:=
\frac{1}{(2\pi\hb)^3}\int_{\R^3}
f\bigg(\frac{x+x'}{2},p\bigg)e^{\frac{i}{\hb}p\cdot(x-x')}dp.
\end{equation}

\medskip
\noindent\textup{(ii) (Wigner transform)}
For $\ga\in\mathfrak{L}^2$, its \textit{Wigner transform} is the phase-space function
\begin{equation}\label{eq: Wigner transform}
\Wig[\ga](x,p)
:=
\int_{\R^3}\ga\bigg(x+\frac{y}{2},x-\frac{y}{2}\bigg)e^{-\frac{i}{\hb}y\cdot p}dy.
\end{equation}
For general $L^2$ symbols and kernels, the integrals in \eqref{eq: Weyl quantization} and \eqref{eq: Wigner transform} are understood as partial Fourier transforms in the $L^2$ sense.
\end{definition}

\begin{remark}\label{remark: properties of quantization/classification}
By Plancherel's theorem and Fourier inversion, Weyl quantization $\Weyl:L^2(\R^6)\to\mathfrak{L}^2$ and the Wigner transform $\Wig:\mathfrak{L}^2\to L^2(\R^6)$ are mutually inverse isometric isomorphisms. In particular,
\[
\|\Weyl[f]\|_{\mathfrak{L}^2}=\|f\|_{L^2(\R^6)}
\quad\textup{and}\quad
\|\Wig[\ga]\|_{L^2(\R^6)}=\|\ga\|_{\mathfrak{L}^2}.
\]
\end{remark}

Under the quantum-classical correspondence (see, for instance, \cite{Lafleche 2024}), the commutators $\Dk{\pl_{x_j},\cdot}$ and $\Dk{\frac{x_j}{i\hb},\cdot}$ correspond to differentiation with respect to $x_j$ and $p_j$, respectively. Similarly, the quantum weights $\langle x\rangle^{\frac\sigma2}$ and $\langle-i\hb\na_x\rangle^{\frac{\sigma}{2}}$ respectively correspond to the classical phase-space weights $\langle x\rangle^{\sigma}$ and $\langle p\rangle^{\sigma}$. We introduce the following notation for these commutators.

The commutators and weighted products below are initially understood as sesquilinear forms on Schwartz functions. Whenever an operator norm is used, the corresponding form is required to extend to an operator in the indicated class.

\begin{definition}
\label{def: unified notation for the key commutators}
We denote the position and momentum variables by $x\in\R^3$ and $p\in\R^3$, respectively, and write $z=(x,p)\in\R^6$ for the phase-space variable.

\noindent\textup{(i) (First-order commutators)}
For $j\in\{1,2,3\}$, we define
\[
\bna_{x_j}A:=\Dk{\pl_{x_j},A}
\quad\textup{and}\quad
\bna_{p_j}A:=\Dk{\frac{x_j}{i\hb},A}.
\]
We combine these maps into phase-space notation by setting
\[
\bna_{z_j}:=
\begin{dcases}
\bna_{x_j}, & j=1,2,3,\\
\bna_{p_{j-3}}, & j=4,5,6.
\end{dcases}
\]

\medskip
\noindent\textup{(ii) (Higher-order commutators)}
For multi-indices $\al\in\Z_{\geq0}^3$ and $\be\in\Z_{\geq0}^6$, we define
\[
\bna_x^\al:=\bna_{x_1}^{\al_1}\bna_{x_2}^{\al_2}\bna_{x_3}^{\al_3},
\qquad
\bna_p^\al:=\bna_{p_1}^{\al_1}\bna_{p_2}^{\al_2}\bna_{p_3}^{\al_3},\qquad \bna_z^\be:=\bna_{z_1}^{\be_1}\cdots\bna_{z_6}^{\be_6}.
\]
\end{definition}

\begin{remark}\label{rmk:quantum derivatives}
\noindent\textup{(i)}
The commutator maps commute with one another: for all $j,k\in\{1,\dots,6\}$,
\begin{equation}\label{eq: D commutator commutation relation}
\bna_{z_j}\bna_{z_k}=\bna_{z_k}\bna_{z_j}.
\end{equation}
Indeed, for $j,k\in\{1,2,3\}$, the underlying operators satisfy $\Dk{\pl_{x_j},\pl_{x_k}}=0$, $\Dk{\frac{x_j}{i\hb},\frac{x_k}{i\hb}}=0$ and $\Dk{\pl_{x_j},\frac{x_k}{i\hb}}=\frac{\delta_{j,k}}{i\hb}\Id$, where $\delta_{j,k}$ is the Kronecker delta. Since these commutators are scalar multiples of the identity, the Jacobi identity $\Dk{B,\Dk{C,A}}-\Dk{C,\Dk{B,A}}=\Dk{\Dk{B,C},A}$ implies \eqref{eq: D commutator commutation relation}.

\medskip
\noindent\textup{(ii)}
Consequently, the higher-order notation in Definition~\ref{def: unified notation for the key commutators} \textup{(ii)} is independent of the order of composition. In particular, $\bna_z^\al\bna_z^\be=\bna_z^{\al+\be}=\bna_z^\be\bna_z^\al$ for all $\al,\be\in\Z_{\geq0}^6$.
\end{remark}

These commutator maps satisfy the following higher-order Leibniz rule.

\begin{lemma}[Higher-order Leibniz rule]
\label{lem: higher-order Leibniz rule}
For every $\al\in\Z_{\geq0}^6$ and operators $A,B$ for which the following expressions are well defined,
\begin{equation}\label{eq: higher-order Leibniz rule}
\bna_z^\al\Dk{A,B}
=
\sum_{\al'\leq\al}\binom{\al}{\al'}
\Dk{\bna_z^{\al'}A,\bna_z^{\al-\al'}B},
\end{equation}
where $\al'\leq\al$ is understood componentwise and $\binom{\al}{\al'}:=\prod_{j=1}^6\frac{\al_j!}{\al_j'!(\al_j-\al_j')!}$.
\end{lemma}

\begin{proof}
For every $j\in\{1,\dots,6\}$, the Jacobi identity gives
\[
\bna_{z_j}\Dk{A,B}=\Dk{\bna_{z_j}A,B}+\Dk{A,\bna_{z_j}B}.
\]
Repeated application of this identity, together with the commutation relation \eqref{eq: D commutator commutation relation}, yields \eqref{eq: higher-order Leibniz rule}.
\end{proof}

\begin{definition}[Quantum weighted Sobolev norm]
\label{def: quantum weighted Sobolev norm}
For $r\in[1,\I]$, $n\in\Z_{\geq0}$, and $\sigma\in\R$, we define $\mathfrak{W}_{\sigma}^{n,r}$ to be the subspace of $\CB_{\sa}(L^2(\R^3))$ on which the following norm is finite:
\[
\|A\|_{\mathfrak{W}_{\sigma}^{n,r}}
:=
\sum_{\hat z\in\{x,-i\hb\na_x\}}
\sum_{\substack{\al\in\Z_{\geq0}^6\\|\al|\leq n}}
\left\|
\langle\hat z\rangle^{\frac\sigma2}\bna_z^\al A\langle\hat z\rangle^{\frac\sigma2}
\right\|_{\mathfrak{L}^r},
\]
where $\langle x\rangle := \sqrt{1+|x|^2}$ is the standard Japanese bracket.
\end{definition}

\begin{remark}
For $\sigma\geq0$, the weights satisfy $\langle x\rangle^\sigma+\langle p\rangle^\sigma\sim\langle z\rangle^\sigma$. Under the quantum-classical correspondence, $\|A\|_{\mathfrak{W}_{\sigma}^{n,r}}$ can be viewed as the quantum analogue of the weighted Sobolev norm
\begin{equation*}
\|f\|_{W_{\sigma}^{n,r}(\R^6)}
:=
\sum_{\substack{\al\in\Z_{\geq0}^6\\|\al|\leq n}}
\|\langle z\rangle^{\sigma}\pl_z^\al f\|_{L^r(\R^6)}.
\end{equation*}
For noninteger $s\geq0$, we set $\|f\|_{W_\sigma^{s,2}}:=\|\langle z\rangle^\sigma f\|_{H^s(\R^6)}$; at integer orders, this provides an equivalent norm.
\end{remark}

\section{Main results}

\subsection[Statement of the main results]{Statement of the main results}
Throughout this article, we impose the following assumption on the interaction potential $w$.

\begin{assumption}[Interaction potential]\label{assumption: interaction potential}
For $1<a<\frac53$, we assume that  $w$ is  the Riesz potential of the form
\begin{equation}\label{eq:w}
w(x)=\pm\frac{1}{|x|^a}.
\end{equation}
\end{assumption}

\begin{remark}\label{rmk:interaction-potential-extension}
\begin{enumerate}[(i)]
\item
The same analysis applies to any real-valued $w\in W_{\mathrm{loc}}^{2,\infty}(\R^3\setminus\{0\})$ for which there are exponents $0<a_{\textup{near}}<\frac{5}{3}$ and $a_{\textup{far}}>1$ with $a_{\textup{near}}\leq a\leq a_{\textup{far}}$ for some $1<a<\frac53$, such that for $|\beta|\leq2$,
\[
|\pl_x^\beta w(x)|\lesssim
\left\{\begin{aligned}
&\frac{1}{|x|^{a_{\textup{near}}+|\beta|}} &&\textup{if }0<|x|\leq1,\\
&\frac{1}{|x|^{a_{\textup{far}}+|\beta|}} &&\textup{if }|x|>1.
\end{aligned}\right.
\]
In this case the implicit constants may also depend on the potential. This includes the Yukawa potentials $w(x)=\pm\frac{e^{-\mu|x|}}{|x|}$ with $\mu>0$.

\item
The condition $a>1$ reflects the sharp short-range threshold for inverse power interactions: when $0<a\leq1$, long-range corrections are generally required to describe the scattering dynamics. The upper restriction $a<\frac53$ arises from the convolution estimates in Lemma~\ref{lem:convolution I} and is not expected to be optimal.
\end{enumerate}
\end{remark}

For a solution $\gah(t)$ to the NLH~\eqref{eq: NLH} with potential $V^\hb$, we denote by $\CU_{V^\hb}^\hb(t,s)$ the unitary propagator associated with
\begin{equation*}
i\hb\pl_tu
=
\left(-\frac{\hb^2}{2}\De+V^\hb(t)\right)u.
\end{equation*}
Thus, $\CU_{V^\hb}^\hb(t,s)\phi$ is the solution with $u(s)=\phi$, and the density matrix satisfies
\begin{equation*}
\gah(t)
=
\CU_{V^\hb}^\hb(t,0)\gah_0\CU_{V^\hb}^\hb(t,0)^*.
\end{equation*}

We first establish global well-posedness and scattering for the NLH and recall the corresponding result for the Vlasov equation. We then compare their evolutions uniformly in time and quantify the difference between their scattering states.

\begin{theorem}[Global well-posedness and scattering for the NLH]\label{thm: global dynamics and scattering}
Let $1<a<\frac53$, choose $\epsilon>0$ sufficiently small depending on $a$, and set 
\[
r:=\frac{3}{2-a-\epsilon}
\quad\textup{and}\quad
\sigma:=1+a+2\epsilon.
\]
Suppose that $w$ satisfies Assumption~\ref{assumption: interaction potential}. For each positive integer $n$, there exists $\eta_*=\eta_*(n,a,\epsilon)>0$ such that the following statements hold for every family of self-adjoint quantum initial data $\{\gah_0\}_{\hb\in(0,1]}$ satisfying
\begin{equation*}
\sup_{\hb\in(0,1]}
\|\gah_0\|_{\mathfrak{W}_{\sigma}^{n,r}\cap\mathfrak{W}_{\sigma}^{n,r'}}
\leq\eta_*
\end{equation*}
with the implicit constants depending only on $n,a,\epsilon$ and independent of $t$ and $\hb$.

\begin{itemize}
\item[\textup{(i)}] \textup{(Global well-posedness and uniform bounds)}
For each $\hb\in(0,1]$, the NLH~\eqref{eq: NLH} admits a global solution $\gah\in C_t([0,\I);\mathfrak L^2)$ with $\gah(0)=\gah_0$, and
\[
\sup_{\hb\in(0,1]}\bigg(
\big\|e^{-\frac{it\hb}{2}\De}\gah(t)e^{\frac{it\hb}{2}\De}\big\|_{C_t([0,\I);\mathfrak W_\sigma^{n,r}\cap\mathfrak W_\sigma^{n,r'})}
+\|\rhh_{\gah}\|_{\mathcal Y^{n,r}([0,\I))}
\bigg)\lesssim\eta_*.
\]
The solution is unique in this weighted solution class. The density norm $\mathcal Y^{n,r}$ is defined in Definition~\ref{def:density norm}.

\item[\textup{(ii)}] \textup{(Uniform quantitative scattering)}
There exist scattering states $\ga_+^\hb\in\mathfrak W_\sigma^{n-1,r}\cap\mathfrak W_\sigma^{n-1,r'}$ such that, for every $t\geq0$,
\[
\sup_{\hb\in(0,1]}
\big\|e^{-\frac{it\hb}{2}\De}\gah(t)e^{\frac{it\hb}{2}\De}-\ga_+^\hb\big\|_{\mathfrak W_\sigma^{n-1,r}\cap\mathfrak W_\sigma^{n-1,r'}}
\lesssim\frac{\eta_*}{\langle t\rangle^{a-1}}.
\]
\end{itemize}
\end{theorem}

\begin{remark}[Classical dynamics and scattering]\label{rmk:classical-dynamics-and-scattering}
Under the same assumptions on $w,a,\epsilon,r,\sigma$, suppose that $f_0\geq0$ and
\[
\|f_0\|_{W_\sigma^{1,r}(\R^6)\cap W_\sigma^{1,r'}(\R^6)}\leq\eta_*,
\]
where $\eta_*$ is decreased if necessary. By Proposition~\ref{prop:classical-dynamics-for-comparison}, the Vlasov equation~\eqref{eq: Vlasov} has a global distributional solution $f$ with $f(0)=f_0$, unique in the class with bounded free-transport profile in $W_\sigma^{1,r}\cap W_\sigma^{1,r'}$. Moreover, there exists $f_+\in L^2(\R^6)$ such that
\[
\sup_{t\geq0}\|f(t,x+tp,p)\|_{W_\sigma^{1,r}\cap W_\sigma^{1,r'}}\lesssim\eta_*,
\qquad
\|f(t,x+tp,p)-f_+\|_{L^2(\R^6)}\lesssim\frac{\eta_*^2}{\langle t\rangle^{a-1}}.
\]
\end{remark}

\begin{theorem}[Semiclassical correspondence between scattering states]\label{thm: main theorem}
Assume the hypotheses of Theorem~\ref{thm: global dynamics and scattering} with $n\geq5$ and the classical initial-data condition of Remark~\ref{rmk:classical-dynamics-and-scattering}, decreasing $\eta_*$ if necessary. If we further assume that
\[\sup_{\hbar\in(0,1]}\|\Wig[\gah_0]-f_0\|_{W_\sigma^{a-\frac12+\epsilon,2}(\R^6)}<\infty,\]
then the following statements hold with the implicit constants depending only on $a,\epsilon$ and independent of $t$ and $\hb$.

\begin{itemize}
\item[\textup{(i)}] \textup{(Uniform-in-time semiclassical comparison)}
For every $\hb\in(0,1]$,
\begin{equation}\label{eq:uniform-Wigner-comparison-initial-data}
\sup_{t\geq0}\|\Wig[\gah(t)]-f(t)\|_{L^2(\R^6)}
\lesssim
\|\Wig[\gah_0]-f_0\|_{W_{\sigma}^{a-\frac12+\epsilon,2}(\R^6)}
+\hb^2\eta_*^2
\end{equation}
and
\begin{equation}\label{eq:uniform-density-comparison-initial-data}
\begin{aligned}
&\sup_{t\geq0}\Bigl(
\langle t\rangle^{\frac{3}{r'}}
\|\rhh_{\gah}(t)-\rh_f(t)\|_{L_x^r(\R^3)}
+\langle t\rangle^{\frac{3}{r}}
\|\rhh_{\gah}(t)-\rh_f(t)\|_{L_x^{r'}(\R^3)}
\Bigr)\\
&\lesssim
\|\Wig[\gah_0]-f_0\|_{W_\sigma^{a-\frac12+\epsilon,2}(\R^6)}
+\hb^2\eta_*^2.
\end{aligned}
\end{equation}

\item[\textup{(ii)}] \textup{(Comparison of scattering states)}
For every $\hb\in(0,1]$,
\begin{equation}\label{eq:scattering-comparison-initial-Wigner}
\begin{aligned}
\|\ga_+^\hb-\Weyl[f_+]\|_{\mathfrak{L}^2}
&=
\|\Wig[\ga_+^\hb]-f_+\|_{L^2(\R^6)}
\\
&\lesssim
\|\Wig[\gah_0]-f_0\|_{W_{\sigma}^{a-\frac12+\epsilon,2}(\R^6)}
+\hb^2\eta_*^2.
\end{aligned}
\end{equation}
\end{itemize}
\end{theorem}

\begin{remark}[$O(\hb^2)$ rate of convergence]
If $\Wig[\gah_0]=f_0+O(\hb^2)$ in $W_{\sigma}^{a-\frac12+\epsilon,2}(\R^6)$ as $\hb\to0$, then both the uniform-in-time error and the scattering-state error are $O(\hb^2)$. More generally, if the initial difference tends to zero in this norm, then the full dynamics converge strongly and uniformly in time, and the scattering states converge strongly. This strengthens the weak convergence, established in our earlier work \cite{Hadama Hong 2025}.
\end{remark}

\begin{remark}[Interaction potentials]
Both theorems apply to both signs of the interaction. The short-range condition $a>1$ ensures the time integrability needed for scattering and the uniform comparison. The upper restriction $a<\frac53$ comes from the convolution estimates used to control the self-consistent potential.
\end{remark}

\subsection{Strategy of the proof}

The proof proceeds in two steps, and the quantum and classical wave operators have key roles in the proof. First, we establish global-in-time bounds in weighted quantum Sobolev spaces, decay estimates for the spatial density and its derivatives, and scattering for the Hartree evolution, all uniform in $\hb$ (Theorem~\ref{th:uniform decay of NLH}). One of the difficulties in this analysis, as described in Remark~\ref{remark:difficulty and strategy}, is that if one employs the direct Duhamel formula~\eqref{eq:naive Duhamel} for the differentiated interaction-picture density matrix, using the leading commutator to cancel the factor $\hb^{-1}$ would require an additional quantum derivative of the density matrix. To see how the wave operator $\mathcal{W}_{V^\hbar}^\hbar(t,s)$ avoids this loss (see \eqref{eq:quantum finite-time wave operator}), we note that the interaction-picture evolution for the Hartree potential $V^\hbar$ is given by
\[
e^{-\frac{it\hb}{2}\De_x}\ga^\hb(t)e^{\frac{it\hb}{2}\De_x}
=\mathcal W_{V^\hbar}^\hb(t,0)\gamma_0^\hbar\mathcal W_{V^\hbar}^\hb(t,0)^*.
\]
The corresponding conjugation from time $t_1$ to time $t$ solves the homogeneous part of the differentiated equation, including its leading commutator. In the resulting Duhamel formula (see~\eqref{eq:better Duhamel}), each commutator in the integral has at least one derivative on the potential. The commutator estimate can therefore cancel the factor $\hb^{-1}$ without exceeding the original derivative order. 

Having the wave operator formulation, we prove the weighted estimates for a prescribed time-dependent potential in Proposition~\ref{prop:uniform weighted commutator estimates} and then apply them to the self-consistent Hartree potential. The bootstrap bound on the density gives the required decay of the potential derivatives through convolution. The weighted operator estimates and free dispersive bounds in turn improve the density bound, closing the bootstrap. The time integrability of the commutator bound also yields scattering uniformly in $\hb$.

In the second step, we compare the quantum and classical spatial densities to control the phase-space error uniformly in time. The Wigner transform $f_{\mathrm{wig}}^\hb=\Wig[\gah]$ satisfies
\[
\pl_t f_{\mathrm{wig}}^\hb+p\cdot\na_x f_{\mathrm{wig}}^\hb
+\mathbf E^\hb\cdot\na_p f_{\mathrm{wig}}^\hb
=-i\mathcal R^\hb[V^\hb;\gah],
\]
where $\mathbf E^\hb=-\na_x V^\hb$ is the Hartree force; see \eqref{eq:Wigner-transformed-NLH}. Subtracting the Vlasov equation~\eqref{eq: Vlasov} introduces the source $\na_x(V^\hb-V)\cdot\na_p f$. Estimating this term directly costs a momentum derivative of the Vlasov solution, and $\na_p f(t)$ can grow linearly in time even under free transport.

We therefore follow the two characteristic flows separately and factor out free transport. Let $\mathcal W_t^\hb$ and $\mathcal W_t$ be the classical finite-time wave operators associated with the quantum potential $V^\hb$ and the classical potential $V$, respectively, as in \eqref{eq: finite-time wave operator definition}. For the profiles $g_{\mathrm{wig}}^\hb(t,x,p):=f_{\mathrm{wig}}^\hb(t,x+tp,p)$ and $g(t,x,p):=f(t,x+tp,p)$, we have
\[
\begin{aligned}
(g_{\mathrm{wig}}^\hb-g)(t)
&=(\mathcal W_t^\hb)_\#\bigl(f_{\mathrm{wig}}^\hb(0)-f_0\bigr)
+\bigl((\mathcal W_t^\hb)_\#f_0-(\mathcal W_t)_\#f_0\bigr)\\
&\quad-i\int_0^t
\bigl(\mathcal W_t^\hb\circ(\mathcal W_{t_1}^\hb)^{-1}\bigr)_\#
\bigl(\mathcal R^\hb[V^\hb;\gah](t_1,x+t_1p,p)\bigr)\,dt_1.
\end{aligned}
\]
The middle term captures the effect of the force difference by comparing two transports of the same initial datum. Its estimate uses only one weighted derivative of $f_0$ and the $C_z$ distance between the two maps. The other two terms are propagated by the intermediate wave operator, whose pushforward and inverse pushforward are uniformly bounded in the required weighted Sobolev spaces. For the remainder, cubic cancellation in the centered difference of the potential and heat regularization at time $\hb^2$ allow us to use the fifth-order quantum bounds from the first step to obtain
\[
\big\|\mathcal R^\hb[V^\hb;\gah](t,x+tp,p)\big\|_{W_\sigma^{2,2}}
\lesssim_{a,\epsilon}\frac{\hb^2\eta_*^2}{\langle t\rangle^a}
\]
(see Lemma~\ref{lem:weighted-remainder-density}).

Free-transport estimates control the density difference by the three profile terms, while convolution and the characteristic equations control the difference of the wave operators in terms of the density difference. A standard bootstrap then closes the density comparison. The uniform phase-space estimate follows by volume preservation, and the scattering estimate follows by passing to the limits of the two profiles.

\subsection{Organization of the paper}
The rest of the paper is organized as follows. Sections~\ref{sec:commutator} and~\ref{sec:uniform dipersive estimates} establish the uniform quantum bounds, including density decay, weighted Sobolev estimates, and scattering, which give Theorem~\ref{thm: global dynamics and scattering} at the end of Section~\ref{sec:uniform dipersive estimates}. Section~\ref{sec: classical flow} studies the intermediate classical flow and states the Vlasov estimates summarized in Remark~\ref{rmk:classical-dynamics-and-scattering}. Section~\ref{sec: Proof of the main theorem} proves the heat-regularized Wigner estimates used in the density comparison and completes the proof of Theorem~\ref{thm: main theorem}. Appendix~\ref{app:classical-dynamics} provides a proof sketch of the Vlasov estimates under the weighted Sobolev assumption.

\subsection{AI use declaration}

We developed the main ideas and strategies used in the proofs without AI tools.
We used ChatGPT Sol 6/6.1/6.2 and Astra 6/6.2 to proofread the manuscript, make the writing clearer,
flag possible errors, and help find relevant references. It also helped
us clarify the statements and simplify the proofs of some supporting
results, including the heat-regularized Wigner estimates
(Lemma~\ref{lem:heat-regularized-Wigner}). We take full responsibility
for the mathematical correctness of the paper and for how we describe
its contributions in relation to earlier work.

\subsection{Acknowledgements}

The work of Y.H. was supported by the National Research Foundation of Korea (NRF) grants funded by the Korean government (MSIT) (Nos. RS-2023-00219980 and RS-2026-25479401). S.H. was supported by JSPS KAKENHI Grant Number 26KJ0203.

\section{Weighted norm and commutator estimates}\label{sec:commutator}

In this section, we establish weighted norm and commutator estimates for density matrices evolving under the linear Schr\"odinger equation with a prescribed real-valued, time-dependent potential $U(t)$. In Section~\ref{sec:uniform dipersive estimates}, we apply these estimates with the self-consistent Hartree potential $U=V^\hb$ to close the bootstrap argument.

\begin{definition}[Quantum finite-time wave operator]
For $0\leq s\leq t$, let $\mathcal{U}_U^\hb(t,s)$ denote the Schr\"odinger propagator associated with $U$, so that $u(t):=\mathcal{U}_U^\hb(t,s)\phi$ solves
\[
i\hb\pl_t u=\left(-\frac{\hb^2}{2}\De_x+U(t)\right)u, \qquad u(s)=\phi.
\]
We define the quantum finite-time wave operator by
\begin{equation}\label{eq:quantum finite-time wave operator}
\mathcal{W}_U^\hb(t,s):=e^{-\frac{it\hb}{2}\De_x}\mathcal{U}_U^\hb(t,s)e^{\frac{is\hb}{2}\De_x}.
\end{equation}
For reversed time arguments, we set $\mathcal{W}_U^\hb(s,t):=\mathcal{W}_U^\hb(t,s)^*$. When $s=0$, we write
\[
\mathcal{U}_U^\hb(t):=\mathcal{U}_U^\hb(t,0)\quad\textup{and}\quad \mathcal{W}_U^\hb(t):=\mathcal{W}_U^\hb(t,0).
\]
\end{definition}

Given an initial density matrix $\gah_0$, the operator
\[
\ga_U^\hb(t):=\mathcal{U}_U^\hb(t)\gah_0\mathcal{U}_U^\hb(t)^*
\]
solves the linear equation $i\hb\pl_t\ga_U^\hb=[-\frac{\hb^2}{2}\De_x+U(t),\ga_U^\hb]$ with $\ga_U^\hb(0)=\gah_0$. The corresponding interaction-picture density matrix is
\[
\widetilde{\ga}_U^\hb(t):=e^{-\frac{it\hb}{2}\De_x}\ga_U^\hb(t)e^{\frac{it\hb}{2}\De_x}=\mathcal{W}_U^\hb(t)\gah_0\mathcal{W}_U^\hb(t)^*.
\]

\begin{proposition}[Uniform weighted operator bound and commutator estimate]
\label{prop:uniform weighted commutator estimates}
For $a>1$, $1<r<\I$, $2<\sigma<4$, and a nonnegative integer $n$, there exists $\eta=\eta(n,a,r,\sigma)>0$ with the following property. Fix $T\in(0,\I]$ and $\hb\in(0,1]$, and suppose that the real-valued potential $U\in C_{\mathrm{loc}}([0,T);L_x^\I(\R^3))$ satisfies
\begin{equation}\label{eq:assumption for V}
\begin{aligned}
&\max_{1\leq m\leq n+1}\|\langle t\rangle^{a+m}U(t)\|_{C_t([0,T);\dot{W}_x^{m,\I}(\R^3))}\\
&\quad+\max_{0\leq m\leq n}\|\langle t\rangle^{a+m+1}U(t)\|_{C_t([0,T);\dot{W}_x^{m+\frac{\sigma}{2},\frac{6}{\sigma-2}}(\R^3))}
\leq\eta.
\end{aligned}
\end{equation}
Then, for every self-adjoint initial datum $\gah_0\in\mathfrak{W}_{\sigma}^{n,r}\cap\mathfrak{W}_{\sigma}^{n,r'}$, the corresponding interaction-picture density matrix $\widetilde{\ga}_U^\hb$ satisfies the following estimates. The implicit constants are independent of $\hb$, $T$, and $t\in[0,T)$.

\begin{itemize}
\item[\textup{(i)}] \textup{(Uniform weighted Sobolev estimate)}
\begin{equation}\label{eq:Schatten 1}
\|\widetilde{\ga}_U^\hb\|_{C_t([0,T);\mathfrak{W}_{\sigma}^{n,r}\cap\mathfrak{W}_{\sigma}^{n,r'})}
\lesssim \|\gah_0\|_{\mathfrak{W}_{\sigma}^{n,r}\cap\mathfrak{W}_{\sigma}^{n,r'}}.
\end{equation}

\item[\textup{(ii)}] \textup{(Weighted commutator estimate)} Suppose that $n\geq1$.
Let $\alpha\in\Z_{\geq0}^6$ and $\beta\in\Z_{\geq0}^3$ satisfy $|\alpha|+\max\{1,|\beta|\}\leq n$. Then, for each $\hat{z}\in\{x,-i\hb\na_x\}$ and every $t\in[0,T)$, we have
\begin{equation}\label{eq:weighted commutator estimate}
\frac{\langle t\rangle^{a+|\beta|}}{\hb}
\Big\|\langle\hat{z}\rangle^{\frac{\sigma}{2}}
\Big[e^{-\frac{it\hb}{2}\De_x}(\pl_x^\beta U)(t)e^{\frac{it\hb}{2}\De_x},\bna_z^\alpha\widetilde{\ga}_U^\hb(t)\Big]
\langle\hat{z}\rangle^{\frac{\sigma}{2}}\Big\|_{\mathfrak{L}^r\cap\mathfrak{L}^{r'}}
\lesssim \|\gah_0\|_{\mathfrak{W}_{\sigma}^{n,r}\cap\mathfrak{W}_{\sigma}^{n,r'}}.
\end{equation}
\end{itemize}
\end{proposition}

\begin{remark}\label{rmk:reduction}
The key step is to prove the commutator estimate~\eqref{eq:weighted commutator estimate}. In Section~\ref{subsec:reduction}, we use it to derive the uniform weighted Sobolev bound~\eqref{eq:Schatten 1}.
\end{remark}

\begin{remark}[Main difficulty and strategy]\label{remark:difficulty and strategy}
We illustrate the main difficulty by estimating a single quantum momentum derivative \(\bna_{p_j}\widetilde{\ga}_U^\hb(t)\). Applying \(\bna_{p_j}\) to the interaction-picture equation and using the Leibniz rule in Lemma~\ref{lem: higher-order Leibniz rule}, we obtain
\[
i\hb\pl_t\bna_{p_j}\widetilde{\ga}_U^\hb(t)
=\Big[e^{-\frac{it\hb}{2}\De_x}U(t)e^{\frac{it\hb}{2}\De_x},
\bna_{p_j}\widetilde{\ga}_U^\hb(t)\Big]+tR(t),
\]
where \(R(t):=[e^{-\frac{it\hb}{2}\De_x}(\pl_{x_j}U)(t)e^{\frac{it\hb}{2}\De_x},
\widetilde{\ga}_U^\hb(t)]\). Integrating directly in time gives
\begin{equation}\label{eq:naive Duhamel}
\begin{aligned}
\bna_{p_j}\widetilde{\ga}_U^\hb(t)
&=\bna_{p_j}\gah_0-\frac{i}{\hb}\int_0^t
\Big[e^{-\frac{it_1\hb}{2}\De_x}U(t_1)e^{\frac{it_1\hb}{2}\De_x},
\bna_{p_j}\widetilde{\ga}_U^\hb(t_1)\Big]\,dt_1\\
&\quad-\frac{i}{\hb}\int_0^t t_1R(t_1)\,dt_1.
\end{aligned}
\end{equation}
A direct product estimate leaves the factor \(\hb^{-1}\) in both integrals. After conjugation by the free propagator, the potential acts by multiplication, and Lemma~\ref{lem:commutator basic} gives a factor of \(\hb\) at the cost of one quantum derivative. In the first integral, however, the commutator already contains \(\bna_{p_j}\widetilde{\ga}_U^\hb\), so applying the lemma would require a second derivative.

To avoid this loss, we use the wave operator \(\mathcal{W}_U^\hb(t,t_1)\) to solve the homogeneous equation generated by the first commutator. The Duhamel formula then gives
\begin{equation}\label{eq:better Duhamel}
\bna_{p_j}\widetilde{\ga}_U^\hb(t)
=\mathcal{W}_U^\hb(t)\bna_{p_j}\gah_0\mathcal{W}_U^\hb(t)^*-\frac{i}{\hb}\int_0^t t_1\mathcal{W}_U^\hb(t,t_1)R(t_1)
\mathcal{W}_U^\hb(t,t_1)^*\,dt_1.
\end{equation}
The only commutator left to estimate is \(R(t_1)\), in which the derivative falls on \(U\). Since the density matrix in \(R(t_1)\) is undifferentiated, Lemma~\ref{lem:commutator basic} cancels \(\hb^{-1}\) using only first-order quantum derivatives of \(\widetilde{\ga}_U^\hb\).
\end{remark}

\subsection{Preliminaries}\label{subsec:commutator preliminary}

We collect several technical tools needed to prove Proposition~\ref{prop:uniform weighted commutator estimates}. The two main ingredients are the commutator estimates in Lemma~\ref{lem:commutator basic} and the weighted bounds for the finite-time wave operators in Lemma~\ref{lem:wave operator bounded}. These follow from \cite[Theorem~5.3]{Kissin et al 2012} and \cite[Lemma~3.5]{Hadama Hong 2025}, respectively.

We begin with a commutator estimate for multiplication operators.

\begin{lemma}[General commutator estimates]
\label{lem:commutator basic}
Let $1<r<\I$, let $f$ be Lipschitz on $\R^3$, and let $A\in\CB(L^2(\R^3))$ satisfy $\bna_{p_j}A\in\mathfrak L^r$ for $j=1,2,3$, with commutators initially understood as forms on compactly supported smooth functions. Then, 
\[\|[f,A]\|_{\mathfrak{L}^r} \ls_r \hbar \|\nabla_x f\|_{L^\infty_x(\R^3)} \|\boldsymbol{\nabla}_p A\|_{\mathfrak{L}^r}.\]
\end{lemma}

\begin{proof}
By the semiclassical scaling of the Schatten norm and the identity $[x_j,A]=i\hb\bna_{p_j}A$, it suffices to prove
\[
\|[f,A]\|_{\mathfrak{S}^r}\ls_r \|\na_x f\|_{L_x^\I(\R^3)}\sum_{j=1}^3\|[x_j,A]\|_{\mathfrak{S}^r}.
\]
Let $B_R:=\{x\in\R^3:|x|\leq R\}$, let $P_R$ denote multiplication by $\mathbbm{1}_{B_R}$, and set $A_R:=(P_RAP_R)|_{L^2(B_R)}$. Since the coordinate multipliers $x_j$ are bounded on $L^2(B_R)$, \cite[Theorem~5.3]{Kissin et al 2012} provides
\[
\begin{aligned}
\|[f,A_R]\|_{\mathfrak{S}^r(L^2(B_R))}
&\ls_r \|\na_x f\|_{L_x^\I(B_R)}\sum_{j=1}^3\|[x_j,P_R A P_R]\|_{\mathfrak{S}^r(L^2(B_R))}\\
&\leq \|\na_x f\|_{L_x^\I(\R^3)}\sum_{j=1}^3\|[x_j,A]\|_{\mathfrak{S}^r(L^2(\R^3))},
\end{aligned}
\]
where the last inequality follows from $[x_j,P_R A P_R]=P_R[x_j,A]P_R$. Extending $[f,P_R A P_R]$ by zero outside $B_R$, we obtain a uniformly bounded family in $\mathfrak{S}^r(L^2(\R^3))$. By reflexivity, a subsequence converges weakly as $R\to\I$. Its limit agrees with the commutator form $[f,A]$ on compactly supported test functions, since $P_R$ fixes both test functions for all sufficiently large $R$. The desired estimate now follows from weak lower semicontinuity of the Schatten norm.
\end{proof}

We next use a Kato--Ponce commutator estimate adapted to semiclassical scaling.

\begin{lemma}\label{lem:scaled Kato Ponce}
Let $2<\sigma<4$ and $\lambda>0$. Then, we have
\begin{equation}\label{eq:scaled Kato Ponce}
\big\|\big[\langle\lambda\na_x\rangle^{\frac{\sigma}{2}},f\big]\langle\lambda\na_x\rangle^{-\frac{\sigma}{2}}\big\|_{\CB(L^2(\R^3))}
\lesssim_{\sigma} \lambda\Big(\|\na_x f\|_{L_x^\I}+\big\||\na_x|^{\frac{\sigma}{2}}f\big\|_{L_x^{\frac{6}{\sigma-2}}}\Big),
\end{equation}
where the implicit constant is independent of $\lambda$.
\end{lemma} 

\begin{proof}
Let $T_\lambda u:=\lambda^{\frac{3}{2}}u(\lambda \cdot)$. This dilation is unitary on $L^2(\R^3)$ and satisfies $T_\lambda\langle\lambda\na_x\rangle T_\lambda^{-1}=\langle\na_x\rangle$ and $T_\lambda f(x)T_\lambda^{-1}=f(\lambda x)$. Thus, the operator norm on the left-hand side of \eqref{eq:scaled Kato Ponce} equals the corresponding norm for $\lambda=1$ with $f$ replaced by $f(\lambda\cdot)$. Since
\[
\|\na_x(f(\lambda\cdot))\|_{L_x^\I}+\big\||\na_x|^{\frac{\sigma}{2}}(f(\lambda\cdot))\big\|_{L_x^{\frac{6}{\sigma-2}}}
=\lambda\Big(\|\na_x f\|_{L_x^\I}+\big\||\na_x|^{\frac{\sigma}{2}}f\big\|_{L_x^{\frac{6}{\sigma-2}}}\Big),
\]
it suffices to prove the estimate for $\lambda=1$.

We decompose $f=P_{\leq1}f+P_{>1}f$, where $P_{\leq1}$ is the Fourier multiplier with symbol $\chi\in C_c^\infty(\R^3)$ equal to $1$ on $\{|\xi|\leq1\}$, and $P_{>1}:=\mathrm{Id}-P_{\leq1}$. For the low-frequency part, it follows from \cite[Theorem~1.9]{Li 2019} that 
\[
\big\|[\langle\na_x\rangle^{\frac{\sigma}{2}},P_{\leq1}f]\langle\na_x\rangle^{-\frac{\sigma}{2}}\big\|_{\CB(L^2)}
\lesssim_\sigma \|\na_xP_{\leq1}f\|_{L_x^\I}+\|\langle\na_x\rangle^{\frac{\sigma}{2}-1}\na_xP_{\leq1}f\|_{L_x^\I}\lesssim_\sigma \|\na_x f\|_{L_x^\I}.
\]
For the high-frequency part, the same theorem and the Sobolev embedding $H^{\frac{\sigma}{2}-1}(\R^3)\hookrightarrow L^{\frac{6}{5-\sigma}}(\R^3)$ yield
\[
\begin{aligned}
\big\|[\langle\na_x\rangle^{\frac{\sigma}{2}},P_{>1}f]\langle\na_x\rangle^{-\frac{\sigma}{2}}\big\|_{\CB(L^2)}
&\lesssim_\sigma \|\na_xP_{>1}f\|_{L_x^\I}+\|\langle\na_x\rangle^{\frac{\sigma}{2}-1}\na_xP_{>1}f\|_{L_x^{\frac{6}{\sigma-2}}}\\
&\lesssim_\sigma \|\na_x f\|_{L_x^\I}+\big\||\na_x|^{\frac{\sigma}{2}}f\big\|_{L_x^{\frac{6}{\sigma-2}}}.
\end{aligned}
\]
Adding the two bounds completes the proof.
\end{proof}

We also use the following weighted bounds for the finite-time wave operators; see \cite[Lemma~3.5]{Hadama Hong 2025} and its proof.

\begin{lemma}[Weighted bounds for the wave operators]\label{lem:wave operator bounded}
Let $2<\sigma\leq4$, $\hb\in(0,1]$, and $T\in(0,\I]$. Suppose that the real-valued potential $U\in L^1_{\mathrm{loc}}([0,T);L_x^\I(\R^3))$ satisfies
\[
\|\langle t\rangle\na_x U(t)\|_{L_t^1([0,T);L_x^\I(\R^3))}
+\big\|\langle t\rangle|\na_x|^{\frac{\sigma}{2}}U(t)\big\|_{L_t^1([0,T);L_x^{\frac{6}{\sigma-2}}(\R^3))}
\leq1.
\]
Then, for each $\hat{z}\in\{x,-i\hb\na_x\}$,
\[
\sup_{0\leq t_0\leq t<T}\big\|\langle\hat{z}\rangle^{\frac{\sigma}{2}}\mathcal{W}_U^\hb(t,t_0)\langle\hat{z}\rangle^{-\frac{\sigma}{2}}\big\|_{\CB(L^2(\R^3))}\lesssim_\sigma 1,
\]
where the implicit constant is independent of $\hb$ and $T$.
\end{lemma}

The higher-order Leibniz rule (Lemma~\ref{lem: higher-order Leibniz rule}) provides the following commutator expansion. The identities in Lemmas~\ref{lem:remainder I} and~\ref{lem:remainder II} are first obtained for smooth potentials and smooth kernels. Under the hypotheses of Proposition~\ref{prop:uniform weighted commutator estimates}, we use them for $|\alpha|\leq n$, in the weak sense by approximation.

\begin{lemma}[Expansion of the differentiated commutator]\label{lem:remainder I}
For every $\alpha\in\Z_{\geq0}^6$ with $|\alpha|\leq n$, we have
\[
\begin{aligned}
\bna_z^\alpha\Big[e^{-\frac{it\hb}{2}\De_x}U(t)e^{\frac{it\hb}{2}\De_x},&\widetilde{\ga}_U^\hb(t)\Big]=\Big[e^{-\frac{it\hb}{2}\De_x}U(t)e^{\frac{it\hb}{2}\De_x},\bna_z^\alpha\widetilde{\ga}_U^\hb(t)\Big]\\
&\quad+\sum_{\substack{\beta\in\Z_{\geq0}^3,\ \alpha'\in\Z_{\geq0}^6\\|\beta|+|\alpha'|=|\alpha|,\ |\beta|\geq1}}
c_{\beta,\alpha'}^\alpha(t)
\Big[e^{-\frac{it\hb}{2}\De_x}(\pl_x^\beta U)(t)e^{\frac{it\hb}{2}\De_x},\bna_z^{\alpha'}\widetilde{\ga}_U^\hb(t)\Big],
\end{aligned}
\]
where the coefficients satisfy $\big|c_{\beta,\alpha'}^\alpha(t)\big|\lesssim_\alpha\langle t\rangle^{|\beta|}$ and may vanish for some pairs $(\beta,\alpha')$.
\end{lemma}

\begin{proof}
By Lemma~\ref{lem: higher-order Leibniz rule},
\[
\bna_z^\alpha\Big[e^{-\frac{it\hb}{2}\De_x}U(t)e^{\frac{it\hb}{2}\De_x},\widetilde{\ga}_U^\hb(t)\Big]=\sum_{\beta'+\alpha'=\alpha}\binom{\alpha}{\alpha'}
\Big[\bna_z^{\beta'}\Big(e^{-\frac{it\hb}{2}\De_x}U(t)e^{\frac{it\hb}{2}\De_x}\Big),\bna_z^{\alpha'}\widetilde{\ga}_U^\hb(t)\Big].
\]
The term with $\beta'=0$ gives the leading commutator. To identify the remaining terms, we compute how each quantum derivative acts on the conjugated potential. Since $\pl_{x_j}$ commutes with the free propagator,
\[
\bna_{x_j}\Big(e^{-\frac{it\hb}{2}\De_x}U(t)e^{\frac{it\hb}{2}\De_x}\Big)
=e^{-\frac{it\hb}{2}\De_x}(\pl_{x_j}U)(t)e^{\frac{it\hb}{2}\De_x}.
\]
For the momentum derivative, conjugating $\frac{x_j}{i\hb}$ by the free propagator produces the additional term $t\pl_{x_j}$. Indeed, using $[\De_x,x_j]=2\pl_{x_j}$ and $[x_j,U(t)]=0$, we obtain
\[
\begin{aligned}
&\bna_{p_j}\Big(e^{-\frac{it\hb}{2}\De_x}U(t)e^{\frac{it\hb}{2}\De_x}\Big)\\
&=\Big[\frac{x_j}{i\hb},e^{-\frac{it\hb}{2}\De_x}U(t)e^{\frac{it\hb}{2}\De_x}\Big]=e^{-\frac{it\hb}{2}\De_x}\Big[e^{\frac{it\hb}{2}\De_x}\frac{x_j}{i\hb}e^{-\frac{it\hb}{2}\De_x},U(t)\Big]e^{\frac{it\hb}{2}\De_x}\\
&=e^{-\frac{it\hb}{2}\De_x}\Big[\frac{x_j}{i\hb}+t\pl_{x_j},U(t)\Big]e^{\frac{it\hb}{2}\De_x}=t e^{-\frac{it\hb}{2}\De_x}(\pl_{x_j}U)(t)e^{\frac{it\hb}{2}\De_x}.
\end{aligned}
\]
Writing $\beta'=(\beta_0',\beta_1')$, so that $\bna_z^{\beta'}=\bna_p^{\beta_1'}\bna_x^{\beta_0'}$, and iterating these identities, we find
\[
\bna_z^{\beta'}\Big(e^{-\frac{it\hb}{2}\De_x}U(t)e^{\frac{it\hb}{2}\De_x}\Big)
=t^{|\beta_1'|}e^{-\frac{it\hb}{2}\De_x}(\pl_x^{\beta_0'+\beta_1'}U)(t)e^{\frac{it\hb}{2}\De_x}.
\]
For each term with $\beta'\neq0$, set
\[
\beta:=\beta_0'+\beta_1', \qquad c_{\beta,\alpha'}^\alpha(t):=\binom{\alpha}{\alpha'}t^{|\beta_1'|},
\]
and set $c_{\beta,\alpha'}^\alpha(t):=0$ for all remaining admissible pairs. Substitution gives the stated expansion, and $|\beta_1'|\leq|\beta|$ gives the bound $\big|c_{\beta,\alpha'}^\alpha(t)\big|\lesssim_\alpha\langle t\rangle^{|\beta|}$.
\end{proof}

Finally, we apply the commutator expansion to the evolution equation for the interaction-picture density matrix. The remainder contains only lower-order quantum derivatives of $\widetilde{\ga}_U^\hb$.

\begin{lemma}\label{lem:remainder II}
For every $\alpha\in\Z_{\geq0}^6$ with $|\alpha|\leq n$ and $t\in[0,T)$, we have
\begin{equation}\label{eq:derivative gamma equation}
i\hb\pl_t\bna_z^\alpha\widetilde{\ga}_U^\hb(t)
=\Big[e^{-\frac{it\hb}{2}\De_x}U(t)e^{\frac{it\hb}{2}\De_x},\bna_z^\alpha\widetilde{\ga}_U^\hb(t)\Big]+R_U^\alpha(t),
\end{equation}
where
\[
R_U^\alpha(t):=
\sum_{\substack{\beta\in\Z_{\geq0}^3,\ \alpha'\in\Z_{\geq0}^6\\|\beta|+|\alpha'|=|\alpha|,\ |\beta|\geq1}}
c_{\beta,\alpha'}^\alpha(t)
\Big[e^{-\frac{it\hb}{2}\De_x}(\pl_x^\beta U)(t)e^{\frac{it\hb}{2}\De_x},\bna_z^{\alpha'}\widetilde{\ga}_U^\hb(t)\Big].
\]
The coefficients are those of Lemma~\ref{lem:remainder I} and satisfy $\big|c_{\beta,\alpha'}^\alpha(t)\big|\lesssim_\alpha\langle t\rangle^{|\beta|}$. In integral form, \eqref{eq:derivative gamma equation} reads
\begin{equation}\label{eq:derivative gamma equation, integral form}
\bna_z^\alpha\widetilde{\ga}_U^\hb(t)
=\mathcal{W}_U^\hb(t)\bna_z^\alpha\gah_0\mathcal{W}_U^\hb(t)^*
-\frac{i}{\hb}\int_0^t\mathcal{W}_U^\hb(t,t_1)R_U^\alpha(t_1)\mathcal{W}_U^\hb(t_1,t)dt_1.
\end{equation}
\end{lemma}

\begin{proof}
The interaction-picture density matrix satisfies
\[
i\hb\pl_t\widetilde{\ga}_U^\hb(t)=\Big[e^{-\frac{it\hb}{2}\De_x}U(t)e^{\frac{it\hb}{2}\De_x},\widetilde{\ga}_U^\hb(t)\Big].
\]
Applying $\bna_z^\alpha$ and expanding the commutator by Lemma~\ref{lem:remainder I} yields \eqref{eq:derivative gamma equation}. Since the homogeneous evolution acts by conjugation with $\mathcal{W}_U^\hb(t,t_1)$, the variation-of-constants formula gives \eqref{eq:derivative gamma equation, integral form}.
\end{proof}

\subsection{Induction setup}

By the unitarity and weighted boundedness of the wave operators (see Lemma~\ref{lem:wave operator bounded}), the estimate in Proposition \ref{prop:uniform weighted commutator estimates} \textup{(i)} holds at order $n=0$.
Moreover, Proposition~\ref{prop:uniform weighted commutator estimates} \textup{(ii)} is vacuous for $n=0$, since there are no $\alpha\in\mathbb{Z}_{\geq0}^6$ and $\beta\in\mathbb{Z}_{\geq0}^3$ satisfying $|\alpha|+\max\{1,|\beta|\}\leq0$.

For the induction, fix $n\geq1$ and assume that Proposition~\ref{prop:uniform weighted commutator estimates} holds with
$n$ replaced by $n-1$.
By decreasing $\eta$ if necessary, we may assume that the smallness condition at order $n$ implies the corresponding smallness condition at order $n-1$.
We will prove the following two implications:
\begin{itemize}
\item Proposition \ref{prop:uniform weighted commutator estimates} \textup{(i)} and \textup{(ii)} at order $n-1$
$\Rightarrow$ Proposition \ref{prop:uniform weighted commutator estimates} \textup{(ii)} at order $n$;
\item Proposition \ref{prop:uniform weighted commutator estimates} \textup{(ii)} at order $n$
$\Rightarrow$ Proposition \ref{prop:uniform weighted commutator estimates} \textup{(i)} at order $n$.
\end{itemize}

\subsection{Proof of Proposition~\ref{prop:uniform weighted commutator estimates} (ii) at order \texorpdfstring{$n$}{n} (\texorpdfstring{$\hat{z}=x$}{z=x} case)}

By the induction hypothesis, both parts \textup{(i)} and \textup{(ii)} of Proposition~\ref{prop:uniform weighted commutator estimates} hold at order $n-1$. Since the cases $|\alpha|+\max\{1,|\beta|\}\leq n-1$ already follow from the induction hypothesis, it suffices to consider
\[|\alpha|+\max\{1,|\beta|\}=n,\]
which in particular implies $|\alpha|\leq n-1$.

In this subsection, we prove the estimate for $\hat{z}=x$. The case $\hat{z}=-i\hbar\nabla_x$ requires only minor modifications, which we
outline in the next subsection. For convenience, we denote
\[A(t):=\boldsymbol{\nabla}_z^{\alpha}\widetilde{\ga}_U^\hb(t),\]
and decompose 
\begin{align*}
&\langle x\rangle^{\frac\sigma2}\Big[e^{-\frac{it\hbar}{2}\Delta}(\partial_x^\beta U)(t)e^{\frac{it\hbar}{2}\Delta},A(t)\Big]\langle x\rangle^{\frac\sigma2}\\
&=\Big[\langle x\rangle^{\frac\sigma2}, e^{-\frac{it\hbar}{2}\Delta}(\partial_x^\beta U)(t) e^{\frac{it\hbar}{2}\Delta}\Big]A(t)\langle x\rangle^{\frac\sigma2}+\Big[e^{-\frac{it\hbar}{2}\Delta}(\partial_x^\beta U)(t)e^{\frac{it\hbar}{2}\Delta}, \langle x\rangle^{\frac\sigma2} A(t)\langle x\rangle^{\frac\sigma2}\Big]\\
&\quad+\langle x\rangle^{\frac\sigma2} A(t)\Big[\langle x\rangle^{\frac\sigma2}, e^{-\frac{it\hbar}{2}\Delta}(\partial_x^\beta U)(t)e^{\frac{it\hbar}{2}\Delta}\Big].
\end{align*}
Since $U$ is real-valued and $A(t)$ is self-adjoint, the first and third terms on the right-hand side are estimated in the same way. Thus, we have
\begin{equation}\label{eq:uniform weighted commutator estimates-induction key term}
\begin{aligned}
&\Big\|\langle x\rangle^{\frac\sigma2}\Big[e^{-\frac{it\hbar}{2}\Delta}(\partial_x^\beta U)(t) e^{\frac{it\hbar}{2}\Delta}, A(t)\Big]\langle x\rangle^{\frac\sigma2} \Big\|_{\mathfrak{L}^r \cap\mathfrak{L}^{r'}}\\
&\lesssim\Big\|\Big[e^{-\frac{it\hbar}{2}\Delta}(\partial_x^\beta U)(t) e^{\frac{it\hbar}{2}\Delta}, \langle x\rangle^{\frac\sigma2} A(t) \langle x\rangle^{\frac\sigma2}\Big]\Big\|_{\mathfrak{L}^r \cap\mathfrak{L}^{r'}}\\
&\quad+\Big\|\Big[\langle x\rangle^{\frac\sigma2}, e^{-\frac{it\hbar}{2}\Delta}(\partial_x^\beta U)(t) e^{\frac{it\hbar}{2}\Delta} \Big] \langle x\rangle^{-\frac\sigma2} \Big\|_{\mathcal{B}(L^2(\mathbb{R}^3))} \big\|\langle x\rangle^{\frac\sigma2} A(t) \langle x\rangle^{\frac\sigma2} \big\|_{\mathfrak{L}^r \cap\mathfrak{L}^{r'}}\\
&=:\mathscr{A}+\mathscr{B}.
\end{aligned}
\end{equation}

\medskip
\noindent\textbf{Step 1: Estimate of $\mathscr{A}$.} By the unitarity of the free propagator, we have
\begin{align*}
\mathscr{A}&=\Big\|e^{\frac{it\hbar}{2}\Delta}\Big[e^{-\frac{it\hbar}{2}\Delta}(\partial_x^\beta U)(t)e^{\frac{it\hbar}{2}\Delta},\langle x\rangle^{\frac\sigma2} A(t)\langle x\rangle^{\frac\sigma2}\Big]e^{-\frac{it\hbar}{2}\Delta}\Big\|_{\mathfrak{L}^r \cap\mathfrak{L}^{r'}}\\
&=\Big\|\Big[(\partial_x^\beta U)(t), e^{\frac{it\hbar}{2}\Delta}\langle x\rangle^{\frac\sigma2} A(t)\langle x\rangle^{\frac\sigma2} e^{-\frac{it\hbar}{2}\Delta} \Big]\Big\|_{\mathfrak{L}^r \cap\mathfrak{L}^{r'}}.
\end{align*}
Thus, by \eqref{eq:assumption for V} and Lemma \ref{lem:commutator basic}, we obtain
\begin{align*}
\mathscr{A}
&\lesssim_r \hbar \|U(t)\|_{\dot{W}_x^{|\beta|+1,\infty}} \Big\|\Big[\frac{x}{i\hbar}, e^{\frac{it\hbar}{2}\Delta}\langle x\rangle^{\frac\sigma2} A(t)\langle x\rangle^{\frac\sigma2} e^{-\frac{it\hbar}{2}\Delta}\Big]\Big\|_{\mathfrak{L}^r \cap\mathfrak{L}^{r'}}\\
&\lesssim\frac{\eta\hbar}{\langle t\rangle^{a+1+|\beta|}}\bigg(\Big\|\Big[\frac{x}{i\hbar}, \langle x\rangle^{\frac\sigma2} A(t)\langle x\rangle^{\frac\sigma2}\Big]\Big\|_{\mathfrak{L}^r\cap\mathfrak{L}^{r'}}+t\big\|\big[\nabla_x,\langle x\rangle^{\frac\sigma2} A(t)\langle x\rangle^{\frac\sigma2}\big]\big\|_{\mathfrak{L}^r\cap\mathfrak{L}^{r'}}\bigg)\\
&=:\frac{\eta\hbar}{\langle t\rangle^{a+1+|\beta|}}\mathscr{P}+\frac{\eta\hbar t}{\langle t\rangle^{a+1+|\beta|}}\mathscr{Q}.
\end{align*}

\medskip
\noindent\textbf{$\blacklozenge$ Estimate of $\mathscr{P}$.} Since $\langle x\rangle^{\frac\sigma2}$ and $\frac{x}{i\hbar}$ commute, by the integral equation \eqref{eq:derivative gamma equation, integral form} for $[\frac{x}{i\hbar}, A(t)]=\boldsymbol{\nabla}_p\boldsymbol{\nabla}_z^{\alpha}\widetilde{\ga}_U^\hb(t)$ and by the boundedness of the wave operator (Lemma \ref{lem:wave operator bounded}), we obtain
\begin{align*}
\mathscr{P}
&=\Big\|\langle x\rangle^{\frac\sigma2}
\Big[\frac{x}{i\hbar}, A(t)\Big]\langle x\rangle^{\frac\sigma2}\Big\|_{\mathfrak{L}^r \cap\mathfrak{L}^{r'}}\\
&\lesssim\big\|\langle x\rangle^{\frac\sigma2}\boldsymbol{\nabla}_p\boldsymbol{\nabla}_z^{\alpha}\gamma_0^\hbar\langle x\rangle^{\frac\sigma2}\big\|_{\mathfrak{L}^r \cap\mathfrak{L}^{r'}}\\
&\quad+\sum_{\beta',\alpha'}\int_0^t\frac{\langle t_1\rangle^{|\beta'|}}{\hbar}\Big\|\langle x\rangle^{\frac\sigma2}\Big[e^{-\frac{it_1\hbar}{2}\Delta}\bigl(\partial_x^{\beta'}U\bigr)(t_1)e^{\frac{it_1\hbar}{2}\Delta},\boldsymbol{\nabla}_z^{\alpha'}\widetilde{\ga}_U^\hb(t_1)\Big]\langle x\rangle^{\frac\sigma2}\Big\|_{\mathfrak{L}^r \cap\mathfrak{L}^{r'}}dt_1,
\end{align*}
where we used the abbreviation 
\begin{equation*}
\sum_{\beta',\alpha'}:= \sum_{\substack{\beta'\in\mathbb{Z}_{\ge0}^3,\alpha'\in\mathbb{Z}_{\ge 0}^6\\|\beta'|+|\alpha'|\le n, |\beta'|\ge 1}}.
\end{equation*}
By definition of the $\FW_{\si}^{n,r}$-norm, we have
\[
\big\|\langle x\rangle^{\frac\sigma2}\boldsymbol{\nabla}_p\boldsymbol{\nabla}_z^{\alpha}\gamma_0^\hbar\langle x\rangle^{\frac\sigma2}\big\|_{\mathfrak{L}^r \cap\mathfrak{L}^{r'}}\leq \|\gamma_0^\hbar\|_{\mathfrak{W}_{\sigma}^{n,r}\cap\mathfrak{W}_{\sigma}^{n,r'}}.
\]
Fix $0<T'<T$ and restrict all times in this estimate to $[0,T']$. In the sum $\sum_{\beta',\alpha'}$, each integral can be estimated as 
\[
\begin{aligned}
&\int_0^t\frac{\langle t_1\rangle^{|\beta'|}}{\hbar}
\Big\|\langle x\rangle^{\frac\sigma2}\Big[e^{-\frac{it_1\hbar}{2}\Delta}\bigl(\partial_x^{\beta'}U\bigr)(t_1)e^{\frac{it_1\hbar}{2}\Delta},\boldsymbol{\nabla}_z^{\alpha'}\widetilde{\ga}_U^\hb(t_1)\Big]\langle x\rangle^{\frac\sigma2}\Big\|_{\mathfrak{L}^r \cap\mathfrak{L}^{r'}}dt_1\\
&\lesssim_a \sup_{0\leq t\leq T'}
\frac{\langle t\rangle^{a+|\beta'|}}{\hbar}
\Big\|\langle x\rangle^{\frac\sigma2}
\Big[e^{-\frac{it\hbar}{2}\Delta}\bigl(\partial_x^{\beta'}U\bigr)(t)e^{\frac{it\hbar}{2}\Delta},\boldsymbol{\nabla}_z^{\alpha'}\widetilde{\ga}_U^\hb(t)\Big]\langle x\rangle^{\frac\sigma2}\Big\|_{\mathfrak{L}^r \cap\mathfrak{L}^{r'}},
\end{aligned}
\]
since $a>1$,
\[
\int_0^t\frac{dt_1}{\langle t_1\rangle^a}\lesssim_a 1.
\]
Then, the terms with $(\beta',\alpha')$ such that  $|\beta'|+|\alpha'|\leq n-1$ are controlled by the induction hypothesis for part \textup{(ii)}, whereas the terms satisfying $|\beta'|+|\alpha'|=n$ are collected in $\mathscr{C}$, defined by
\begin{equation}\label{eq: definition of C, collection of n-th order terms}
\mathscr{C}:=\sum_{\substack{\beta'\in\mathbb{Z}_{\geq0}^3,\alpha'\in\mathbb{Z}_{\geq0}^6\\|\alpha'|+\max\{1,|\beta'|\}=n}}\sup_{0\leq t\leq T'}
\frac{\langle t\rangle^{a+|\beta'|}}{\hbar}\Big\|\langle x\rangle^{\frac\sigma2}\Big[e^{-\frac{it\hbar}{2}\Delta}\bigl(\partial_x^{\beta'}U\bigr)(t)e^{\frac{it\hbar}{2}\Delta},\boldsymbol{\nabla}_z^{\alpha'}\widetilde{\ga}_U^\hb(t)\Big]\langle x\rangle^{\frac\sigma2}\Big\|_{\mathfrak{L}^r \cap\mathfrak{L}^{r'}}.
\end{equation}
Therefore, we conclude that
\begin{align*}
\mathscr{P}\lesssim\|\gamma_0^\hbar\|_{\mathfrak{W}_{\sigma}^{n,r}\cap\mathfrak{W}_{\sigma}^{n,r'}}+\mathscr{C}.
\end{align*}
\medskip
\noindent\textbf{$\blacklozenge$ Estimate of $\mathscr{Q}$.}
We have
\begin{align*}
\mathscr{Q}&\lesssim\big\|[\nabla_x,\langle x\rangle^{\frac\sigma2}]\langle x\rangle^{-\frac\sigma2}\big\|_{\mathcal{B}(L^2(\mathbb{R}^3))}\big\|\langle x\rangle^{\frac\sigma2} A(t)\langle x\rangle^{\frac\sigma2}\big\|_{\mathfrak{L}^r \cap\mathfrak{L}^{r'}}+\big\|\langle x\rangle^{\frac\sigma2}[\nabla_x,A(t)]\langle x\rangle^{\frac\sigma2}\big\|_{\mathfrak{L}^r \cap\mathfrak{L}^{r'}}\\
&=:\mathscr{R}_1+\mathscr{R}_2.
\end{align*}
Since $|\alpha|\leq n-1$, the induction hypothesis for part \textup{(i)} gives
\begin{align*}
\mathscr{R}_1\lesssim\|\widetilde{\ga}_U^\hb(t)\|_{\mathfrak{W}_{\sigma}^{n-1,r}\cap\mathfrak{W}_{\sigma}^{n-1,r'}}\lesssim\|\gamma_0^\hbar\|_{\mathfrak{W}_{\sigma}^{n-1,r}\cap\mathfrak{W}_{\sigma}^{n-1,r'}}.
\end{align*}
On the other hand, by the same argument used to estimate $\mathscr{P}$ but simply replacing the role of the commutator $[\frac{x}{i\hbar},\cdot]$ by that of $[\nabla_x,\cdot]$, one can show that 
\begin{align*}
\mathscr{R}_2\lesssim\|\gamma_0^\hbar\|_{\mathfrak{W}_{\sigma}^{n,r}\cap\mathfrak{W}_{\sigma}^{n,r'}}+\mathscr{C}.
\end{align*}
Hence, it follows that
\begin{align*}
\mathscr{Q}\lesssim\|\gamma_0^\hbar\|_{\mathfrak{W}_{\sigma}^{n,r}\cap\mathfrak{W}_{\sigma}^{n,r'}}+\mathscr{C}.
\end{align*}
Combining the estimates for $\mathscr{P}$ and $\mathscr{Q}$, we obtain
\begin{equation}
\label{eq:estimate of A in induction}
\mathscr{A}\lesssim\frac{\eta\hbar}{\langle t\rangle^{a+|\beta|}}\left(\|\gamma_0^\hbar\|_{\mathfrak{W}_{\sigma}^{n,r}\cap\mathfrak{W}_{\sigma}^{n,r'}}+\mathscr{C}\right).
\end{equation}
\medskip
\noindent\textbf{Step 2: Estimate of $\mathscr{B}$.} By the induction hypothesis for part \textup{(i)},
\begin{align*}
\big\|\langle x\rangle^{\frac\sigma2} A(t)\langle x\rangle^{\frac\sigma2}\big\|_{\mathfrak{L}^r \cap\mathfrak{L}^{r'}}
&\lesssim\|\gamma_0^\hbar\|_{\mathfrak{W}_{\sigma}^{n-1,r}\cap\mathfrak{W}_{\sigma}^{n-1,r'}}.
\end{align*}
It remains to estimate the commutator involving the weight. At $t=0$, this commutator vanishes. For $t>0$, we use the identity
\[
e^{\frac{it\hbar}{2}\Delta}\langle x\rangle^{\frac\sigma2} e^{-\frac{it\hbar}{2}\Delta}=e^{-\frac{|x|^2}{2it\hbar}}\langle t\hbar\nabla_x\rangle^{\frac\sigma2} e^{\frac{|x|^2}{2it\hbar}}.
\]
Since the phase factors commute with $\partial_x^\beta U(t)$, Lemma~\ref{lem:scaled Kato Ponce} gives
\begin{align*}
\Big\|\Big[\langle x\rangle^{\frac\sigma2},e^{-\frac{it\hbar}{2}\Delta}(\partial_x^\beta U)(t)e^{\frac{it\hbar}{2}\Delta}\Big]\langle x\rangle^{-\frac\sigma2}\Big\|_{\mathcal{B}(L^2(\mathbb{R}^3))}&=\Big\|\Big[\langle t\hbar\nabla_x\rangle^{\frac\sigma2},(\partial_x^\beta U)(t)\Big]\langle t\hbar\nabla_x\rangle^{-\frac\sigma2}\Big\|_{\mathcal{B}(L^2(\mathbb{R}^3))}\\
&\lesssim |t\hbar|\Big(\|U(t)\|_{\dot{W}_x^{|\beta|+1,\infty}}+\|U(t)\|_{\dot{W}_x^{|\beta|+\frac\sigma2,\frac{6}{\sigma-2}}}\Big).
\end{align*}
Moreover, since the potential bound \eqref{eq:assumption for V} implies
\begin{align*}
\|U(t)\|_{\dot{W}_x^{|\beta|+1,\infty}}+\|U(t)\|_{\dot{W}_x^{|\beta|+\frac\sigma2,\frac{6}{\sigma-2}}}
\lesssim \frac{\eta}{\langle t \rangle^{a+|\beta|+1}},
\end{align*}
we obtain
\begin{align*}
&\Big\|\Big[\langle x\rangle^{\frac\sigma2},e^{-\frac{it\hbar}{2}\Delta}(\partial_x^\beta U)(t)e^{\frac{it\hbar}{2}\Delta}\Big]\langle x\rangle^{-\frac\sigma2}\Big\|_{\mathcal{B}(L^2(\mathbb{R}^3))}\lesssim\frac{\eta\hbar}{\langle t\rangle^{a+|\beta|}}.
\end{align*}
Consequently,
\begin{equation}
\label{eq:estimate of B in induction}
\mathscr{B}\lesssim\frac{\eta\hbar}{\langle t\rangle^{a+|\beta|}}\|\gamma_0^\hbar\|_{\mathfrak{W}_{\sigma}^{n,r}\cap\mathfrak{W}_{\sigma}^{n,r'}}.
\end{equation}

\medskip
\noindent\textbf{Step 3: Conclusion.} Substituting \eqref{eq:estimate of A in induction} and
\eqref{eq:estimate of B in induction} into
\eqref{eq:uniform weighted commutator estimates-induction key term}, we prove
\[
\frac{\langle t\rangle^{a+|\beta|}}{\hbar}
\Big\|
\langle x\rangle^{\frac\sigma2}
\Big[
e^{-\frac{it\hbar}{2}\Delta}
\bigl(\partial_x^\beta U\bigr)(t)
e^{\frac{it\hbar}{2}\Delta},
A(t)
\Big]
\langle x\rangle^{\frac\sigma2}
\Big\|_{\mathfrak{L}^r \cap\mathfrak{L}^{r'}}
\lesssim
\eta\Big(\|\gamma_0^\hbar\|_{\mathfrak{W}_{\sigma}^{n,r}
\cap\mathfrak{W}_{\sigma}^{n,r'}}+\mathscr{C}\Big).
\]
Hence, taking the supremum over $0\leq t\leq T'$ and summing over
all $\alpha'$ and $\beta'$ satisfying
\[
|\alpha'|+\max\{1,|\beta'|\}=n,
\]
we obtain
\[
\mathscr{C}
\lesssim
\eta
\|\gamma_0^\hbar\|_{\mathfrak{W}_{\sigma}^{n,r}
\cap\mathfrak{W}_{\sigma}^{n,r'}}
+\eta\mathscr{C},
\]
where $\mathscr{C}$ is defined in
\eqref{eq: definition of C, collection of n-th order terms}. For fixed $\hbar>0$ and $T'<T$, this quantity is finite: $|\alpha'|\leq n-1$, so \textup{(i)} at order $n-1$ bounds the weighted density matrix, while local boundedness of $\partial_x^{\beta'}U$ and the weight commutator bound in Step~2 control multiplication by the conjugated potential. Choosing $\eta>0$ sufficiently small and absorbing the last term into the left-hand side, we obtain
\[
\mathscr{C}\lesssim\eta\|\gamma_0^\hbar\|_{\mathfrak{W}_{\sigma}^{n,r}\cap\mathfrak{W}_{\sigma}^{n,r'}}.
\]
Taking $T'\nearrow T$, we prove \eqref{eq:weighted commutator estimate} for the new cases. The case $\hat{z}=-i\hbar\nabla_x$ follows by the same argument, but we will discuss it in the next subsection.

\subsection{Proof of Proposition \ref{prop:uniform weighted commutator estimates} \texorpdfstring{\textup{(ii)}}{(ii)} at order \texorpdfstring{$n$}{n} (\texorpdfstring{$\hat{z}=-i\hbar\nabla_x$}{z=-ih∇} case)}

The proof follows the same strategy as in the case $\hat{z}=x$, and we
only indicate the necessary modifications. In fact, the argument is
slightly simpler in this case. Indeed, since
$\langle\hbar\nabla_x\rangle^{\frac\sigma2}$ commutes with the free linear
propagator, commuting the weight through the free evolution does not
produce any additional growing factor of $t$.

We repeat the decomposition leading to
\eqref{eq:uniform weighted commutator estimates-induction key term},
with $\langle x\rangle^{\frac\sigma2}$ replaced by
$\langle\hbar\nabla_x\rangle^{\frac\sigma2}$. The main differences are
\[
\left\|\left[\frac{x}{i\hbar},\langle\hbar\nabla_x\rangle^{\frac\sigma2}\right]\langle\hbar\nabla_x\rangle^{-\frac\sigma2}\right\|_{\mathcal{B}(L^2(\mathbb{R}^3))}
\lesssim_\sigma 1,\qquad
\left[\nabla_x,\langle\hbar\nabla_x\rangle^{\frac\sigma2}\right]=0.
\]
The first commutator, after multiplication by
$\langle\hbar\nabla_x\rangle^{-\frac\sigma2}$, is a uniformly bounded Fourier
multiplier and therefore causes neither a loss of derivatives nor a
negative power of $\hbar$. Moreover,
\[
\left[\nabla_x,\langle\hbar\nabla_x\rangle^{\frac\sigma2}A(t)\langle\hbar\nabla_x\rangle^{\frac\sigma2}\right]
=\langle\hbar\nabla_x\rangle^{\frac\sigma2}\left[\nabla_x,A(t)\right]\langle\hbar\nabla_x\rangle^{\frac\sigma2}.
\]
Thus, unlike in the case $\hat{z}=x$, no additional term arises from commuting $\nabla_x$ with the weights, which further simplifies the
estimate of $\mathscr{A}$.
When $\frac{x}{i\hbar}$ falls on either weight, the resulting terms are controlled by the induction hypothesis for Proposition \ref{prop:uniform weighted commutator estimates} \textup{(i)}.
The terms in which it falls on $A(t)$, as well as those involving $[\nabla_x,A(t)]$, are estimated as in the case $\hat{z}=x$, using
\eqref{eq:derivative gamma equation, integral form} and Lemma \ref{lem:wave operator bounded}.
Hence, the analogue of \eqref{eq:estimate of A in induction} holds.

The estimate of $\mathscr{B}$ is simpler. Since
$\langle\hbar\nabla_x\rangle^{\frac\sigma2}$ commutes with the free propagator,
no pseudoconformal conjugation is needed and no growing factor of $t$
is generated. Lemma~\ref{lem:scaled Kato Ponce} with $\lambda=\hbar$
and \eqref{eq:assumption for V} give
\[
\begin{aligned}
&\left\|\left[\langle\hbar\nabla_x\rangle^{\frac\sigma2},e^{-\frac{it\hbar}{2}\Delta}(\partial_x^\beta U)(t)e^{\frac{it\hbar}{2}\Delta}\right]\langle\hbar\nabla_x\rangle^{-\frac\sigma2}
\right\|_{\mathcal{B}(L^2(\mathbb{R}^3))}\\
&= \left\|\left[\langle\hbar\nabla_x\rangle^{\frac\sigma2},(\partial_x^\beta U)(t)\right]\langle\hbar\nabla_x\rangle^{-\frac\sigma2}\right\|_{\mathcal{B}(L^2(\mathbb{R}^3))}
\lesssim \frac{\eta\hbar}{\langle t\rangle^{a+1+|\beta|}}.
\end{aligned}
\]
This is stronger than the bound required in
\eqref{eq:estimate of B in induction}. Collecting the corresponding
top-order terms with the momentum weight and applying the same
absorption argument as in Step~3 proves
\eqref{eq:weighted commutator estimate} for
$\hat{z}=-i\hbar\nabla_x$.

\subsection{Proof of Proposition~\ref{prop:uniform weighted commutator estimates} \texorpdfstring{\textup{(i)}}{(i)} at order \texorpdfstring{$n$}{n}}
\label{subsec:reduction}

It remains to deduce Proposition~\ref{prop:uniform weighted commutator estimates}~\textup{(i)} from \textup{(ii)} at the same order $n$.

Let $\hat{z}\in\{x,-i\hbar\nabla_x\}$ and
$\alpha\in\mathbb{Z}_{\geq0}^6$ satisfy $|\alpha|\leq n$.
By Lemma~\ref{lem:remainder II} and
Lemma \ref{lem:wave operator bounded}, for every $t\in[0,T)$, we have
\begin{align*}
&\big\| \langle\hat{z}\rangle^{\frac\sigma2} \boldsymbol{\nabla}_z^\alpha \widetilde{\ga}_U^\hb(t) \langle\hat{z}\rangle^{\frac\sigma2} \big\|_{\mathfrak{L}^r \cap\mathfrak{L}^{r'}}\\
&\lesssim\big\|\langle\hat{z}\rangle^{\frac\sigma2}\boldsymbol{\nabla}_z^\alpha\gamma_0^\hbar\langle\hat{z}\rangle^{\frac\sigma2}
\big\|_{\mathfrak{L}^r \cap\mathfrak{L}^{r'}}\\
&\qquad+
\sum_{\substack{
\beta\in\mathbb{Z}_{\geq0}^3,
\alpha'\in\mathbb{Z}_{\geq0}^6\\
|\beta|+|\alpha'|=|\alpha|,  
|\beta|\geq1
}}
\int_0^t
\frac{\langle t_1\rangle^{|\beta|}}{\hbar}
\Big\|
\langle\hat{z}\rangle^{\frac\sigma2}
\Big[
e^{-\frac{it_1\hbar}{2}\Delta}
\bigl(\partial_x^\beta U\bigr)(t_1)
e^{\frac{it_1\hbar}{2}\Delta},
\boldsymbol{\nabla}_z^{\alpha'}
\widetilde{\ga}_U^\hb(t_1)
\Big]
\langle\hat{z}\rangle^{\frac\sigma2}
\Big\|_{\mathfrak{L}^r \cap\mathfrak{L}^{r'}}
dt_1.
\end{align*}
For the integral, since $|\beta|+|\alpha'|=|\alpha|\leq n$ and $|\beta|\geq1$, Proposition \ref{prop:uniform weighted commutator estimates} \textup{(ii)} at order $n$ yields
\begin{align*}
\frac{\langle t_1\rangle^{|\beta|}}{\hbar}
\Big\| \langle\hat{z}\rangle^{\frac\sigma2}
\Big[ e^{-\frac{it_1\hbar}{2}\Delta} \bigl(\partial_x^\beta U\bigr)(t_1) e^{\frac{it_1\hbar}{2}\Delta}, \boldsymbol{\nabla}_z^{\alpha'}
\widetilde{\ga}_U^\hb(t_1) \Big] \langle\hat{z}\rangle^{\frac\sigma2} \Big\|_{\mathfrak{L}^r \cap\mathfrak{L}^{r'}}
\lesssim
\frac{1}{\langle t_1\rangle^a} \|\gamma_0^\hbar\|_{\mathfrak{W}_{\sigma}^{n,r} \cap\mathfrak{W}_{\sigma}^{n,r'}}.
\end{align*}
Therefore, by the assumption $a>1$, it follows that 
\begin{align*}
\big\| \langle\hat{z}\rangle^{\frac\sigma2} \boldsymbol{\nabla}_z^\alpha \widetilde{\ga}_U^\hb(t) \langle\hat{z}\rangle^{\frac\sigma2} \big\|_{C_t([0,T);\mathfrak{L}^r \cap\mathfrak{L}^{r'})}
\lesssim \|\gamma_0^\hbar\|_{\mathfrak{W}_{\sigma}^{n,r} \cap\mathfrak{W}_{\sigma}^{n,r'}}.
\end{align*}
Finally, summing over $\hat{z}\in\{x,-i\hbar\nabla_x\}$ and
$\alpha\in\mathbb{Z}_{\geq0}^6$ with $|\alpha|\leq n$, we obtain
\begin{align*}
\|\widetilde{\ga}_U^\hb(t)\|_{C_t([0,T); \mathfrak{W}_{\sigma}^{n,r} \cap\mathfrak{W}_{\sigma}^{n,r'})}
\lesssim \|\gamma_0^\hbar\|_{\mathfrak{W}_{\sigma}^{n,r} \cap\mathfrak{W}_{\sigma}^{n,r'}}.
\end{align*}
This proves Proposition~\ref{prop:uniform weighted commutator estimates} \textup{(i)} at order $n$ and completes the induction.

\section{Uniform dispersive estimates for the nonlinear Hartree equation}\label{sec:uniform dipersive estimates}

The main result of this section, Theorem~\ref{th:uniform decay of NLH}, provides global-in-time bounds for solutions of the NLH~\eqref{eq: NLH} that are uniform in $\hb\in(0,1]$. We use these bounds to control the characteristic flow in Section~\ref{sec: classical flow} and to compare the quantum and classical evolutions in Section~\ref{sec: Proof of the main theorem}. We apply Proposition~\ref{prop:uniform weighted commutator estimates}, proved in Section~\ref{sec:commutator}, with the self-consistent potential $U=V^\hb$.

\subsection{Setup and statement of the main result}

We first introduce a norm that measures the time decay of the spatial density $\rhh_{\gah}$ and its derivatives.

\begin{definition}[Density norm]\label{def:density norm}
For an interval $I\subset\R$, $n\in\Z_{\geq0}$, and $2\leq r\leq\I$, let $\mathcal{Y}^{n,r}(I)$ be the space of real-valued functions $\zeta:I\times\R^3\to\R$ with finite norm
\begin{align*}
\|\zeta\|_{\mathcal{Y}^{n,r}(I)}
&:=
\|\langle t\rangle^{\frac{3}{r'}}\zeta(t)\|_{C_t(I;L_x^r(\R^3))}
+
\|\langle t\rangle^{\frac{3}{r}}\zeta(t)\|_{C_t(I;L_x^{r'}(\R^3))}
\\
&\quad+
\|\langle t\rangle^{\frac{3}{r'}+n}\zeta(t)\|_{C_t(I;\dot{W}_x^{n,r}(\R^3))}
+
\|\langle t\rangle^{\frac{3}{r}+n}\zeta(t)\|_{C_t(I;\dot{W}_x^{n,r'}(\R^3))}.
\end{align*}
\end{definition}

\begin{remark}
The additional weight $\langle t\rangle^n$ in the last two terms reflects \textit{phase mixing} under the free evolution. Indeed, by \eqref{eq:density derivative}, each spatial derivative of the free flow density gains a factor of $|t|^{-1}$ in the decay estimate at the cost of one quantum momentum derivative of the initial density matrix.
\end{remark}

The main result of the first part of this paper is as follows.

\begin{theorem}[Uniform-in-$\hb$ global bounds and scattering for the NLH]
\label{th:uniform decay of NLH}
Suppose that $w$ satisfies \eqref{eq:w}. Fix $\epsilon=\epsilon(a)>0$ sufficiently small and set
\[
r:=\frac{3}{2-a-\epsilon},
\qquad
\sigma:=1+a+2\epsilon.
\]
For every nonnegative integer $n$, there exists $\eta_*=\eta_*(n,a,\epsilon)>0$ such that the following hold for every family of self-adjoint initial data $\{\gah_0\}_{\hb\in(0,1]}$ satisfying
\[
\sup_{\hb\in(0,1]}
\|\gah_0\|_{\mathfrak{W}_{\sigma}^{n,r}\cap\mathfrak{W}_{\sigma}^{n,r'}}
\leq\eta_*
\]
with the implicit constants independent of $\hb$ and $t$.

\begin{itemize}
\item[\textup{(i)}] \textup{(Global existence and uniform bounds)}
For each $\hb\in(0,1]$, the NLH~\eqref{eq: NLH} admits a unique global solution $\gah\in C_t([0,\I);\mathfrak{L}^2)$ with $\gah(0)=\gah_0$ such that 
\begin{equation}\label{eq:uniform bound}
\sup_{\hb\in(0,1]}
\bigg(
\|\widetilde{\ga}^\hb\|_{C_t([0,\I);\mathfrak{W}_{\sigma}^{n,r}\cap\mathfrak{W}_{\sigma}^{n,r'})}
+
\|\rhh_{\gah}\|_{\mathcal{Y}^{n,r}([0,\I))}
\bigg)
\lesssim\eta_*,
\end{equation}
where $\widetilde{\ga}^\hb(t):=e^{-\frac{it\hb}{2}\De}\gah(t)e^{\frac{it\hb}{2}\De}$ is the interaction-picture density matrix. Uniqueness is understood in the weighted solution class in \eqref{eq:uniform bound}.

\item[\textup{(ii)}] \textup{(Uniform scattering)}
If $n\geq1$, there exist scattering states $\ga_+^\hb\in\mathfrak{W}_{\sigma}^{n-1,r}\cap\mathfrak{W}_{\sigma}^{n-1,r'}$ such that for every $t\geq0$,
\begin{equation}\label{eq:uniform scattering}
\sup_{\hb\in(0,1]}
\|\widetilde{\ga}^\hb(t)-\ga_+^\hb\|_{\mathfrak{W}_{\sigma}^{n-1,r}\cap\mathfrak{W}_{\sigma}^{n-1,r'}}
\lesssim
\frac{\eta_*}{\langle t\rangle^{a-1}}.
\end{equation}
\end{itemize}
\end{theorem}

\begin{remark}\label{rmk:uniform decay of NLH}
\noindent\textup{(i)}
In Theorem \ref{th:uniform decay of NLH}, only \textup{(ii)} requires $n\geq1$, because the scattering estimate~\eqref{eq:uniform scattering} controls quantum derivatives up to order $n-1$, one order below the uniform bound~\eqref{eq:uniform bound}.

\noindent\textup{(ii)}
Theorem~\ref{th:uniform decay of NLH} may be viewed as a quantum analogue of small-data scattering for the Vlasov equation~\eqref{eq: Vlasov}. The corresponding classical space for the initial data is $W_{\sigma}^{n,r}(\R^6)\cap W_{\sigma}^{n,r'}(\R^6)$. For $n=1$, Proposition~\ref{prop:classical-dynamics-for-comparison} gives uniform bounds for the classical profile in this space and proves scattering in $L^2(\R^6)$.

\noindent\textup{(iii)}
The interaction-picture density matrix $\widetilde{\ga}^\hb(t)$ is the quantum counterpart of the free-transport profile $g(t,x,p):=f(t,x+tp,p)$. Indeed, its Wigner transform satisfies
\[
\Wig[\widetilde{\ga}^\hb(t)](x,p)=\Wig[\gah(t)](x+tp,p).
\]
Thus, in both models, removing the free evolution reduces scattering to convergence of the corresponding profile as $t\to\I$.
\end{remark}

We prove Theorem~\ref{th:uniform decay of NLH} by a bootstrap argument using the weighted commutator estimates of Proposition~\ref{prop:uniform weighted commutator estimates}.

\subsection{Potential bounds}

We use the following convolution estimate to bound the mean-field potential and its spatial derivatives in terms of the density norm $\|\cdot\|_{\mathcal{Y}^{n,r}([0,T))}$.

\begin{lemma}[Elementary convolution estimates I]\label{lem:convolution I}
Let $w,a,\epsilon,r,\sigma$ be as in Theorem~\ref{th:uniform decay of NLH}. Then, we have
\begin{align}
\|w*\zeta\|_{L_x^\I}
&\lesssim
\|\zeta\|_{L_x^r}^{\frac{2a-2+\epsilon}{2a-1+2\epsilon}}
\|\zeta\|_{L_x^{r'}}^{\frac{1+\epsilon}{2a-1+2\epsilon}},
\label{eq:convolution 1}\\
\|w*\zeta\|_{\dot{W}_x^{1,\I}\cap\dot{W}_x^{\frac{\sigma}{2},\frac{6}{\sigma-2}}}
&\lesssim
\|\zeta\|_{L_x^r}^{\frac{2a-1+\epsilon}{2a-1+2\epsilon}}
\|\zeta\|_{L_x^{r'}}^{\frac{\epsilon}{2a-1+2\epsilon}}.
\nonumber
\end{align}
\end{lemma}

\begin{proof}
The Riesz potential in \eqref{eq:w} satisfies $|\pl_x^\beta w(x)|\lesssim_a |x|^{-a-|\beta|}$ for $|\beta|\leq2$. The potentials in Remark~\ref{rmk:interaction-potential-extension} satisfy the same bounds almost everywhere, with implicit constants depending on the potential, so the proof below also applies to them. For every $R>0$, H\"older's inequality gives
\[
\|w*\zeta\|_{L_x^\infty}\leq\|\mathbbm{1}_{|x|\leq R}w\|_{L^{r'}}\|\zeta\|_{L_x^r}+\|\mathbbm{1}_{|x|>R}w\|_{L^r}\|\zeta\|_{L_x^{r'}}\lesssim R^{1+\epsilon}\|\zeta\|_{L_x^r}+\frac{1}{R^{2a+\epsilon-2}}\|\zeta\|_{L_x^{r'}}.
\]
Optimizing in $R$ yields \eqref{eq:convolution 1}. Applying the same argument to $\na_x w$ gives the $\dot W_x^{1,\infty}$ bound. Finally, set $b=\frac{\sigma}{2}\in(1,2)$. Since $a<\frac{5}{3}$ and $\epsilon$ is sufficiently small, we have $a+b<3$. For $x\neq0$, the symmetric second-difference formula gives
\[
\big| |\nabla_x|^b w(x)\big|
\lesssim_b \int_{\R^3}\frac{|2w(x)-w(x+y)-w(x-y)|}{|y|^{3+b}}\,dy
\lesssim_{a,b}\frac{1}{|x|^{a+b}}.
\]
Indeed, for $|y|\leq\frac{|x|}{2}$, the second-derivative bound gives $|2w(x)-w(x+y)-w(x-y)|\lesssim_a \frac{|y|^2}{|x|^{a+2}}$. On the complement, we use $|w(x\pm y)|\lesssim |x\pm y|^{-a}$ and rescale by $|x|$. Since $a+b<3$, the resulting majorant is locally integrable. The same bound holds for the truncated integrals, so testing against smooth compactly supported functions and passing to the limit identifies this kernel with $|\nabla_x|^b w$ in distributions. The Hardy--Littlewood--Sobolev inequality then yields
\[
\big\||\nabla_x|^b(w*\zeta)\big\|_{L_x^{\frac{6}{\sigma-2}}}
\lesssim_{a,b}\|\zeta\|_{L_x^{\frac{3}{2-a}}}.
\]
Interpolating between $L_x^r$ and $L_x^{r'}$ gives the claimed bound.
\end{proof}

Lemma~\ref{lem:convolution I}, together with interpolation between the bounds of orders $0$ and $n$ in Definition~\ref{def:density norm}, yields the following corollary.

\begin{corollary}[Elementary convolution estimates II]\label{cor:convolution}
Let $w,a,\epsilon,r,\sigma$ be as in Theorem~\ref{th:uniform decay of NLH}. For $T\in(0,\I]$ and a nonnegative integer $n$, we have
\[
\begin{aligned}
&\sum_{m=0}^{n+1}\|\langle t\rangle^{a+m}(w*\zeta)(t)\|_{C_t([0,T);\dot W_x^{m,\I}(\R^3))}\\
&+\sum_{m=0}^{n}\|\langle t\rangle^{a+m+1}(w*\zeta)(t)\|_{C_t([0,T);\dot W_x^{m+\frac{\sigma}{2},\frac{6}{\sigma-2}}(\R^3))}
\lesssim \|\zeta\|_{\mathcal{Y}^{n,r}([0,T))},
\end{aligned}
\]
where the implicit constant is independent of $T$.
\end{corollary}

We recall the dispersive estimates for densities under the free flow from \cite[Proposition~3.1]{Hadama Hong 2025}: for $r\in[1,\I]$ and $\sigma>\frac{3}{r'}$, the first bound holds for every $t\in\R$, and the second for $t\neq0$:
\begin{equation}\label{eq: HH}
\begin{aligned}
\big\|\rhh_{e^{\frac{it\hb}{2}\De}\gah_0e^{-\frac{it\hb}{2}\De}}\big\|_{L_x^r(\R^3)}
&\lesssim_{r,\sigma}
\big\|\langle\hb\na_x\rangle^{\frac{\sigma}{2}}\gah_0\langle\hb\na_x\rangle^{\frac{\sigma}{2}}\big\|_{\mathfrak{L}^r},\\
\big\|\rhh_{e^{\frac{it\hb}{2}\De}\gah_0e^{-\frac{it\hb}{2}\De}}\big\|_{L_x^r(\R^3)}
&\lesssim_{r,\sigma}
\frac{1}{|t|^{\frac{3}{r'}}}\big\|\langle x\rangle^{\frac{\sigma}{2}}\gah_0\langle x\rangle^{\frac{\sigma}{2}}\big\|_{\mathfrak{L}^r}.
\end{aligned}
\end{equation}
For $j\in\{1,2,3\}$, the free flow also satisfies the following phase-mixing identities (the first equality holds for every $t\in\R$, and the second for $t\neq0$); see \cite[Section~2.3.2]{Hadama 2025}:
\begin{equation}\label{eq:density derivative}
\pl_{x_j}\rhh_{e^{\frac{it\hb}{2}\De}\gah_0e^{-\frac{it\hb}{2}\De}}
=\rhh_{e^{\frac{it\hb}{2}\De}(\bna_{x_j}\gah_0)e^{-\frac{it\hb}{2}\De}}=\frac{1}{t}\rhh_{e^{\frac{it\hb}{2}\De}(\bna_{p_j}\gah_0)e^{-\frac{it\hb}{2}\De}}.
\end{equation}
Since $\gah(t)=e^{\frac{it\hb}{2}\De}\widetilde{\ga}^\hb(t)e^{-\frac{it\hb}{2}\De}$, we may apply \eqref{eq: HH} and \eqref{eq:density derivative} at each fixed time with $\widetilde{\ga}^\hb(t)$ in place of $\gah_0$. This yields the following estimate in the density norm of Definition~\ref{def:density norm}.

\begin{lemma}[Bound for the density function]
\label{lem:density embedding}
Let $2\leq r<\I$, $\sigma>\frac{3}{r'}$, and let $n$ be a nonnegative integer. For $T\in(0,\I]$ and $\hb\in(0,1]$, every operator-valued function $\gah$ whose interaction-picture density matrix belongs to $C_t([0,T);\mathfrak{W}_{\sigma}^{n,r}\cap\mathfrak{W}_{\sigma}^{n,r'})$ satisfies
\begin{equation*}
\|\rhh_{\gah}\|_{\mathcal{Y}^{n,r}([0,T))}
\lesssim_{\sigma,r,n}
\|\widetilde{\ga}^\hb\|_{C_t([0,T);\mathfrak{W}_{\sigma}^{n,r}\cap\mathfrak{W}_{\sigma}^{n,r'})},
\end{equation*}
where the implicit constant is independent of $\hb$ and $T$.
\end{lemma}

Lemma~\ref{lem:a priori} provides the main estimate in the bootstrap proof of Theorem~\ref{th:uniform decay of NLH}. Here we apply Proposition~\ref{prop:uniform weighted commutator estimates} to a potential generated by a prescribed density.

\begin{lemma}[A priori bound]\label{lem:a priori}
Suppose that $w$ satisfies \eqref{eq:w}. Choose $\epsilon=\epsilon(a)>0$ sufficiently small and set $r:=\frac{3}{2-a-\epsilon}$ and $\sigma:=1+a+2\epsilon$. For every nonnegative integer $n$, there exists $\widetilde{\eta}=\widetilde{\eta}(a,n,\epsilon)>0$ with the following property. Let $\hb\in(0,1]$, $T\in(0,\I]$, and $\gah_0\in\mathfrak{W}_{\sigma}^{n,r}\cap\mathfrak{W}_{\sigma}^{n,r'}$. If $\zeta$ is real-valued and
\[\|\zeta\|_{\mathcal{Y}^{n,r}([0,T))}\leq\widetilde{\eta},\]
then, with $V:=w*\zeta$, we have
\[
\big\|\widetilde{\ga}_V^\hb\big\|_{C_t([0,T);\mathfrak{W}_{\sigma}^{n,r}\cap\mathfrak{W}_{\sigma}^{n,r'})}+\big\|\rhh_{\ga_V^\hb}\big\|_{\mathcal{Y}^{n,r}([0,T))}
\leq C\|\gah_0\|_{\mathfrak{W}_{\sigma}^{n,r}\cap\mathfrak{W}_{\sigma}^{n,r'}},
\]
where $C\geq2$ is independent of $\hb$ and $T$.
\end{lemma}

\begin{proof}
By Corollary~\ref{cor:convolution}, $V=w*\zeta$ satisfies the potential bounds in Proposition~\ref{prop:uniform weighted commutator estimates} on $[0,T)$, provided $\widetilde{\eta}$ is sufficiently small. Part~\textup{(i)} of that proposition therefore implies
\[
\big\|\widetilde{\ga}_V^\hb\big\|_{C_t([0,T);\mathfrak{W}_{\sigma}^{n,r}\cap\mathfrak{W}_{\sigma}^{n,r'})}
\lesssim \|\gah_0\|_{\mathfrak{W}_{\sigma}^{n,r}\cap\mathfrak{W}_{\sigma}^{n,r'}}.
\]
Applying Lemma~\ref{lem:density embedding} to $\ga_V^\hb$ gives the required bound for its spatial density in $\mathcal{Y}^{n,r}([0,T))$.
\end{proof}

\subsection{Local well-posedness of the nonlinear Hartree equation}

We use a standard fixed-point argument to construct the local solutions of \eqref{eq: NLH} needed for the bootstrap.

For a nonnegative integer $n$, $2<r<\I$, and $\sigma\in\R$, we define the initial-data space
\[
\mathfrak{X}_{\sigma}^{n,r}:=\left\{A\in\CB_{\sa}(L^2(\R^3)):\|A\|_{\mathfrak{X}_{\sigma}^{n,r}}<\I\right\},
\]
where
\[
\|A\|_{\mathfrak{X}_{\sigma}^{n,r}}:=\sum_{\substack{\alpha\in\Z_{\geq0}^3\\|\alpha|\leq n}}
\big\|\langle\hb\na_x\rangle^{\frac{\sigma}{2}}\bna_x^\alpha A\langle\hb\na_x\rangle^{\frac{\sigma}{2}}\big\|_{\mathfrak{L}^r\cap\mathfrak{L}^{r'}}.
\]
Here $\bna_x^\alpha$ denotes the iterated spatial commutator from Definition~\ref{def: unified notation for the key commutators}. For an interval $I\subset\R$, let $\mathcal{Y}_0^{n,r}(I)$ be the space of real-valued density functions with finite norm
\[
\|\zeta\|_{\mathcal{Y}_0^{n,r}(I)}:=\|\zeta\|_{C_t(I;W_x^{n,r}(\R^3)\cap W_x^{n,r'}(\R^3))}.
\]
By the first estimate in \eqref{eq: HH} and the first identity in \eqref{eq:density derivative}, both at $t=0$, for $\sigma>\frac{3}{r'}$ and $0<T<\I$, every $A\in C_t([0,T];\mathfrak{X}_{\sigma}^{n,r})$ satisfies
\begin{equation}\label{eq:density embedding 2}
\|\rhh_A\|_{\mathcal{Y}_0^{n,r}([0,T])}\lesssim_{n,r,\sigma}\|A\|_{C_t([0,T];\mathfrak{X}_{\sigma}^{n,r})}.
\end{equation}

The local well-posedness result is as follows.

\begin{lemma}[Local well-posedness of the NLH]\label{lem:LWP}
Suppose that $w$ satisfies \eqref{eq:w}. Choose $\epsilon=\epsilon(a)>0$ sufficiently small and set $r:=\frac{3}{2-a-\epsilon}$ and $\sigma:=1+a+2\epsilon$. Let $n$ be a nonnegative integer and fix $\hb\in(0,1]$. Then the following statements hold.
\begin{itemize}
\item[\textup{(i)}] \textup{(Existence and uniqueness)} For every $\gah_0\in\mathfrak{X}_{\sigma}^{n,r}$, there exists $T=T(\hb,\|\gah_0\|_{\mathfrak{X}_{\sigma}^{n,r}},n,$ $a,\epsilon)>0$ such that the NLH~\eqref{eq: NLH} admits a unique solution $\gah\in C_t([0,T];\mathfrak{X}_{\sigma}^{n,r})$ with $\gah(0)=\gah_0$. Moreover,
\[
\|\gah\|_{C_t([0,T];\mathfrak{X}_{\sigma}^{n,r})}+\|\rhh_{\gah}\|_{\mathcal{Y}_0^{n,r}([0,T])}\leq C_0\|\gah_0\|_{\mathfrak{X}_{\sigma}^{n,r}},
\]
where $C_0\geq2$ is independent of $\hb$.

\item[\textup{(ii)}] \textup{(Continuous dependence)} For every $L>0$, there exists $T=T(\hb,L,n,a,\epsilon)>0$ such that the map $\gah_0\mapsto(\gah,\rhh_{\gah})$ is Lipschitz continuous from the closed ball of radius $L$ about the origin in $\mathfrak{X}_{\sigma}^{n,r}$ into $C_t([0,T];\mathfrak{X}_{\sigma}^{n,r})\times\mathcal{Y}_0^{n,r}([0,T])$.

\item[\textup{(iii)}] \textup{(Blowup alternative)} Let $T_{\max}\in(0,\I]$ be the maximal forward existence time of the solution in \textup{(i)}. If $T_{\max}<\I$, then
\[
\lim_{t\nearrow T_{\max}}\|\gah(t)\|_{\mathfrak{X}_{\sigma}^{n,r}}=\I.
\]
\end{itemize}
\end{lemma}

\begin{remark}
The proof of Lemma~\ref{lem:LWP} estimates the two terms of the Hartree commutator separately, leaving the factor $\hb^{-1}$ in the Duhamel formula. The resulting local existence time may therefore depend on $\hb$. Local existence for each fixed $\hb$ suffices for the bootstrap argument in Section~\ref{subsec:proof}.
\end{remark}

\begin{proof}[Proof of Lemma \ref{lem:LWP}]
For $T,R>0$, to be chosen below, let
\[
E_{T,R}
:=
\Ck{(A,\zeta):
\|A\|_{C_t([0,T];\mathfrak{X}_{\sigma}^{n,r})}\leq R,
\quad
\|\zeta\|_{\mathcal{Y}_0^{n,r}([0,T])}\leq R}
\]
be the complete metric space equipped with the metric
\[
d\bigl((A,\zeta),(A',\zeta')\bigr)
:=
\|A-A'\|_{C_t([0,T];\mathfrak{X}_{\sigma}^{n,r})}
+
\|\zeta-\zeta'\|_{\mathcal{Y}_0^{n,r}([0,T])}.
\]
For convenience, we omit the time interval $[0,T]$ in the norm if there is no confusion. We define $\Gamma=(\Gamma_1,\Gamma_2)$ by
\[
\left\{
\begin{aligned}
\Gamma_1(A,\zeta)(t)
&:=
e^{\frac{it\hb}{2}\De}\gah_0e^{-\frac{it\hb}{2}\De}-
\frac{i}{\hb}\int_0^t
e^{\frac{i(t-t_1)\hb}{2}\De}
[V_\zeta(t_1),A(t_1)]
e^{-\frac{i(t-t_1)\hb}{2}\De}dt_1,
\\
\Gamma_2(A,\zeta)(t)
&:=\rhh_{\Gamma_1(A,\zeta)(t)},
\end{aligned}
\right.
\]
where $V_\zeta:=w*\zeta$. For $\alpha\in\Z_{\geq0}^3$ with $|\alpha|\leq n$, applying the quantum Leibniz rule (Lemma~\ref{lem: higher-order Leibniz rule}), we obtain
\[
\begin{aligned}
&\big\|\langle\hb\na_x\rangle^{\frac{\sigma}{2}}
\bna_x^\alpha\Gamma_1(A,\zeta)
\langle\hb\na_x\rangle^{\frac{\sigma}{2}}
\big\|_{C_t\mathfrak{L}^r}
\\
&\lesssim
\big\|\langle\hb\na_x\rangle^{\frac{\sigma}{2}}
\bna_x^\alpha\gah_0
\langle\hb\na_x\rangle^{\frac{\sigma}{2}}
\big\|_{\mathfrak{L}^r}+
\frac{1}{\hb}
\sum_{\alpha'+\alpha''=\alpha}
\int_0^T
\big\|\langle\hb\na_x\rangle^{\frac{\sigma}{2}}
(\pl_x^{\alpha'}V_\zeta)(t_1)
\langle\hb\na_x\rangle^{-\frac{\sigma}{2}}
\big\|_{\CB(L^2)}
\\
&\qquad\qquad\qquad\qquad\qquad\qquad\qquad\qquad\qquad\qquad\times
\big\|\langle\hb\na_x\rangle^{\frac{\sigma}{2}}
\bna_x^{\alpha''}A(t_1)
\langle\hb\na_x\rangle^{\frac{\sigma}{2}}
\big\|_{\mathfrak{L}^r}dt_1.
\end{aligned}
\]
The same estimate holds with $\mathfrak{L}^r$ replaced by $\mathfrak{L}^{r'}$. For the first factor in the above integral, we observe that by the fractional Leibniz rule,
\[\left\|\langle\hbar\nabla_x\rangle^{\frac\sigma2}(\partial_x^{\alpha'}V_\zeta)(t)\langle\hbar\nabla_x\rangle^{-\frac\sigma2}
\right\|_{\mathcal{B}(L^2)}\lesssim
\|V_\zeta(t)\|_{W_x^{n,\infty}}+\big\||\nabla_x|^{\frac\sigma2}V_\zeta(t)\big\|_{W_x^{n,\frac{6}{\sigma-2}}},
\]
and thus by Lemma \ref{lem:convolution I},
\[\|V_\zeta\|_{C_t W_x^{n,\infty}}+\big\||\nabla_x|^{\frac\sigma2} V_\zeta\big\|_{C_t W_x^{n,\frac{6}{\sigma-2}}}
\lesssim \|\zeta\|_{\mathcal{Y}_0^{n,r}}.\]
Consequently, we obtain 
\begin{align*}
\|\Gamma_1(A,\zeta)\|_{C_t \mathfrak{X}^{n,r}_{\sigma}}
\leq \|\gamma_0^\hbar\|_{\mathfrak{X}^{n,r}_{\sigma}} +\frac{CT}{\hbar} \|A\|_{C_t \mathfrak{X}^{n,r}_{\sigma}} \|\zeta\|_{\mathcal{Y}_0^{n,r}},
\end{align*}
where $C>0$ depends only on $n$, $\sigma$, and $w$. On the other hand, for the density part, by
\eqref{eq:density embedding 2}, we have
\begin{align*}
\|\Gamma_2(A,\zeta)\|_{\mathcal{Y}_0^{n,r}}
\leq C'\|\Gamma_1(A,\zeta)\|_{C_t\mathfrak{X}^{n,r}_{\sigma}}\leq C'\|\gamma_0^\hbar\|_{\mathfrak{X}^{n,r}_{\sigma}}
+\frac{CC'T}{\hbar} \|A\|_{C_t\mathfrak{X}^{n,r}_{\sigma}} \|\zeta\|_{\mathcal{Y}_0^{n,r}}.
\end{align*}
Thus, by choosing $R\gg\|\gah_0\|_{\mathfrak{X}_{\sigma}^{n,r}}$ and then $T=T(\hb,R,n,a)>0$ sufficiently small, we prove that $\Gamma$ maps $E_{T,R}$ into itself.

Applying the same estimates to the difference of two inputs gives
\begin{equation*}
d\big(\Gamma(A,\zeta),\Gamma(A',\zeta')\big) \lesssim \frac{TR}{\hbar} d\big((A,\zeta),(A',\zeta')\big).
\end{equation*}
Decreasing $T$ if necessary, we have that $\Gamma$ is a contraction.
The Banach fixed point theorem therefore gives a solution to \eqref{eq: NLH} with $\gamma^\hbar(0)=\gamma_0^\hbar$.
Uniqueness, continuous dependence, and the blowup alternative follow from the same standard argument.
\end{proof}

\subsection{Proof of Theorem \ref{th:uniform decay of NLH}}\label{subsec:proof}
In this subsection, we prove Theorem~\ref{th:uniform decay of NLH}.

\subsubsection{Global-in-time bounds}
Let $C\geq2$ and $\widetilde{\eta}>0$ be the constants from Lemma~\ref{lem:a priori}, and let $C_0\geq2$ be the constant from
Lemma~\ref{lem:LWP}.
After enlarging $C_0$ if necessary to bound the $\mathcal Y^{n,r}$-norm on $[0,T]$ by the local estimate for $T\leq1$, including when $n=0$, fix
$\hbar\in(0,1]$ and set
\begin{equation}\label{eq:initial data smallness}
\eta_*:=\frac{\widetilde{\eta}}{2^nCC_0},
\qquad \|\gamma_0^\hbar\|_{\mathfrak{W}_{\sigma}^{n,r} \cap\mathfrak{W}_{\sigma}^{n,r'}}
\leq\eta_*.
\end{equation}
Under the assumptions of Theorem~\ref{th:uniform decay of NLH}, by Lemma~\ref{lem:LWP}, there exists a maximal solution $\gamma^\hbar\in C_t([0,T_{\max});\mathfrak{X}^{n,r}_{\sigma})$. 
For the self-consistent choice $U=V^\hb$, we have $\ga_{V^\hbar}^\hb=\gah$ and $\widetilde{\ga}_{V^\hbar}^\hb=\widetilde{\ga}^\hb$ on the interval of existence. Define the bootstrap time by
\begin{align*}
T_*:=\sup\bigg\{0<T<T_{\max}: \|\rho_{\gamma^\hbar}^\hbar\|_{\mathcal{Y}^{n,r}([0,T])}
\leq 2^nCC_0 \|\gamma_0^\hbar\|_{\mathfrak{W}_{\sigma}^{n,r} \cap\mathfrak{W}_{\sigma}^{n,r'}} \bigg\}.
\end{align*}
This set is nonempty. Indeed, Lemma~\ref{lem:LWP} implies that, for all sufficiently small
$T\leq1$,
\begin{equation*}
\|\rho_{\gamma^\hbar}^\hbar\|_{\mathcal{Y}^{n,r}([0,T])}
\leq 2^nC_0\|\gamma_0^\hbar\|_{\mathfrak{X}^{n,r}_{\sigma}}
\leq 2^nCC_0 \|\gamma_0^\hbar\|_{\mathfrak{W}_{\sigma}^{n,r} \cap\mathfrak{W}_{\sigma}^{n,r'}}
\leq \widetilde{\eta},
\end{equation*}
where we used \eqref{eq:initial data smallness}.
For every $0<T<T_*$, the bootstrap bound and \eqref{eq:initial data smallness} give
\[
\|\rhh_{\gah}\|_{\mathcal Y^{n,r}([0,T])}\leq\widetilde\eta.
\]
Applying Lemma~\ref{lem:a priori} and letting $T\nearrow T_*$, we obtain
\begin{equation}\label{eq:consequence}
\|\widetilde{\gamma}^\hbar\|_{C_t([0,T_*);\mathfrak{W}_{\sigma}^{n,r}\cap\mathfrak{W}_{\sigma}^{n,r'})}
+\|\rho_{\gamma^\hbar}^\hbar\|_{\mathcal{Y}^{n,r}([0,T_*))}
\leq C\|\gamma_0^\hbar\|_{\mathfrak{W}_{\sigma}^{n,r} \cap \mathfrak{W}_{\sigma}^{n,r'}}.
\end{equation}
If $T_*<T_{\max}$, the improved density bound in
\eqref{eq:consequence}, together with the continuity of
\[
[0,T_{\max})\ni t \mapsto \nabla_x^k\rho_{\gamma^\hbar}^\hbar(t) \in L_x^r \cap L_x^{r'}, \qquad k=0,1,\ldots,n,
\]
contradicts the maximality of $T_*$, since $2^nC_0\geq2$.
If $T_*=T_{\max}<\infty$, then the first term in \eqref{eq:consequence}, together with the commutation of the free propagator with $\langle\hbar\nabla_x\rangle^{\frac\sigma2}$ and $\boldsymbol{\nabla}_x$, contradicts the blowup alternative in Lemma \ref{lem:LWP} $(iii)$.
Thus $T_*=T_{\max}=\infty$. Taking the supremum over $\hb\in(0,1]$ in \eqref{eq:consequence} and using \eqref{eq:initial data smallness} gives \eqref{eq:uniform bound}.

\subsubsection{Uniform-in-$\hbar$ scattering}
Let $n\geq1$. By \eqref{eq:uniform bound} and Corollary~\ref{cor:convolution}, the self-consistent choice $U=V^\hb$ satisfies \eqref{eq:assumption for V} on $[0,\I)$. Let $0\leq t\leq t'$, and let
$\alpha\in\mathbb{Z}_{\geq0}^6$ satisfy $|\alpha|\leq n-1$. The
Duhamel formula gives
\begin{align*}
\widetilde{\gamma}^\hbar(t')-\widetilde{\gamma}^\hbar(t)
=-\frac{i}{\hbar}\int_t^{t'}
\left[
e^{-\frac{it_1\hbar}{2}\Delta}V^\hbar(t_1)e^{\frac{it_1\hbar}{2}\Delta},
\widetilde{\gamma}^\hbar(t_1)
\right]dt_1.
\end{align*}
Hence, for $\hat{z}\in\{x,-i\hbar\nabla_x\}$,
\begin{align*}
&\left\|\langle\hat{z}\rangle^{\frac\sigma2} \boldsymbol{\nabla}_z^\alpha (\widetilde{\gamma}^\hbar(t')-\widetilde{\gamma}^\hbar(t))
\langle\hat{z}\rangle^{\frac\sigma2} \right\|_{\mathfrak{L}^r \cap\mathfrak{L}^{r'}}\\
&\lesssim \int_t^{t'}\frac{1}{\hbar}
\left\|\langle\hat{z}\rangle^{\frac\sigma2} \boldsymbol{\nabla}_z^\alpha \left[ e^{-\frac{it_1\hbar}{2}\Delta}V^\hbar(t_1)e^{\frac{it_1\hbar}{2}\Delta},
\widetilde{\gamma}^\hbar(t_1) \right] \langle\hat{z}\rangle^{\frac\sigma2} \right\|_{\mathfrak{L}^r \cap\mathfrak{L}^{r'}} dt_1.
\end{align*}
By Lemma~\ref{lem:remainder I}, the integrand is bounded by
\begin{align*}
&\sum_{\substack{\beta\in\mathbb{Z}_{\geq0}^3,\alpha'\in\mathbb{Z}_{\geq0}^6\\|\beta|+|\alpha'|=|\alpha|}}
\frac{\langle t_1\rangle^{|\beta|}}{\hbar}
\left\|\langle\hat{z}\rangle^{\frac\sigma2}\left[e^{-\frac{it_1\hbar}{2}\Delta}(\partial_x^\beta V^\hbar)(t_1)e^{\frac{it_1\hbar}{2}\Delta},
\boldsymbol{\nabla}_z^{\alpha'}\widetilde{\gamma}^\hbar(t_1)\right]\langle\hat{z}\rangle^{\frac\sigma2}
\right\|_{\mathfrak{L}^r \cap\mathfrak{L}^{r'}}.
\end{align*}
Here the leading term is included by taking $\beta=0$ and
$\alpha'=\alpha$. Since
$|\alpha'|+\max\{1,|\beta|\}\leq n$, part~\textup{(ii)} of
Proposition~\ref{prop:uniform weighted commutator estimates} gives
\begin{align*}
\frac{\langle t_1\rangle^{|\beta|}}{\hbar} \left\|\langle\hat{z}\rangle^{\frac\sigma2} \left[e^{-\frac{it_1\hbar}{2}\Delta}(\partial_x^\beta V^\hbar)(t_1)
e^{\frac{it_1\hbar}{2}\Delta}, \boldsymbol{\nabla}_z^{\alpha'}\widetilde{\gamma}^\hbar(t_1)
\right] \langle\hat{z}\rangle^{\frac\sigma2} \right\|_{\mathfrak{L}^r \cap\mathfrak{L}^{r'}}
\lesssim \frac{1}{\langle t_1\rangle^a} \|\gamma_0^\hbar\|_{\mathfrak{W}_{\sigma}^{n,r} \cap\mathfrak{W}_{\sigma}^{n,r'}}.
\end{align*}
Summing over $\hat{z}$ and $\alpha$, we obtain
\begin{align}\label{eq:n-1 difference}
\|\widetilde{\gamma}^\hbar(t')-\widetilde{\gamma}^\hbar(t)\|_{\mathfrak{W}_{\sigma}^{n-1,r}\cap\mathfrak{W}_{\sigma}^{n-1,r'}}
\lesssim \int_t^{t'}\frac{dt_1}{\langle t_1\rangle^a}
\|\gamma_0^\hbar\|_{\mathfrak{W}_{\sigma}^{n,r} \cap\mathfrak{W}_{\sigma}^{n,r'}}.
\end{align}
Since $a>1$, $\widetilde{\gamma}^\hbar(t)$ is Cauchy in $\mathfrak{W}_{\sigma}^{n-1,r} \cap\mathfrak{W}_{\sigma}^{n-1,r'}$ as $t\to\infty$.
Therefore, there exists
$\gamma_+^\hbar\in\mathfrak{W}_{\sigma}^{n-1,r} \cap\mathfrak{W}_{\sigma}^{n-1,r'}$ such that
\[
\widetilde{\gamma}^\hbar(t)\rightarrow\gamma_+^\hbar
\quad\text{in}\quad \mathfrak{W}_{\sigma}^{n-1,r} \cap \mathfrak{W}_{\sigma}^{n-1,r'}
\]
as $t\to \infty$. Letting the upper time tend to infinity in \eqref{eq:n-1 difference} gives
\begin{align*}
\|\widetilde{\gamma}^\hbar(t)-\gamma_+^\hbar\|_{\mathfrak{W}_{\sigma}^{n-1,r} \cap \mathfrak{W}_{\sigma}^{n-1,r'}}
\lesssim \frac{1}{\langle t\rangle^{a-1}} \|\gamma_0^\hbar\|_{\mathfrak{W}_{\sigma}^{n,r} \cap \mathfrak{W}_{\sigma}^{n,r'}}.
\end{align*}
Taking the supremum over $\hbar\in(0,1]$ and using \eqref{eq:initial data smallness} proves \eqref{eq:uniform scattering}.

\begin{proof}[Proof of Theorem~\ref{thm: global dynamics and scattering}]
Apply parts~\textup{(i)} and~\textup{(ii)} of Theorem~\ref{th:uniform decay of NLH} at the given order $n\geq1$.
\end{proof}

\section{Analysis of the intermediate classical flow}
\label{sec: classical flow}

We study the classical characteristic flow generated by the quantum force field and collect the classical estimates used in
Section~\ref{sec: Proof of the main theorem}.
For the flow generated by the quantum force, we assume that $a>1$ and the quantum mean-field potential satisfies
\begin{equation}\label{eq: uniform potential decay assumption}
\boxed{\quad
\max_{1\leq m\leq3}
\sup_{\hbar\in(0,1]}\sup_{t\geq0}
\langle t\rangle^{a+m}
\|V^\hbar(t)\|_{\dot W_x^{m,\infty}}
\lesssim\eta_*,
\quad}
\end{equation}
where $\eta_*>0$ is sufficiently small.
Only derivatives of the potential occur in the arguments below;
no bound on $V^\hbar$ itself is needed. The uniform second-order
wave-operator bounds use derivatives of order at most three.
For the Hartree potential in Theorem~\ref{thm: main theorem}, Corollary~\ref{cor:convolution} also gives $\nabla_x^4V^\hbar(t)\in L_x^\infty$, so $\nabla_x^3V^\hbar(t)$ has a Lipschitz representative. The
first-order bounds and the scattering statement below use only
the first two derivatives. The additional potential derivatives
needed for the quantum remainder will be specified in the next section.

\subsection{Classical wave operators}
\label{sec: classical wave operators}

Let $\mathbf E^\hbar=-\nabla_xV^\hbar$. For
$z=(x,p)\in\R^6$, define the characteristic flow
$\Phi_t^\hbar=(\Phi_{t;1}^\hbar,\Phi_{t;2}^\hbar)$ by
\begin{equation*}
\left\{
\begin{aligned}
\dot\Phi_{t;1}^\hbar(z)&=\Phi_{t;2}^\hbar(z),\\
\dot\Phi_{t;2}^\hbar(z)&=
\mathbf E^\hbar(t,\Phi_{t;1}^\hbar(z)),\\
\Phi_0^\hbar(z)&=z.
\end{aligned}
\right.
\end{equation*}
Equivalently,
\begin{equation}\label{eq: forward in time ODE, integral form}
\begin{aligned}
\Phi_{t;1}^\hbar(z)
&=x+tp+\int_0^t(t-t_1)
\mathbf E^\hbar(t_1,\Phi_{t_1;1}^\hbar(z))dt_1,\\
\Phi_{t;2}^\hbar(z)
&=p+\int_0^t
\mathbf E^\hbar(t_1,\Phi_{t_1;1}^\hbar(z))dt_1.
\end{aligned}
\end{equation}
The force and its first spatial derivatives are bounded, so this
flow is globally defined. It preserves volume because the vector
field $(p,\mathbf E^\hbar(t,x))$ has zero phase-space divergence.

\begin{definition}[Classical wave operators]
For $t\geq0$, let
$\Phi_t^{\mathrm{free}}(z)=(x+tp,p)$, and define
\begin{equation}\label{eq: finite-time wave operator definition}
\mathcal{W}_t^\hbar
:=(\Phi_t^{\mathrm{free}})^{-1}\circ\Phi_t^\hbar
=\bigl(\Phi_{t;1}^\hbar-t\Phi_{t;2}^\hbar,
        \Phi_{t;2}^\hbar\bigr).
\end{equation}
\end{definition}

This definition identifies an interacting trajectory with the free
trajectory having the same position and momentum at time $t$;
see \cite{Hong Pankavich 2025} for the classical scattering framework.
By \eqref{eq: forward in time ODE, integral form},
\begin{equation}\label{eq: finite-time wave operator definition, integral form}
\mathcal{W}_t^\hbar(z)
=z+\int_0^t
\begin{bmatrix}-t_1\mathbb I_3\\ \mathbb I_3\end{bmatrix}
\mathbf E^\hbar(t_1,\Phi_{t_1;1}^\hbar(z))dt_1.
\end{equation}
Each $\mathcal{W}_t^\hbar$ is a volume-preserving diffeomorphism.
The identity
\[
\Phi_{t;1}^\hbar
=\mathcal{W}_{t;1}^\hbar+t\mathcal{W}_{t;2}^\hbar
\]
will be used repeatedly.

\begin{lemma}[Bounds for the classical wave operators]\label{lemma: wave operator bound}
Assume \eqref{eq: uniform potential decay assumption} and that $\nabla_x^3V^\hbar(t,\cdot)$ is continuous for each $t\geq0$. Then, for every
$t\geq0$ and $0<\hbar\leq1$,
\begin{align}
&\|\mathcal{W}_t^\hbar-\mathrm{Id}\|_{C_z}
+\|(\mathcal{W}_t^\hbar)^{-1}-\mathrm{Id}\|_{C_z}
\lesssim\eta_*\min\{1,t\},
\label{eq: wave operator bound}\\
&\|\nabla_z\mathcal{W}_t^\hbar-\mathbb I_6\|_{C_z}
+\|\nabla_z(\mathcal{W}_t^\hbar)^{-1}-\mathbb I_6\|_{C_z}
\lesssim\eta_*\min\{1,t\},
\label{eq: first-order wave operator bound}\\
&\|\nabla_z^2\mathcal{W}_t^\hbar\|_{C_z}
+\|\nabla_z^2(\mathcal{W}_t^\hbar)^{-1}\|_{C_z}
\lesssim\eta_*\min\{1,t\}.\nonumber 
\end{align}
The implicit constants are independent of $t$ and $\hbar$.
\end{lemma}

\begin{proof}
The integral formula gives
\[
\|\mathcal{W}_t^\hbar-\mathrm{Id}\|_{C_z}
\lesssim\eta_*\int_0^t\langle t_1\rangle^{-a}dt_1
\lesssim\eta_*\min\{1,t\}.
\]
If
\begin{equation*}
\widetilde z=(\mathcal{W}_t^\hbar)^{-1}(z),
\end{equation*}
then
$|(\mathcal{W}_t^\hbar)^{-1}(z)-z|
=|\widetilde z-\mathcal{W}_t^\hbar(\widetilde z)|$.
This proves the inverse bound in
\eqref{eq: wave operator bound}.

Differentiating the integral formula gives
\begin{equation*}
\nabla_z\mathcal{W}_t^\hbar
=\mathbb I_6+\int_0^t
\begin{bmatrix}-t_1\mathbb I_3\\ \mathbb I_3\end{bmatrix}
\nabla_x\mathbf E^\hbar(t_1,\Phi_{t_1;1}^\hbar)
\nabla_z\Phi_{t_1;1}^\hbar dt_1.
\end{equation*}
Since
$\|\nabla_z\Phi_{t_1;1}^\hbar\|_{C_z}
\lesssim\langle t_1\rangle
\|\nabla_z\mathcal{W}_{t_1}^\hbar\|_{C_z}$,
we obtain
\[
\|\nabla_z\mathcal{W}_t^\hbar-\mathbb I_6\|_{C_z}
\lesssim\eta_*\int_0^t\langle t_1\rangle^{-a}
\left(1+\|\nabla_z\mathcal{W}_{t_1}^\hbar-\mathbb I_6\|_{C_z}\right)dt_1.
\]
Gr\"onwall's inequality proves the forward first-order bound.
Moreover,
\begin{equation*}
\nabla_z(\mathcal{W}_t^\hbar)^{-1}(z)
=\bigl(\nabla_z\mathcal{W}_t^\hbar(\widetilde z)\bigr)^{-1}.
\end{equation*}
For sufficiently small $\eta_*$, the matrix on the right is
uniformly close to $\mathbb I_6$, which proves the inverse
first-order bound.

Since the force is twice continuously differentiable in space, we may differentiate once more. For $u,v\in\R^6$, this gives
\[
\begin{aligned}
\nabla_z^2\mathcal{W}_t^\hbar(z)[u,v]
=\int_0^t
\begin{bmatrix}-t_1\mathbb I_3\\ \mathbb I_3\end{bmatrix}
\Bigl\{&
\nabla_x^2\mathbf E^\hbar(t_1,\Phi_{t_1;1}^\hbar(z))
[\nabla_z\Phi_{t_1;1}^\hbar(z)u,
 \nabla_z\Phi_{t_1;1}^\hbar(z)v]\\
&+\nabla_x\mathbf E^\hbar(t_1,\Phi_{t_1;1}^\hbar(z))
\nabla_z^2\Phi_{t_1;1}^\hbar(z)[u,v]\Bigr\}dt_1.
\end{aligned}
\]
Here, $\nabla^2F(z)[u,v]$ denotes the Hessian of $F$,
viewed as a bilinear map, applied to $(u,v)$.
The preceding bounds imply
\[
\|\nabla_z^2\mathcal{W}_t^\hbar\|_{C_z}
\lesssim\eta_*\int_0^t\langle t_1\rangle^{-a}
\left(1+\|\nabla_z^2\mathcal{W}_{t_1}^\hbar\|_{C_z}\right)dt_1.
\]
A further application of Gr\"onwall's inequality gives the
forward second-order estimate.
The inverse-Hessian formula is
\[
\begin{aligned}
\nabla_z^2(\mathcal{W}_t^\hbar)^{-1}(z)[u,v]
&=-\nabla_z(\mathcal{W}_t^\hbar)^{-1}(z)
\nabla_z^2\mathcal{W}_t^\hbar(\widetilde z)
\left[\nabla_z(\mathcal{W}_t^\hbar)^{-1}(z)u,\nabla_z(\mathcal{W}_t^\hbar)^{-1}(z)v\right].
\end{aligned}
\]
The bounds for the forward Hessian and the inverse Jacobian now give the inverse Hessian estimate.
\end{proof}

The following scattering statement applies to either a quantum-force
characteristic flow or the self-consistent Vlasov flow. Only
zeroth-order convergence of the wave operators is needed below.

\begin{lemma}[Scattering of the classical wave operators]
\label{lemma: scattering of classical wave operator}
Let $\Phi_t^\hbar$ be the characteristic flow generated by a
force field $\mathbf E^\hb(t,x)$ that is continuously differentiable in $x$, and set
$\mathcal{W}^\hb_t=(\Phi_t^{\mathrm{free}})^{-1}\circ\Phi^\hb_t$.
Suppose that
\[
\sup_{t\geq0}
\left(
\langle t\rangle^{a+1}\|\mathbf E^\hb(t)\|_{L_x^\infty}
+\langle t\rangle^{a+2}\|\nabla_x\mathbf E^\hb(t)\|_{L_x^\infty}
\right)\lesssim\eta_*
\]
for $a>1$ and sufficiently small $\eta_*>0$. Then,
\begin{equation*}
\mathcal{W}^\hb_\infty:=\lim_{t\to\infty}\mathcal{W}^\hb_t
\end{equation*}
is a volume-preserving $C^1$ diffeomorphism, and
\begin{equation*}
\|\mathcal{W}^\hb_t-\mathcal{W}^\hb_\infty\|_{C_z}
+\|(\mathcal{W}^\hb_t)^{-1}-(\mathcal{W}^\hb_\infty)^{-1}\|_{C_z}
\lesssim\eta_*\langle t\rangle^{1-a}.
\end{equation*}
The first-order bounds in Lemma~\ref{lemma: wave operator bound}
hold for these maps and their inverses, including at $t=\infty$.
\end{lemma}

\begin{proof}
The proofs of \eqref{eq: wave operator bound} and
\eqref{eq: first-order wave operator bound} use precisely the
assumed bounds on $\mathbf E^\hb$ and $\nabla_x\mathbf E^\hb$,
so they apply to $\mathcal{W}^\hbar_t$. In particular,
$\|\nabla_z\Phi_{t;1}^\hb\|_{C_z}\lesssim\langle t\rangle$.
The integral formula for $\mathcal{W}_t^\hb$ and its first derivative
therefore converge uniformly as $t\to\infty$. Their limit is
$C^1$, and
\begin{equation*}
\|\mathcal{W}_t^\hb-\mathcal{W}^\hb_\infty\|_{C_z}
\lesssim\eta_*\int_t^\infty\langle t_1\rangle^{-a}dt_1
\lesssim\eta_*\langle t\rangle^{1-a}.
\end{equation*}
Since $\mathcal{W}^\hb_\infty-\mathrm{Id}$ is bounded and has
Lipschitz constant less than one, the contraction mapping theorem
makes $\mathcal{W}^\hb_\infty$ globally invertible. Its derivative
is uniformly invertible, and
$\det\nabla_z\mathcal{W}^\hb_\infty
=\lim_{t\to\infty}\det\nabla_z\mathcal{W}^\hb_t=1$.
Finally, the mean-value theorem gives
\[
\|(\mathcal{W}^\hb_t)^{-1}-(\mathcal{W}^\hb_\infty)^{-1}\|_{C_z}
\leq\|\nabla_z(\mathcal{W}_t^\hb)^{-1}\|_{C_z}
\|\mathcal{W}^\hb_t-\mathcal{W}^\hb_\infty\|_{C_z}.
\]
This proves the claimed inverse convergence without differentiating
the difference of the inverse maps.
\end{proof}

We will also use the following consequence of bounded displacement:
\begin{equation*}
\langle\mathcal{W}_{t;1}^\hbar(z)\rangle
\sim\langle x\rangle,
\qquad
\langle\mathcal{W}_{t;2}^\hbar(z)\rangle
\sim\langle p\rangle.
\end{equation*}
The same comparisons hold for the inverse maps, uniformly in
$0<\hbar\leq1$ and $t\geq0$.
In particular, composition with these finite-time maps preserves
polynomially weighted Sobolev norms of order at most two, with
uniform constants. For orders between zero and one, only their
first-derivative bounds are needed.

\subsection{Analogous results for the Vlasov equation}
\label{sec: Analogous results for the Vlasov equation}

For the classical potential $V=w*\rho_f$, let
$\mathbf E=-\nabla_xV$ and define
\begin{equation*}
\left\{
\begin{aligned}
\dot\Phi_{t;1}(z)&=\Phi_{t;2}(z),\\
\dot\Phi_{t;2}(z)&=\mathbf E(t,\Phi_{t;1}(z)),\\
\Phi_0(z)&=z
\end{aligned}
\right.
\end{equation*}
and set
$\mathcal{W}_t=(\Phi_t^{\mathrm{free}})^{-1}\circ\Phi_t$. The following proposition collects the Vlasov estimates needed in the next section. Its proof adapts the wave-operator arguments of \cite[Sections~3.3 and~4.1]{Hong Pankavich 2025} and the characteristic iteration of \cite[Section~2.1]{Hong Pankavich 2026} to the weighted $W_z^{1,r}\cap W_z^{1,r'}$ setting. A proof sketch is provided in Appendix~\ref{app:classical-dynamics}.

\begin{proposition}[Classical dynamics and scattering]
\label{prop:classical-dynamics-for-comparison}
Assume \eqref{eq:w}, and let $\epsilon=\epsilon(a)>0$ be sufficiently small. Then, there exists $\eta_*=\eta_*(a,\epsilon)>0$ such that if $f_0$ is nonnegative and 
\begin{equation}\label{eq:density-comparison-classical-assumption}
\|\langle z\rangle^{1+a+2\epsilon}f_0\|_{W_z^{1,r}(\mathbb{R}^6)\cap W_z^{1,r'}(\mathbb{R}^6)}
\leq\eta_*,
\end{equation}
where $r:=\frac{3}{2-a-\epsilon}$, then the Vlasov equation~\eqref{eq: Vlasov} has a unique global distributional solution $f(t)$ with $f(0)=f_0$ in the weighted Sobolev class of \textup{(i)}, satisfying the following properties.

\begin{itemize}
    \item[\textup{(i)}] (Global-in-time bounds) The free-transport profile satisfies
\[
\sup_{t\geq0}
\|\langle z\rangle^{1+a+2\epsilon}f(t,x+tp,p)\|_{W_z^{1,r}(\mathbb{R}^6)\cap W_z^{1,r'}(\mathbb{R}^6)}
\lesssim\eta_*,
\]
and the mean-field potential $V=w*\rh_f$ obeys
\begin{equation}\label{eq: decay of Vlasov potential}
\max_{m=1,2}\sup_{t\geq0}\Big(
\langle t\rangle^{a+m}\|V(t)\|_{\dot W_x^{m,\I}(\mathbb{R}^3)}
\Big)\lesssim\eta_*.
\end{equation}
\item[\textup{(ii)}] (Characteristic flow bounds)
For every $t\geq0$, the maps $\Phi_t$ and $\mathcal{W}_t$ and their inverses are volume-preserving $C^1$ diffeomorphisms in $\mathbb{R}^6$. Moreover, $f(t)=(\Phi_t)_\#f_0$, $f(t,x+tp,p)=f_0\bigl(\mathcal{W}_t^{-1}(z)\bigr)$ and
\[
\sup_{t\geq0}
\left(
\|\mathcal{W}_t-\mathrm{Id}\|_{C_z^1}
+
\|\mathcal{W}_t^{-1}-\mathrm{Id}\|_{C_z^1}
\right)
\lesssim\eta_*.
\]
\item[\textup{(iii)}] The scattering state $f_+:=f_0\circ\mathcal{W}_\infty^{-1}$ belongs to $L_z^2(\mathbb{R}^6)$ and satisfies
\[
\|f(t,x+tp,p)-f_+\|_{L_z^2(\mathbb{R}^6)}
\lesssim\frac{\eta_*^2}{\langle t\rangle^{a-1}},
\]
where $\mathcal{W}_\infty$ is given by Lemma~\ref{lemma: scattering of classical wave operator}.
\end{itemize}

\end{proposition}

\section{Long-time semiclassical dynamics and comparison of scattering states}
\label{sec: Proof of the main theorem}

In this section, we compare the quantum and classical densities in $L^r_x\cap L^{r'}_x$, where $r=\frac{3}{2-a-\epsilon}$. 
Take $a,\epsilon,\sigma$ as in Theorem~\ref{thm: main theorem}, so that $2<\sigma<3$ and $a+\frac{\sigma}{2}<3$. Note that
\[
a-\frac{1}{2}+\epsilon=\frac{3}{2}-\frac{3}{r}\in\left(\frac{1}{2},\frac{3}{2}\right).
\]
Adding the two estimates of Lemma~\ref{lem:heat-regularized-Wigner} gives, for every nonnegative integer $j$ and $0\leq\sigma\leq4$,
\[
\|\Wig[A]\|_{W_\sigma^{j,2}}\lesssim_{j,\sigma}
\|A\|_{\mathfrak W_\sigma^{j,2}}+\hb^2\|A\|_{\mathfrak W_\sigma^{j+2,2}}.
\]
We continue to write $z=(x,p)$, with $\langle z\rangle=(1+|x|^2+|p|^2)^{\frac{1}{2}}$. All fractional Sobolev spaces below are the usual inhomogeneous Bessel-potential spaces.

Let $\gah$ and $f$ be the solutions furnished by Theorem~\ref{th:uniform decay of NLH} and Proposition~\ref{prop:classical-dynamics-for-comparison}, respectively. The comparison uses \eqref{eq: uniform potential decay assumption} and \eqref{eq: decay of Vlasov potential}, together with the following bounds, which hold under the hypotheses of Theorem~\ref{thm: main theorem}. For the higher derivatives of $V^\hb$, we use
\begin{equation}\label{eq:remainder-potential-decay-density}
\max_{4\leq m\leq5} \sup_{0<\hbar\leq1}\sup_{t\geq0} \langle t\rangle^{a+m} \|V^\hbar(t)\|_{\dot W_x^{m,\infty}} \lesssim\eta_*.
\end{equation}
By Corollary~\ref{cor:convolution}, these bounds follow from \eqref{eq:uniform bound} with $n\geq4$. We also use the profile bound
\begin{equation}\label{eq:density-comparison-quantum-assumption}
\sup_{0<\hbar\leq1}\sup_{t\geq0}\|\widetilde\gamma^\hbar(t)\|_{\mathfrak{W}_{\sigma}^{5,2}}\lesssim\eta_*.
\end{equation}
Since $n\geq5$, we may apply Theorem~\ref{th:uniform decay of NLH} at order five, decreasing $\eta_*$ if necessary. Interpolating the scaled Schatten $r$- and $r'$-norms in \eqref{eq:uniform bound} for each weighted commutator of order at most five yields \eqref{eq:density-comparison-quantum-assumption}.

\subsection{Reduction of the quantum density}
\label{sec: reduction of the quantum density}

\begin{proposition}[Reduction of the quantum density]
\label{prop:density-comparison-initial-Wigner}
Under the assumptions above, for every $0<\hbar\leq1$, we have
\begin{equation}\label{eq:density-comparison-weighted-r}
\begin{aligned}
\|\rho_{\gamma^\hbar}^\hbar(t)-\rho_f(t)\|_{\mathcal{Y}^{0,r}([0,\infty))}
\lesssim\|\mathbf{Wig}^\hbar[\gamma_0^\hbar]-f_0\|_{W_\sigma^{a-\frac{1}{2}+\epsilon,2}} +\hbar^2\eta_*^2.
\end{aligned}
\end{equation}
\end{proposition}

\begin{lemma}[Free-density estimate]
\label{lem:mixed-embedding-r-density}
Let $2\leq r<\I$, and suppose that $F\in L_x^1(L_p^r\cap L_p^{r'})\cap L_p^1(L_x^r\cap L_x^{r'})$. Then
\begin{equation}\label{eq:free-density-r-bound}
\|\rho_{(\Phi_t^{\mathrm{free}})_\#F}\|_{\mathcal{Y}^{0,r}([0,\infty))}
\lesssim\|F\|_{L_x^1(L_p^r\cap L_p^{r'})}+\|F\|_{L_p^1(L_x^r \cap L_x^{r'})}.
\end{equation}
For complex-valued $F$, we use the same norm for its density.
\end{lemma}

\begin{proof}
For $q\in\{r,r'\}$, Minkowski's inequality gives the first bound below for $t\geq0$; for $t>0$, the change of variables $y=x-tp$ gives the second:
\[
\|\rho_{(\Phi_t^{\mathrm{free}})_\#F}\|_{L_x^q}\leq\|F\|_{L_p^1L_x^q},\qquad \|\rho_{(\Phi_t^{\mathrm{free}})_\#F}\|_{L_x^q}\leq t^{-\frac{3}{q'}}\|F\|_{L_x^1L_p^q}.
\]

Using the first bound for $0\leq t\leq1$ and the second for $t\geq1$ yields \eqref{eq:free-density-r-bound}. Continuity in time follows by approximation by smooth compactly supported functions.
\end{proof}

\begin{lemma}[Bound for the classical wave operators]\label{lem:weighted bound for classical wave operator}
Let $\sigma\ge 0$.
Assume that $V^\hb$ satisfies \eqref{eq: uniform potential decay assumption} and that $\nabla_x^3V^\hb(t,\cdot)$ is continuous for each $t\geq0$.
Let $\mathcal W_t^\hb$ be the corresponding classical wave operator.
Then,
\[
\sup_{t\ge0}\Big(\|(\CW^\hb_t)_\#F\|_{W^{2,2}_\sigma} + \|((\CW_t^\hb)^{-1})_\#F\|_{W^{2,2}_\sigma} \Big)
\ls \|F\|_{W^{2,2}_\sigma}.
\]
\end{lemma}

\begin{proof}
By Lemma \ref{lemma: wave operator bound},
\[
\sup_{t\ge0}\Bigl(
    \|\CW^\hb_t-\mathrm{Id}\|_{L^\infty_z}
    +\|\nabla_z((\CW_t^\hb)^{-1})\|_{L^\infty_z}
    +\|\nabla_z^2((\CW_t^\hb)^{-1})\|_{L^\infty_z}\Bigr)
    \ls 1
\]
and hence
\[
\langle \CW_{t}^\hb(z)\rangle
\sim \langle z\rangle.
\]
Since $\CW_t^\hb$ preserves volume, $(\CW_t^\hb)_\#F=F\circ (\CW_t^\hb)^{-1}$.
The weak chain rule and the preceding derivative bounds give
\begin{align*}
&|\nabla_z(F\circ(\CW_t^\hb)^{-1})(z)|
\ls |(\nabla_zF)((\CW_t^\hb)^{-1}(z))|,\\
&|\nabla_z^2(F\circ(\CW_t^\hb)^{-1})(z)|
\ls |(\nabla_z^2F)((\CW_t^\hb)^{-1}(z))|+|(\nabla_zF)((\CW_t^\hb)^{-1}(z))|.
\end{align*}
Consequently, by a change of variables using $\det\nabla_z\CW_t^\hbar=1$,
\begin{align*}
\|(\CW^\hb_t)_\#F\|_{W^{2,2}_\sigma}
&\ls \sum_{|\alpha|\le2}\left(\int_{\mathbb R^6}\bigl(\langle x\rangle^{2\sigma}+\langle p\rangle^{2\sigma}\bigr) |(\partial_z^\alpha F)((\CW_t^\hb)^{-1}(z))|^2dz\right)^{1/2}\\
&\sim_\sigma \sum_{|\alpha|\le2}\left(\int_{\mathbb R^6}\bigl(\langle \CW^\hb_{t;1}(z)\rangle^{2\sigma}+\langle \CW^\hb_{t;2}(z)\rangle^{2\sigma}\bigr)|\partial_z^\alpha F(z)|^2dz\right)^{1/2}\\
&\ls \sum_{|\alpha|\le2}\left(\|\langle x\rangle^\sigma\partial_z^\alpha F\|_{L^2_z}+\|\langle p\rangle^\sigma\partial_z^\alpha F\|_{L^2_z}\right)
\sim \|F\|_{W^{2,2}_\sigma},
\end{align*}
uniformly for $t\ge0$. The same argument with $\CW^\hb_t$ and $(\CW_t^\hb)^{-1}$ interchanged gives the bound for $((\CW_t^\hb)^{-1})_\#F$.
\end{proof}

Recall that $f_{\mathrm{wig}}^\hbar :=\mathbf{Wig}^\hbar[\gamma^\hbar]$ satisfies
\begin{equation}\label{eq:Wigner-transformed-NLH}
\partial_t f_{\mathrm{wig}}^\hbar+p\cdot\nabla_x f_{\mathrm{wig}}^\hbar +\mathbf E^\hbar\cdot\nabla_p f_{\mathrm{wig}}^\hbar =-i\mathcal{R}^\hbar[V^\hbar;\gamma^\hbar],
\end{equation}
where $V^\hbar=w*\rho_{\gamma^\hbar}^\hbar$ and $\mathbf E^\hbar=-\nabla_xV^\hbar$; see \cite[Lemma~5.6]{Hadama Hong 2025}. Our remainder convention is
\begin{equation*}
\begin{aligned}
\mathcal{R}^\hbar[V;\gamma](z) &:=\hbar^2\mathcal F_{y\to p} \left[\mathcal{Q}^\hbar[V](x,y) \gamma\left(x+\frac{\hbar y}{2},x-\frac{\hbar y}{2}\right)\right],\\
\mathcal{Q}^\hbar[V](x,y) &:=V\left(x+\frac{\hbar y}{2}\right) -V\left(x-\frac{\hbar y}{2}\right) -\hbar\nabla_xV(x)\cdot y.
\end{aligned}
\end{equation*}
Here $(\mathcal F_{y\to p}G)(p):=\int_{\R^3}e^{-iy\cdot p}G(y)\,dy$.

\begin{lemma}[Centered-difference remainder]\label{lem:Q-derivative-bounds}
Let $V\in C^3(\R^3)$ with $\nabla_x^3V\in L^\infty$. For $|\beta|\leq3$,
\begin{equation*}
|\partial_y^\beta\mathcal{Q}^\hbar[V](x,y)| \lesssim\hbar^3|y|^{3-|\beta|}\|\nabla_x^3V\|_{L_x^\infty}.
\end{equation*}
If also $\nabla_xV,\nabla_x^2V\in L^\infty$, then
\begin{equation}\label{eq:Q-first-order-bounds}
|\partial_y^\beta\mathcal{Q}^\hbar[V](x,y)|\lesssim
\begin{cases}
\hbar|y|\|\nabla_xV\|_{L_x^\infty},&|\beta|=0,\\
\hbar\|\nabla_xV\|_{L_x^\infty},&|\beta|=1,\\
\hbar^{|\beta|}\|\nabla_x^{|\beta|}V\|_{L_x^\infty},&2\leq|\beta|\leq3.
\end{cases}
\end{equation}
The constants are independent of $0<\hbar\leq1$.
\end{lemma}

\begin{proof}
For $\beta=0$, the fundamental theorem of calculus twice gives
\[
\begin{aligned}
\mathcal{Q}^\hbar[V](x,y) &=\frac{\hbar}{2}\int_{-1}^1 \left[(y\cdot\nabla_x)V\left(x+\frac{\hbar\theta_1y}{2}\right) -(y\cdot\nabla_x)V(x)\right]d\theta_1\\
&=\frac{\hbar^2}{4}\int_{-1}^1\int_0^{\theta_1} (y\cdot\nabla_x)^2V\left(x+\frac{\hbar\theta_2y}{2}\right) d\theta_2 d\theta_1.
\end{aligned}
\]
The quadratic contribution vanishes because
\begin{equation*}
\int_{-1}^1\int_0^{\theta_1}(y\cdot\nabla_x)^2V(x) d\theta_2 d\theta_1 =(y\cdot\nabla_x)^2V(x)\int_{-1}^1\theta_1d\theta_1=0.
\end{equation*}
Subtract this term inside the preceding integral and apply the fundamental theorem of calculus once more. Then
\begin{equation*}
\begin{aligned}
\mathcal{Q}^\hbar[V](x,y) &=\frac{\hbar^3}{8}\int_{-1}^1\int_0^{\theta_1} \int_0^{\theta_2}(y\cdot\nabla_x)^3V \left(x+\frac{\hbar\theta_3y}{2}\right) d\theta_3 d\theta_2 d\theta_1\\
&=\frac{\hbar^3}{16}\int_{-1}^1(1-|\theta|)^2 (y\cdot\nabla_x)^3V\left(x+\frac{\hbar\theta y}{2}\right)d\theta.
\end{aligned}
\end{equation*}
This proves the case $\beta=0$. For $|\beta|=1$, differentiate the original definition:
\[
\partial_y^\beta\mathcal{Q}^\hbar[V](x,y) =\frac{\hbar}{2}\left[ \partial_x^\beta V\left(x+\frac{\hbar y}{2}\right) +\partial_x^\beta V\left(x-\frac{\hbar y}{2}\right) -2\partial_x^\beta V(x)\right].
\]
The second-order centered Taylor estimate gives $C\hbar^3|y|^2\|\nabla_x^3V\|_{L_x^\infty}$. For $|\beta|=2$, the derivative is
\[
\frac{\hbar^2}{4}\left[ \partial_x^\beta V\left(x+\frac{\hbar y}{2}\right) -\partial_x^\beta V\left(x-\frac{\hbar y}{2}\right)\right],
\]
which is bounded by $C\hbar^3|y|\|\nabla_x^3V\|_{L_x^\infty}$. For $|\beta|=3$, direct differentiation gives the sum of the two third derivatives, multiplied by $\left(\frac{\hbar}{2}\right)^3$.
The bounds in \eqref{eq:Q-first-order-bounds} follow by taking absolute values in the first integral representation when $\beta=0$, and in the displayed derivative formulas when $1\leq|\beta|\leq3$.
\end{proof}

\begin{lemma}[Weighted Sobolev estimate for the quantum remainder]\label{lem:weighted-remainder-density}
Under the assumptions of this section, with $\sigma=1+a+2\epsilon$,
\[
\left\|\mathcal R^\hbar[V^\hbar;\gamma^\hbar](t,x+tp,p)\right\|_{W_\sigma^{2,2}}
\lesssim_{a,\epsilon}\frac{\hbar^2\eta_*}{\langle t\rangle^a}
\|\widetilde\gamma^\hbar(t)\|_{\mathfrak{W}_{\sigma}^{5,2}}.
\]
\end{lemma}

\begin{proof}
We fix $t\geq0$ and the potential $V^\hbar(t)$. The remainder is then linear in its profile input, and the estimates below apply to arbitrary smooth kernels. The general case follows by approximation.

\textbf{Step 1: Reduction to zeroth-order estimates.} We first assume
\begin{equation}\label{eq:no derivative}
\|\mathcal R^\hbar[V^\hbar;\gamma^\hbar](t,x+tp,p)
\|_{W_m^{0,2}}\lesssim_m\hbar^2\langle t\rangle^3
\|\nabla_x^3V^\hbar(t)\|_{L_x^\infty}
\|\Wig[\widetilde\gamma^\hbar(t)]
\|_{W_m^{3,2}}
\end{equation}
for $m=2,3$. We prove this estimate in Step~2.
Since
\[
\begin{aligned}
\partial_{x_i}\mathcal R^\hbar[V^\hbar;\gamma^\hbar](t,x+tp,p)
&=\mathcal R^\hbar[\partial_{x_i}V^\hbar;\gamma^\hbar](t,x+tp,p)
+\mathcal R^\hbar[V^\hbar;\boldsymbol{\nabla}_{x_i}\gamma^\hbar](t,x+tp,p),\\
\partial_{p_i}\mathcal R^\hbar[V^\hbar;\gamma^\hbar](t,x+tp,p)
&=t\mathcal R^\hbar[\partial_{x_i}V^\hbar;\gamma^\hbar](t,x+tp,p)\\
&\qquad +\mathcal R^\hbar[V^\hbar; (\boldsymbol{\nabla}_{p_i}+t\boldsymbol{\nabla}_{x_i})\gamma^\hbar](t,x+tp,p)
\end{aligned}
\]
and
\[
\begin{aligned}
&\Wig[\boldsymbol{\nabla}_{x_i}\gamma^\hbar(t)](x+tp,p)
=\partial_{x_i}\Wig[\widetilde\gamma^\hbar(t)](x,p),\\
&\Wig[(\boldsymbol{\nabla}_{p_i}+t\boldsymbol{\nabla}_{x_i})\gamma^\hbar(t)](x+tp,p)
=\partial_{p_i}\Wig [\widetilde\gamma^\hbar(t)](x,p),
\end{aligned}
\]
it follows from \eqref{eq:no derivative}, \eqref{eq: uniform potential decay assumption}, and \eqref{eq:remainder-potential-decay-density} that
\[
\begin{aligned}
\|\mathcal R^\hbar[V^\hbar;\gamma^\hbar](t,x+tp,p)\|_{W_m^{2,2}}
&\lesssim_m\hbar^2\sum_{\ell=0}^{2}\langle t\rangle^{3+\ell}\|\nabla_x^{3+\ell}V^\hbar(t)\|_{L_x^\infty}\|\Wig[\widetilde\gamma^\hbar(t)]\|_{W_m^{5-\ell,2}}\\
&\lesssim_m\frac{\hbar^2\eta_*}{\langle t\rangle^a}\|\Wig[\widetilde\gamma^\hbar(t)]\|_{W_m^{5,2}}.
\end{aligned}
\]
Thus, interpolating between $m=2$ and $m=3$, we obtain
\begin{equation}\label{eq:cubic-profile-remainder-density}
\|\mathcal R^\hbar[V^\hbar;\gamma^\hbar](t,x+tp,p)\|_{W_\sigma^{2,2}}
\lesssim_{a,\epsilon}\frac{\hbar^2\eta_*}{\langle t\rangle^a}
\|\Wig[\widetilde\gamma^\hbar(t)]\|_{W_\sigma^{5,2}}.
\end{equation}
We also use the following zeroth-order estimate, proved in Step~2 using \eqref{eq:Q-first-order-bounds}:
\begin{equation}\label{eq:first-order-remainder-no-derivative}
\begin{aligned}
&\|\mathcal R^\hbar[V^\hbar;\gamma^\hbar](t,x+tp,p)\|_{W_m^{0,2}}\\
&\lesssim_m\langle t\rangle\|\nabla_xV^\hbar(t)\|_{L_x^\infty}\|\Wig[\widetilde\gamma^\hbar(t)]\|_{W_m^{1,2}}\\
&\quad+\sum_{\ell=2}^m\hbar^{\ell-1}\langle t\rangle^{\ell}\|\nabla_x^{\ell}V^\hbar(t)\|_{L_x^\infty}\|\Wig[\widetilde\gamma^\hbar(t)]\|_{W_m^{0,2}}.
\end{aligned}
\end{equation}
Applying up to two profile derivatives to \eqref{eq:first-order-remainder-no-derivative} requires potential derivatives of order at most $m+2\leq5$. The potential decay assumptions, $0<\hbar\leq1$, and interpolation between $m=2$ and $m=3$ therefore give
\begin{equation}\label{eq:first-order-profile-remainder-density}
\|\mathcal R^\hbar[V^\hbar;\gamma^\hbar](t,x+tp,p)\|_{W_\sigma^{2,2}}
\lesssim_{a,\epsilon}\frac{\eta_*}{\langle t\rangle^a}
\|\Wig[\widetilde\gamma^\hbar(t)]\|_{W_\sigma^{3,2}}.
\end{equation}

\noindent \textbf{Step 2: Proof of the zeroth-order estimates.}
Let $m\in\{2,3\}$.
We have
\begin{equation}\label{eq:shifted-Wigner-kernel-density}
\begin{aligned}
\mathbf{Wig}^\hbar[\widetilde\gamma^\hbar(t)](z)&=\mathbf{Wig}^\hbar[\gamma^\hbar(t)](x+tp,p)\\
&=\hbar^3\int_{\R^3}e^{-ip\cdot y}\gamma^\hbar\left(t,x+tp+\frac{\hbar y}{2},x+tp-\frac{\hbar y}{2}\right)dy
\end{aligned}
\end{equation}
and hence
\[
\begin{aligned}
&\hbar^3\int_{\mathbb R^3}e^{-ip\cdot y}y^\beta
\gamma^\hbar\left(t,x+tp+\frac{\hbar y}{2},x+tp-\frac{\hbar y}{2}\right)dy=i^{|\beta|}(\nabla_p-t\nabla_x)^\beta \Wig[\widetilde\gamma^\hbar(t)](x,p).
\end{aligned}
\]
For $|\alpha|\le m$, we have
\[
\begin{aligned}
&\|x^\alpha\mathcal R^\hbar[V^\hbar;\gamma^\hbar]
                  (t,x+tp,p)\|_{L_z^2}\\
&=\|(x-tp)^\alpha\mathcal R^\hbar[V^\hbar;\gamma^\hbar]
                  (t,x,p)\|_{L_z^2}\\
&=(2\pi)^{3/2}\hbar^2
\left\|(x+it\nabla_y)^\alpha\left[
\mathcal Q^\hbar[V^\hbar(t)](x,y)
\gamma^\hbar\left(t,x+\frac{\hbar y}{2},
                         x-\frac{\hbar y}{2}\right)
\right]\right\|_{L_{x,y}^2}
\end{aligned}
\]
and 
\[
\begin{aligned}
&\|p^\alpha\mathcal R^\hbar[V^\hbar;\gamma^\hbar]
                  (t,x+tp,p)\|_{L_z^2}\\
&=(2\pi)^{\frac{3}{2}}\hbar^2
\left\|(-i\nabla_y)^\alpha\left[
\mathcal Q^\hbar[V^\hbar(t)](x,y)
\gamma^\hbar\left(t,x+\frac{\hbar y}{2},
                         x-\frac{\hbar y}{2}\right)
\right]\right\|_{L_{x,y}^2}.
\end{aligned}
\]
The Leibniz rule yields
\[
\begin{aligned}
&(x+it\nabla_y)^\alpha\left[\mathcal Q^\hbar[V^\hbar(t)](x,y)\gamma^\hbar\left(t,x+\frac{\hbar y}{2},x-\frac{\hbar y}{2}\right)\right]\\
&=\sum_{\beta\le\alpha}\binom{\alpha}{\beta}(it\nabla_y)^{\beta} \mathcal Q^\hbar[V^\hbar(t)](x,y)
(x+it\nabla_y)^{\alpha-\beta}\gamma^\hbar\left(t,x+\frac{\hbar y}{2},x-\frac{\hbar y}{2}\right)
\end{aligned}
\]
and a similar formula for $(-i\nabla_y)^\alpha$ also holds.
Therefore, for $|\alpha|\le m$, by Lemma \ref{lem:Q-derivative-bounds}, 
\begin{align}
&\|x^\alpha\mathcal R^\hbar[V^\hbar;\gamma^\hbar](t,x+tp,p)\|_{L_z^2}
+\|p^\alpha\mathcal R^\hbar[V^\hbar;\gamma^\hbar](t,x+tp,p)\|_{L_z^2} \nonumber\\
&\lesssim_m\hbar^2\sum_{\beta\le\alpha}
\bigg(|t|^{|\beta|}\left\|\partial_y^\beta \mathcal Q^\hbar[V^\hbar(t)](x,y)(x+it\nabla_y)^{\alpha-\beta}\gamma^\hbar\left(t,x+\frac{\hbar y}{2},x-\frac{\hbar y}{2}\right)\right\|_{L_{x,y}^2}\nonumber\\
&\qquad \qquad \qquad  +\left\|\partial_y^\beta \mathcal Q^\hbar[V^\hbar(t)](x,y)(-i\nabla_y)^{\alpha-\beta}\gamma^\hbar\left(t,x+\frac{\hbar y}{2},x-\frac{\hbar y}{2}\right)\right\|_{L_{x,y}^2}\bigg) \nonumber\\
&\lesssim_m \hbar^5 \|\nabla_x^3 V^\hbar(t)\|_{L^\infty_x} \sum_{\beta\le\alpha}\bigg(|t|^{|\beta|}\left\||y|^{3-|\beta|}(x+it\nabla_y)^{\alpha-\beta}\gamma^\hbar\left(t,x+\frac{\hbar y}{2},x-\frac{\hbar y}{2}\right)\right\|_{L_{x,y}^2}\nonumber\\
&\qquad \qquad \qquad +\left\||y|^{3-|\beta|}(-i\nabla_y)^{\alpha-\beta}\gamma^\hbar\left(t,x+\frac{\hbar y}{2},x-\frac{\hbar y}{2}\right)\right\|_{L_{x,y}^2}\bigg). \label{eq:no derivative 1}
\end{align}
We have
\begin{align}
&\left\||y|^{3-|\beta|}(x+it\nabla_y)^{\alpha-\beta}\gamma^\hbar\left(t,x+\frac{\hbar y}{2},x-\frac{\hbar y}{2}\right)\right\|_{L_{x,y}^2}\nonumber\\
&\lesssim \sum_{|\beta'|\le 3-|\beta|}
\left\|y^{\beta'}(x+it\nabla_y)^{\alpha-\beta}\gamma^\hbar\left(t,x+\frac{\hbar y}{2},x-\frac{\hbar y}{2}\right)\right\|_{L_{x,y}^2}\nonumber\\
&=\frac{1}{(2\pi)^{3/2}\hbar^3}
\sum_{|\beta'|\le 3-|\beta|}
\left\|\pl_p^{\beta'}\bigl[(x-tp)^{\al-\be}\Wig[\gamma^\hbar(t)]\bigr]\right\|_{L_z^2}\nonumber\\
&=\frac{1}{(2\pi)^{3/2}\hbar^3}
\sum_{|\beta'|\le 3-|\beta|}
\left\|(\pl_p - t\pl_x)^{\beta'}\bigl[x^{\al-\be}\Wig[\widetilde\gamma^\hbar(t)]\bigr]\right\|_{L_z^2}\nonumber\\
&\lesssim_m\hbar^{-3}\langle t\rangle^{3-|\beta|}\|\Wig[\widetilde\gamma^\hbar(t)]\|_{W_m^{3-|\beta|,2}}. \label{eq:no derivative 2}
\end{align}
The same estimate holds with $(x+it\nabla_y)^{\alpha-\beta}$
replaced by $(-i\nabla_y)^{\alpha-\beta}$.
Combining \eqref{eq:no derivative 1} and \eqref{eq:no derivative 2}, we obtain \eqref{eq:no derivative}.

The calculation in \eqref{eq:no derivative 2} also holds with $3-|\beta|$ replaced by any $j\in\{0,1,2,3\}$. Using \eqref{eq:Q-first-order-bounds} in the same Leibniz expansion, the terms with $|\beta|=0,1$ are bounded by the first term on the right-hand side of \eqref{eq:first-order-remainder-no-derivative}. For $2\leq|\beta|\leq m$, the bound for $\partial_y^\beta\mathcal Q^\hbar$ and the kernel factor $\hbar^{-3}$ give $\hbar^{|\beta|-1}\langle t\rangle^{|\beta|}\|\nabla_x^{|\beta|}V^\hbar(t)\|_{L_x^\infty}$, with no profile derivatives. Summing these terms proves \eqref{eq:first-order-remainder-no-derivative}.

\noindent \textbf{Step 3: Heat regularization.}
For the fixed $t$ and $V^\hbar(t)$, apply \eqref{eq:cubic-profile-remainder-density} and \eqref{eq:first-order-profile-remainder-density}, respectively, to the two parts of the decomposition
\[
\Wig[\widetilde\gamma^\hbar(t)]
=e^{\hbar^2\Delta_z}\Wig[\widetilde\gamma^\hbar(t)]
+(1-e^{\hbar^2\Delta_z})\Wig[\widetilde\gamma^\hbar(t)].
\]
By linearity in the profile input and Lemma~\ref{lem:heat-regularized-Wigner} below,
\begin{align*}
&\|\mathcal R^\hbar[V^\hbar;\gamma^\hbar](t,x+tp,p)\|_{W_\sigma^{2,2}}\\
&\lesssim_{a,\epsilon}\frac{\eta_*}{\langle t\rangle^a}
\Bigl(\hbar^2\|e^{\hbar^2\Delta_z}\Wig[\widetilde\gamma^\hbar(t)]\|_{W_\sigma^{5,2}}+\|(1-e^{\hbar^2\Delta_z})\Wig[\widetilde\gamma^\hbar(t)]\|_{W_\sigma^{3,2}}\Bigr)\\
&\lesssim_{a,\epsilon}\frac{\hbar^2\eta_*}{\langle t\rangle^a}\|\widetilde\gamma^\hbar(t)\|_{\mathfrak{W}_{\sigma}^{5,2}}.
\end{align*}
This proves the lemma.
\end{proof}

\begin{lemma}[Heat-regularized Wigner estimates]\label{lem:heat-regularized-Wigner}
Let $n$ be a nonnegative integer, $0<\hb\leq1$, and $0\leq\sigma\leq4$. Then the following estimates hold:
\begin{align*}
\|e^{\hb^2\Delta_z}\Wig[A]\|_{W_\sigma^{n,2}}
&\lesssim_{n,\sigma}\|A\|_{\mathfrak{W}_{\sigma}^{n,2}},\\
\|(1-e^{\hb^2\Delta_z})\Wig[A]\|_{W_\sigma^{n,2}}
&\lesssim_{n,\sigma}\hb^2\|A\|_{\mathfrak{W}_{\sigma}^{n+2,2}},
\end{align*}
where the implicit constants are independent of $\hb$.
\end{lemma}

\begin{proof}
Since $\pl_z^\alpha\Wig[A]=\Wig[\bna_z^\alpha A]$ and $\pl_z^\alpha$ commutes with the heat semigroup, it suffices to prove both estimates for $n=0$. Moreover, $\langle x\rangle^\sigma+\langle p\rangle^\sigma\sim\langle z\rangle^\sigma$, and the Fourier symmetry
\[
\Wig[A](x,p)=\Wig[\mathcal F_\hb A\mathcal F_\hb^{-1}](p,-x),
\]
where $
(\mathcal F_\hb u)(\xi):=\frac{1}{(2\pi\hb)^{\frac32}}
\int_{\R^3}u(x)e^{-\frac{ix\cdot\xi}{\hb}}dx$ is the unitary semiclassical Fourier transform, interchanges the position and momentum weights and preserves the quantum Sobolev norm. Thus, it is enough to prove
\begin{align}
\|\langle x\rangle^\sigma e^{\hb^2\Delta_z}\Wig[A]\|_{L_z^2}
&\lesssim_\sigma \|A\|_{\mathfrak W_\sigma^{0,2}},
\label{eq:heat-direct-full-smoothing}\\
\|\langle x\rangle^\sigma(1-e^{\hb^2\Delta_z})\Wig[A]\|_{L_z^2}
&\lesssim_\sigma \hb^2\|A\|_{\mathfrak W_\sigma^{2,2}}.
\label{eq:heat-direct-position-complement}
\end{align}
We claim that both bounds can be further reduced to
\begin{equation}\label{eq:heat-direct-position-bounds}
\begin{aligned}
\|\langle x\rangle^\sigma e^{\hb^2\Delta_p}\Wig[A]\|_{L_z^2}
&\lesssim_\sigma
\|\langle x\rangle^{\frac{\sigma}{2}}A\langle x\rangle^{\frac{\sigma}{2}}\|_{\mathfrak L^2},\\
\|\langle x\rangle^\sigma(1-e^{\hb^2\Delta_p})\Wig[A]\|_{L_z^2}
&\lesssim_\sigma \hb^2\sum_{j=1}^3
\|\langle x\rangle^{\frac{\sigma}{2}}\bna_{p_j}^2A\langle x\rangle^{\frac{\sigma}{2}}\|_{\mathfrak L^2}.
\end{aligned}
\end{equation}
Indeed, the Gaussian heat kernel has uniformly bounded moments of order $\sigma$ for $0<s\leq1$, so weighted Young's inequality gives
\begin{equation}\label{eq:heat-weighted-classical-young}
\|\langle x\rangle^\sigma e^{s\Delta_x}F\|_{L_z^2}
\lesssim_\sigma \|\langle x\rangle^\sigma F\|_{L_z^2}.
\end{equation}
Since $e^{\hb^2\Delta_z}=e^{\hb^2\Delta_x}e^{\hb^2\Delta_p}$, this yields \eqref{eq:heat-direct-full-smoothing} from the first bound in \eqref{eq:heat-direct-position-bounds}. For \eqref{eq:heat-direct-position-complement}, write
\[
1-e^{\hb^2\Delta_z}
=(1-e^{\hb^2\Delta_p})
-\hb^2\left(\int_0^1 e^{\theta\hb^2\Delta_x}d\theta\right)e^{\hb^2\Delta_p}\Delta_x.
\]
The second bound in \eqref{eq:heat-direct-position-bounds} controls the first term. For the integral term, we use \eqref{eq:heat-weighted-classical-young} uniformly in $\theta$ and apply the first bound in \eqref{eq:heat-direct-position-bounds} to each $\bna_{x_j}^2 A$, using $\Delta_x\Wig[A]=\sum_{j=1}^3\Wig[\bna_{x_j}^2 A]$.

It remains to prove \eqref{eq:heat-direct-position-bounds}. Indeed, in the definition of $\Wig[A]$, the operator $e^{\hb^2\Delta_p}$ multiplies $e^{-\frac{i}{\hb}y\cdot p}$ by $e^{-|y|^2}$. Thus, by Plancherel's identity in $p$ and the change of variables $(\tilde{x},\tilde{x}')=(x+\frac{y}{2},x-\frac{y}{2})$,
\[
\|\langle x\rangle^\sigma e^{\hb^2\Delta_p}\Wig[A]\|_{L_z^2}
=(2\pi\hb)^{\frac32}
\left\|
\left\langle\frac{\tilde{x}+\tilde{x}'}{2}\right\rangle^\sigma
e^{-|\tilde{x}-\tilde{x}'|^2}A(\tilde{x},\tilde{x}')
\right\|_{L_{\tilde{x},\tilde{x}'}^2}.
\]
For $1-e^{\hb^2\Delta_p}$, the same formula holds with $e^{-|\tilde{x}-\tilde{x}'|^2}$ replaced by $1-e^{-|\tilde{x}-\tilde{x}'|^2}$. We set $d=\tilde{x}-\tilde{x}'$. Since $\langle \tilde{x}\rangle, \langle \tilde{x}'\rangle\leq(1+|d|)\min\{\langle \tilde{x}\rangle,\langle \tilde{x}'\rangle\}$, we have
\[
\left\langle\frac{\tilde{x}+\tilde{x}'}{2}\right\rangle^\sigma
\lesssim_\sigma
\langle \tilde{x}\rangle^{\frac{\sigma}{2}}\langle \tilde{x}'\rangle^{\frac{\sigma}{2}}
\langle d\rangle^{\frac{\sigma}{2}}.
\]
The factor $\langle d\rangle^{\frac{\sigma}{2}}e^{-|d|^2}$ is bounded, which proves the first estimate in \eqref{eq:heat-direct-position-bounds}. For the second, $0\leq\sigma\leq4$ gives
\[
\langle d\rangle^{\frac{\sigma}{2}}(1-e^{-|d|^2})\lesssim_\sigma |d|^2.
\]
Since $d_j^2A(\tilde{x},\tilde{x}')=-\hb^2(\bna_{p_j}^2A)(\tilde{x},\tilde{x}')$, the second estimate follows as well.
\end{proof}

\begin{remark}[Regularization scale and quantum derivatives]\label{rem:heat-Husimi-scale}
Applying the unregularized Wigner estimate at the beginning of this section with $j=5$ directly to \eqref{eq:cubic-profile-remainder-density} would use quantum derivatives through order seven. The heat time $\hbar^2$ used here corresponds to a Gaussian width of order $\hbar$, which is narrower in the semiclassical regime than the width of order $\sqrt{\hbar}$ in the standard Husimi transform, whose heat time is $\hbar/4$; see \cite[Section~3.3]{Lafleche 2024}. At the Husimi scale, an analogous argument using the quadratic remainder bound for the heat complement gives an $O(\hbar^2)$ estimate with six quantum derivatives. The finer heat scale used here reduces the required order to five.
\end{remark}

\begin{proof}[Proof of Proposition~\ref{prop:density-comparison-initial-Wigner}]

Since the Wigner transform preserves the spatial density, we have
\[
\rho_{\gamma^\hbar}^\hbar(t)-\rho_f(t)=\rho_{(f_{\mathrm{wig}}^\hbar-f)(t)}=\rho_{(\Phi_t^{\textup{free}})_\#(g_{\mathrm{wig}}^\hbar-g)(t)},
\]
where
$$
g_{\mathrm{wig}}^\hbar(t,x,p):=f_{\mathrm{wig}}^\hbar(t,x+tp,p)\quad\textup{and}\quad g(t,x,p):=f(t,x+tp,p).
$$
Note that both $f_{\mathrm{wig}}^\hbar(t)$ and $f(t)$ have the characteristic representations
$$
f_{\mathrm{wig}}^\hbar(t)=(\Phi_t^\hbar)_\#f_{\mathrm{wig}}^\hbar(0)-i\int_0^t(\Phi_t^\hbar)_\#((\Phi_{t_1}^\hbar)^{-1})_\#\mathcal{R}^\hbar[V^\hbar;\gamma^\hbar](t_1)dt_1
$$
and $f(t)=(\Phi_t)_\#f_0$. Consequently, by the definition of the classical wave operator (see \eqref{eq: finite-time wave operator definition}), we have
\begin{equation}\label{eq: difference between }
\begin{aligned}
(g_{\mathrm{wig}}^\hbar-g)(t)&=(\mathcal{W}_t^\hbar)_\#\big(f_{\mathrm{wig}}^\hbar(0)-f_0\big)+\big((\mathcal{W}_t^\hbar)_\#f_0-(\mathcal{W}_t)_\#f_0\big)\\
&\quad-i\int_0^t(\mathcal{W}_t^\hbar)_\#((\mathcal{W}_{t_1}^\hbar)^{-1})_\#\big(\mathcal{R}^\hbar[V^\hbar;\gamma^\hbar](t_1,x+t_1p,p)\big)dt_1.
\end{aligned}
\end{equation}

Hence, applying the density bounds for the free flows (Lemma \ref{lem:mixed-embedding-r-density}), we obtain
\[
\begin{aligned}
\mathfrak{X}(t)&:=\langle t\rangle^{1+a+\epsilon}\|\rho_{\gamma^\hbar}^\hbar(t)-\rho_f(t)\|_{L_x^r}
+\langle t\rangle^{2-a-\epsilon}\|\rho_{\gamma^\hbar}^\hbar(t)-\rho_f(t)\|_{L_x^{r'}}\\
&=\langle t\rangle^{1+a+\epsilon}\|\rho_{(\Phi_t^{\textup{free}})_\#(g_{\mathrm{wig}}^\hbar-g)(t)}\|_{L_x^r}
+\langle t\rangle^{2-a-\epsilon}\|\rho_{(\Phi_t^{\textup{free}})_\#(g_{\mathrm{wig}}^\hbar-g)(t)}\|_{L_x^{r'}}\\
&\lesssim\|(g_{\mathrm{wig}}^\hbar-g)(t)\|_{L_x^1(L_p^r\cap L_p^{r'})} + \|(g_{\mathrm{wig}}^\hbar-g)(t)\|_{L_p^1(L_x^r\cap L_x^{r'})} \\
&\lesssim \mathscr{A} + \mathscr{B} + \mathscr{C},
\end{aligned}
\]
where
\[
\left\{\begin{aligned}
\mathscr{A}
&=\big\|(\mathcal{W}_t^\hbar)_\#(f_{\mathrm{wig}}^\hbar(0)-f_0)\big\|_{W_\sigma^{a-\frac{1}{2}+\epsilon,2}},\\
\mathscr{B}
&=\big\|\langle z\rangle^\sigma
\bigl((\mathcal{W}_t^\hb)_\#f_0-(\mathcal{W}_t)_\#f_0\bigr)\big\|_{L_z^r \cap L_z^{r'}},\\
\mathscr{C}
&=\int_0^t\big\|(\mathcal{W}_t^\hbar)_\#((\mathcal{W}_{t_1}^\hbar)^{-1})_\#\big(\mathcal{R}^\hbar[V^\hbar;\gamma^\hbar](t_1,x+t_1p,p)\big)\big\|_{W_\sigma^{2,2}}dt_1.
\end{aligned}\right.
\]
For $\mathscr A$ and $\mathscr C$, we use
\[
\|F\|_{L_x^1(L_p^r\cap L_p^{r'})}
+\|F\|_{L_p^1(L_x^r\cap L_x^{r'})}
\lesssim \|F\|_{W_\sigma^{a-\frac{1}{2}+\epsilon,2}}.
\]
Indeed, since $\sigma>\frac32$, Cauchy--Schwarz in $x$ and
$H^{a-\frac{1}{2}+\epsilon}(\R_p^3)\hookrightarrow L_p^r$ give
\[
\|F\|_{L_x^1L_p^r}
\lesssim \|\langle z\rangle^\sigma F\|_{L_x^2 H_p^{a-\frac{1}{2}+\epsilon}}
\leq \|\langle z\rangle^\sigma F\|_{H_z^{a-\frac{1}{2}+\epsilon}}.
\]
For $r'$, use H\"older's inequality with
$\langle x\rangle^{\frac32+\frac\epsilon2}\langle p\rangle^{a-\frac{1}{2}+\frac{3\epsilon}{2}}
\leq\langle z\rangle^\sigma$, since $a-\frac{1}{2}+\epsilon=\frac{3}{r'}-\frac32$.
The estimates with $x$ and $p$ exchanged follow in the same way. For $\mathscr C$, we also use $W_\sigma^{2,2}\hookrightarrow W_\sigma^{a-\frac{1}{2}+\epsilon,2}$.
On the other hand, for $\mathscr{B}$, by H\"older's inequality,
\[
\|F\|_{L_x^1(L_p^r\cap L_p^{r'})}\lesssim\|\langle x\rangle^\si F\|_{L_z^r \cap L^{r'}_z}
\]
and the same bound holds with $x$ and $p$ exchanged.

The wave operators and their inverses are bounded on $W_\sigma^{0,2}$
by volume preservation and $\langle\mathcal W_t^\hbar(z)\rangle\sim\langle z\rangle$.
Interpolating this bound with Lemma~\ref{lem:weighted bound for classical wave operator}
gives boundedness on $W_\sigma^{u,2}$ for $0\leq u\leq2$:
multiplication by $\langle z\rangle^\sigma$ identifies the endpoint spaces
with $L^2$ and $H^2$, up to equivalent norms.
In particular, for $\mathscr A$,
\[
\mathscr{A}\lesssim\|f_{\mathrm{wig}}^\hbar(0)-f_0\|_{W_\si^{a-\frac{1}{2}+\epsilon,2}}.
\]
For $\mathscr{C}$, by Lemmas \ref{lem:weighted bound for classical wave operator}, \ref{lem:weighted-remainder-density}, and the estimate \eqref{eq:density-comparison-quantum-assumption}, we obtain
\[
\mathscr{C}\lesssim\int_0^t\big\|\mathcal{R}^\hbar[V^\hbar;\gamma^\hbar](t_1,x+t_1p,p)\big\|_{W^{2,2}_\si}dt_1
\lesssim\int_0^\infty\frac{\hbar^2\eta_*^2}{\langle t_1\rangle^a}dt_1\lesssim\hbar^2\eta_*^2.
\]
To estimate $\mathscr B$, we first use the fundamental theorem of calculus for smooth $f_0$. The uniform change of variables below then extends the estimate to the stated weighted Sobolev data by approximation. For smooth data,
$$
\begin{aligned}
(\mathcal{W}_t^\hbar)_\#f_0(z)-(\mathcal{W}_t)_\#f_0(z)&=f_0\big((\mathcal{W}_t^\hbar)^{-1}(z)\big)-f_0\big((\mathcal{W}_t)^{-1}(z)\big)\\
&=\Bigg\{\int_0^1(\nabla_z f_0)\Big(\theta(\mathcal{W}_t^\hbar)^{-1}(z)+(1-\theta)(\mathcal{W}_t)^{-1}(z)\Big)d\theta\Bigg\}\\
&\qquad\cdot\big((\mathcal{W}_t^\hbar)^{-1}(z)-(\mathcal{W}_t)^{-1}(z)\big).
\end{aligned}
$$
Hence, we obtain
\[
\begin{aligned}
\mathscr{B}&\leq\int_0^1\Big\|\langle z\rangle^\sigma (\nabla_z f_0)\Big(\theta(\mathcal{W}_t^\hbar)^{-1}(z)+(1-\theta)(\mathcal{W}_t)^{-1}(z)\Big)\Big\|_{L_z^r\cap L^{r'}_z}d\theta\\
&\qquad\cdot\big\|(\mathcal{W}_t^\hbar)^{-1}(z)-(\mathcal{W}_t)^{-1}(z)\big\|_{C_z}.
\end{aligned}
\]
Indeed, by Lemma \ref{lemma: wave operator bound}, $(\mathcal{W}_t^\hbar)^{-1}(z)$ is uniformly Lipschitz, so
$$
\begin{aligned}
\big\|(\mathcal{W}_t^\hbar)^{-1}(z)-(\mathcal{W}_t)^{-1}(z)\big\|_{C_z}&=\big\|(\mathcal{W}_t^\hbar)^{-1}\big(\mathcal{W}_t(z)\big)-z\big\|_{C_z}\\
&=\big\|(\mathcal{W}_t^\hbar)^{-1}\big(\mathcal{W}_t(z)\big)-(\mathcal{W}_t^\hbar)^{-1}\big(\mathcal{W}_t^\hbar(z)\big)\big\|_{C_z}\\
&\leq2\|\mathcal{W}_t(z)-\mathcal{W}_t^\hbar(z)\|_{C_z}.
\end{aligned}
$$
On the other hand, for the integral term, we set
$$
\tilde{z}=\theta(\mathcal{W}_t^\hbar)^{-1}(z)+(1-\theta)(\mathcal{W}_t)^{-1}(z).
$$
Then, by Lemma \ref{lemma: wave operator bound} and Proposition~\ref{prop:classical-dynamics-for-comparison}, we have $|z-\tilde{z}|+\|\nabla_z\tilde{z}-\mathbb{I}_6\|\lesssim\eta_*$. For sufficiently small $\eta_*$, the contraction argument in Appendix~\ref{app:classical-dynamics} shows that $z\mapsto\tilde z$ is a global bi-Lipschitz $C^1$ diffeomorphism, with Jacobian determinant uniformly bounded away from zero. The displacement bound gives $\langle z\rangle^\sigma\sim\langle\tilde z\rangle^\sigma$, so changing variables in the norm, we obtain
\begin{equation}\label{eq: density convergence proof B term}
\mathscr{B}
\lesssim\big\|\langle z\rangle^\si(\nabla_z f_0)\big\|_{L_z^r \cap L^{r'}_z}\|\mathcal{W}_t^\hbar-\mathcal{W}_t\|_{C_z}.
\end{equation}
Consequently, we prove that
\begin{equation}\label{eq:density-comparison-before-Gronwall}
\mathfrak{X}(t)
\lesssim\|f_{\mathrm{wig}}^\hbar(0)-f_0\|_{W_\si^{a-\frac{1}{2}+\epsilon,2}}+\hbar^2\eta_*^2+\eta_*\|\mathcal{W}_t^\hbar-\mathcal{W}_t\|_{C_z}.
\end{equation}

In \eqref{eq:density-comparison-before-Gronwall}, it remains to estimate $\|\mathcal{W}_t^\hbar-\mathcal{W}_t\|_{C_z}$. Indeed, subtracting the integral representations for $\mathcal{W}_t^\hbar$ and $\mathcal{W}_t$ (see \eqref{eq: finite-time wave operator definition, integral form}),
$$
\begin{aligned}
&\mathcal{W}_t^\hbar(z)-\mathcal{W}_t(z)\\
&=\int_0^t\begin{bmatrix}-t_1\mathbb I_3\\ \mathbb I_3\end{bmatrix}\Big\{(\mathbf E^\hbar-\mathbf E)(t_1,\Phi_{t_1;1}^\hbar(z))+\mathbf E(t_1,\Phi_{t_1;1}^\hbar(z))-\mathbf E(t_1,\Phi_{t_1;1}(z))\Big\}dt_1.
\end{aligned}
$$
For $\mathbf E(t_1,\Phi_{t_1;1}^\hbar(z))-\mathbf E(t_1,\Phi_{t_1;1}(z))$, we use the mean-value theorem and expand $\Phi_{t_1;1}^\hbar=\mathcal{W}_{t_1;1}^\hbar+t_1\mathcal{W}_{t_1;2}^\hbar$. Then, applying the force-field bound $\|\nabla_x\mathbf E(t_1)\|_{L_x^\infty}\lesssim\frac{\eta_*}{\langle t_1\rangle^{a+2}}$ (see \eqref{eq: decay of Vlasov potential}), we obtain
$$
\|\mathcal{W}_t^\hbar-\mathcal{W}_t\|_{C_z}\lesssim\int_0^t\langle t_1\rangle\|(\mathbf E^\hbar-\mathbf E)(t_1)\|_{L_x^\infty}dt_1+\int_0^t\frac{\eta_*}{\langle t_1\rangle^a}\|\mathcal{W}_{t_1}^\hbar-\mathcal{W}_{t_1}\|_{C_z}dt_1.
$$
Hence, by Gr\"onwall's inequality and $a>1$,
$$
\|\mathcal{W}_t^\hbar-\mathcal{W}_t\|_{C_z}\lesssim\int_0^t\langle t_1\rangle\|(\mathbf E^\hbar-\mathbf E)(t_1)\|_{L_x^\infty}dt_1.
$$
Applying Lemma~\ref{lem:convolution I} to the density difference and using the definition of $\mathfrak X(t)$, we obtain
\begin{equation}\label{eq: interpolation inequality for force fields}
\|\mathbf E^\hbar(t)-\mathbf E(t)\|_{L_x^\infty}\lesssim \frac{\mathfrak X(t)}{\langle t\rangle^{a+1}}.
\end{equation}
Consequently,
$$
\|\mathcal{W}_t^\hbar-\mathcal{W}_t\|_{C_z}\lesssim\int_0^t\frac{1}{\langle t_1\rangle^a}\mathfrak{X}(t_1)dt_1.
$$
Substituting this estimate into \eqref{eq:density-comparison-before-Gronwall} and applying Gr\"onwall's inequality, we prove \eqref{eq:density-comparison-weighted-r}.
\end{proof}

% \begin{remark}[Weight and regularity]
% The mixed-norm estimates in the proof of Proposition~\ref{prop:density-comparison-initial-Wigner} hold with any radial-weight exponent strictly greater than $1+a+\epsilon$. The endpoint is not included in the weighted Cauchy--Schwarz argument. If $3a+4\epsilon\leq4$, then
% \[
% \frac{5}{2}-a-\epsilon\geq\frac{1+a+2\epsilon}{2}.
% \]
% The proof of Lemma~\ref{lem:fractional-weighted-Wigner-density} then works with final kernel order five instead of six. Since $0<\hbar\leq1$, both terms are controlled by the fifth-order operator norm. In this range, the sixth-order term may therefore be omitted from \eqref{eq:density-comparison-quantum-assumption} and \eqref{eq:weighted-remainder-density}, and Theorem~\ref{th:uniform decay of NLH} with $n=5$ suffices for the required quantum bounds.
% \end{remark}

\begin{remark}[Cubic cancellation and the convergence rate]
\label{rem:cubic-remainder-rate}
The second-order Taylor estimates in \cite[Proposition~4.7]{Lafleche Saffirio 2023} and \cite[Eq.~(23)]{Chong et al 2023} yield an $O(\hbar)$ dynamical remainder. Under the stronger regularity assumptions used here, the centered-difference cancellation in Lemma~\ref{lem:Q-derivative-bounds} yields an additional factor of $\hbar$. The resulting comparison is the initial Wigner discrepancy plus $O(\hbar^2)$; the full rate is therefore $O(\hbar^2)$ when the initial discrepancy has that order in $W_\sigma^{a-\frac12+\epsilon,2}$.
\end{remark}

\subsection{Uniform-in-time convergence and comparison of scattering states (Proof of Theorem~\ref{thm: main theorem})}
\label{sec: completion of the proof of the main theorem}

The density estimate~\eqref{eq:uniform-density-comparison-initial-data} follows from \eqref{eq:density-comparison-weighted-r} by the definition of $\mathcal{Y}^{0,r}$.

To prove \eqref{eq:uniform-Wigner-comparison-initial-data}, we use \eqref{eq: difference between } and the volume-preserving property of the free shear and the classical wave operators to obtain
\[
\begin{aligned}
\|(f_{\mathrm{wig}}^\hbar-f)(t)\|_{L_z^2}&\leq\|f_{\mathrm{wig}}^\hbar(0)-f_0\|_{L_z^2}+\|(\mathcal{W}_t^\hbar)_\#f_0-(\mathcal{W}_t)_\#f_0\|_{L_z^2}\\
&\quad+\int_0^\infty\|\mathcal{R}^\hbar[V^\hbar;\gamma^\hbar](t_1)\|_{L_z^2}dt_1.
\end{aligned}
\]
By Lemma~\ref{lem:weighted-remainder-density}, \eqref{eq:density-comparison-quantum-assumption}, and $a>1$,
\[
\int_0^\infty\|\mathcal{R}^\hbar[V^\hbar;\gamma^\hbar](t_1)\|_{L_z^2}dt_1\lesssim\int_0^\infty\frac{\hbar^2\eta_*^2}{\langle t_1\rangle^a}dt_1\lesssim\hbar^2\eta_*^2.
\]
On the other hand, repeating the estimate for $\mathscr{B}$ in the proof of Proposition~\ref{prop:density-comparison-initial-Wigner} (see \eqref{eq: density convergence proof B term}) gives
\[
\|(\mathcal{W}_t^\hbar)_\#f_0-(\mathcal{W}_t)_\#f_0\|_{L_z^2}\lesssim\|\nabla_z f_0\|_{L_z^2}\|\mathcal{W}_t^\hbar-\mathcal{W}_t\|_{C_z}.
\]
The wave-operator comparison in that proof, together with \eqref{eq: interpolation inequality for force fields}, \eqref{eq:density-comparison-weighted-r}, and $a>1$, yields
\[
\begin{aligned}
\|\mathcal{W}_t^\hbar-\mathcal{W}_t\|_{C_z}&\lesssim\int_0^t\langle t_1\rangle\|\mathbf E^\hbar(t_1)-\mathbf E(t_1)\|_{L_x^\infty}dt_1\\
&\lesssim\|\mathbf{Wig}^\hbar[\gamma_0^\hbar]-f_0\|_{W_\si^{a-\frac{1}{2}+\epsilon,2}}+\hbar^2\eta_*^2.
\end{aligned}
\]
Since the classical initial-data assumption gives $\|\nabla_z f_0\|_{L_z^2}\lesssim\eta_*$, combining these estimates gives
\[
\sup_{t\geq0}\|(f_{\mathrm{wig}}^\hbar-f)(t)\|_{L_z^2}
\lesssim\|\mathbf{Wig}^\hbar[\gamma_0^\hbar]-f_0\|_{W_\si^{a-\frac{1}{2}+\epsilon,2}}+\hbar^2\eta_*^2,
\]
which proves \eqref{eq:uniform-Wigner-comparison-initial-data}.

By \eqref{eq:uniform scattering} in Theorem~\ref{th:uniform decay of NLH} and interpolation between the normalized Schatten norms, $\widetilde\gamma^\hbar(t)\to\gamma_+^\hbar$ in $\mathfrak L^2$ for each fixed $\hbar$. The Wigner--Hilbert--Schmidt isometry and \eqref{eq:shifted-Wigner-kernel-density} therefore yield
\[
f_{\mathrm{wig}}^\hbar(t,x+tp,p)\longrightarrow\mathbf{Wig}^\hbar[\gamma_+^\hbar]\quad\text{in }L_z^2.
\]
Proposition~\ref{prop:classical-dynamics-for-comparison} gives $f(t,x+tp,p)\to f_+$ in $L_z^2$. Since the free shear preserves the $L_z^2$-norm, taking $t\to\infty$ in \eqref{eq:uniform-Wigner-comparison-initial-data} and using the Wigner--Weyl isometry from Remark~\ref{remark: properties of quantization/classification} proves \eqref{eq:scattering-comparison-initial-Wigner}.

\appendix

\section{Classical dynamics under weighted Sobolev assumptions}
\label{app:classical-dynamics}

\begin{proof}[Proof sketch of Proposition~\ref{prop:classical-dynamics-for-comparison}]
We work under the assumptions of the proposition. We adapt the wave-operator arguments of \cite[Sections~3.3 and~4.1]{Hong Pankavich 2025} and the characteristic iteration of \cite[Section~2.1]{Hong Pankavich 2026}, using estimates in $L^r(\R^6)$ and $L^{r'}(\R^6)$.

We first assume that $f_0\geq0$ and $f_0\in C_c^\infty(\mathbb{R}^6)$. Then, by the standard characteristic iteration, there exists a smooth solution $f$, compactly supported in phase space at each time, on a maximal interval $[0,T)$ with $T\in(0,\I]$; see also \cite[Chapter~4]{Glassey}. We set $g(t,x,p):=f(t,x+tp,p)$, which solves the equation
\begin{equation}\label{eq: equation for g(t)}
\pl_tg-t\mathbf E(t,x+tp)\cdot\na_xg+\mathbf E(t,x+tp)\cdot\na_pg=0,
\end{equation}
where $\mathbf E:=-\na_x(w*\rh_f)$, and define
\[
\mathcal M(t):=\sum_{|\alpha|\leq1}\big\|\langle z\rangle^\sigma\pl_z^\alpha g(t)\big\|_{L_z^r\cap L_z^{r'}}.
\]
We claim that for all $0\leq t<T$,
\begin{equation}\label{eq:classical-sobolev-force-decay}
\langle t\rangle^{a+1}\|\mathbf E(t)\|_{L_x^\I}
+\langle t\rangle^{a+2}\|\na_x\mathbf E(t)\|_{L_x^\I}
\lesssim\mathcal M(t).
\end{equation}
Indeed, $\rh_f(t)=\rh_{(\Phi_t^\textup{free})_\#g(t)}$, and integration by parts gives, for $t>0$, 
\[
\na_x\rh_f(t)
=\int_{\R^3}\na_xg(t,\cdot-tp,p)dp
=\frac1t\int_{\R^3}\na_pg(t,\cdot-tp,p)dp.
\]
Hence, applying Lemma~\ref{lem:mixed-embedding-r-density} to $g(t)$ and using $\na_xg(t)$ for $t\leq1$ and $\na_pg(t)$ for $t\geq1$, we obtain, for $q\in\{r,r'\}$,
\[
\|\rh_f(t)\|_{L_x^q}+\langle t\rangle\|\na_x\rh_f(t)\|_{L_x^q}\lesssim
\frac{1}{\langle t\rangle^{3/q'}}
\sum_{|\alpha|\leq1}
\|\pl_z^\alpha g(t)\|_{L_p^1L_x^q\cap L_x^1L_p^q}
\lesssim
\frac{1}{\langle t\rangle^{3/q'}}\mathcal M(t),
\]
where H\"older's inequality is used with weight $\lg z \rg^\si$ and $\sigma>\max\{\frac{3}{r},\frac{3}{r'}\}$ in the last step. To estimate the force, split $\na_xw$ at $R=\langle t\rangle$. The condition $r>\frac{3}{2-a}$ gives
\[
\|\na_xw\|_{L^{r'}(\{|x|\leq R\})}\lesssim R^{\frac{3}{r'}-a-1},\qquad
\|\na_xw\|_{L^r(\{|x|>R\})}\lesssim R^{\frac{3}{r}-a-1}.
\]
Applying H\"older's inequality on the two regions, first to $\mathbf E=-\na_xw*\rh_f$ and then to $\na_x\mathbf E=-\na_xw*\na_x\rh_f$, gives \eqref{eq:classical-sobolev-force-decay}.

To derive the bound for $\mathcal M(t)$, we set
\[
h_\alpha(t,z):=\langle z\rangle^\sigma\pl_z^\alpha g(t,z)
\]
for $|\alpha|\leq1$. Then, by \eqref{eq: equation for g(t)}, we observe that $h_\alpha(t,z)$ solves 
\[
\bigl(\pl_t-t\mathbf E(t,x+tp)\cdot\na_x+\mathbf E(t,x+tp)\cdot\na_p\bigr)h_\alpha=
\frac{\sigma(p-tx)\cdot\mathbf E(t,x+tp)}{\langle z\rangle^2}h_\alpha+R_\alpha,
\]
where $R_0=0$, and for $|\alpha|=1$,
\[
R_\alpha
=
\langle z\rangle^\sigma
\pl_z^\alpha\bigl[\mathbf E(t,x+tp)\bigr]\cdot
\bigl(t\na_xg-\na_pg\bigr).
\]
Hence, by direct calculations, one can show that 
\[
\begin{aligned}
\frac{d}{dt}\|h_\alpha(t)\|_{L_z^q}^q
&=
q\int_{\R^6}
\frac{\sigma(p-tx)\cdot\mathbf E(t,x+tp)}{\langle z\rangle^2}|h_\alpha|^q dz +q\int_{\R^6}|h_\alpha|^{q-2}h_\alpha R_\alpha dz
\\
&\lesssim
\langle t\rangle\|\mathbf E(t)\|_{L_x^\I}\|h_\alpha(t)\|_{L_z^q}^q+
\langle t\rangle^2\|\na_x\mathbf E(t)\|_{L_x^\I}
\|h_\alpha(t)\|_{L_z^q}^{q-1}
\sum_{|\beta|=1}\|h_\beta(t)\|_{L_z^q},
\end{aligned}
\]
where in the first identity, we used that the transport term vanishes, because its vector field has zero phase-space divergence. Consequently, together with \eqref{eq:classical-sobolev-force-decay}, we obtain 
\[
\frac{d}{dt}\mathcal M(t)
\lesssim
\Big(\langle t\rangle\|\mathbf E(t)\|_{L_x^\I}
+\langle t\rangle^2\|\na_x\mathbf E(t)\|_{L_x^\I}\Big)\mathcal M(t)\lesssim \frac{1}{\langle t\rangle^a}\mathcal M(t)^2.
\]
Note also that by \eqref{eq:density-comparison-classical-assumption}, $\mathcal M(0)\lesssim\eta_*$. Since $\langle t\rangle^{-a}$ is integrable for $a>1$, a bootstrap argument gives, for sufficiently small $\eta_*$, 
\[
\sup_{0\leq t<T}\mathcal M(t)\lesssim\eta_*.
\]
If $T<\I$, \eqref{eq:classical-sobolev-force-decay} bounds the force and its first spatial derivatives on $[0,T)$. These bounds control the phase-space support and first derivatives of $f$, allowing continuation beyond $T$, contrary to maximality. Hence $T=\I$, and the preceding estimates hold globally.

Next, we pass to the initial data in the proposition by nonnegative smooth approximation in the weighted $W_z^{1,r}\cap W_z^{1,r'}$-norm. On a fixed interval $[0,S]$, let $g_1,g_2$ be two profiles and set $D(t):=\|\langle z\rangle^\sigma(g_1-g_2)(t)\|_{L_z^r\cap L_z^{r'}}$. Applying the density bound to their difference and splitting $\na_x w$ at radius one gives
\[
\|\mathbf E_1(t)-\mathbf E_2(t)\|_{L_x^\I}\lesssim_S D(t).
\]
The source in the difference of the profile equations is $(\mathbf E_1-\mathbf E_2)(t,x+tp)\cdot(t\na_x-\na_p)g_2$. The uniform first-derivative bound therefore gives $D(t)\leq D(0)+C_S\int_0^t D(t_1)\,dt_1$. Gr\"onwall's inequality yields convergence of the smooth approximations in weighted $L_z^r\cap L_z^{r'}$, uniformly on $[0,S]$. The uniform Sobolev bounds pass to the limit, and the strong convergence of the forces gives the distributional equation. The same difference estimate gives uniqueness in the class of part~\textup{(i)}.

To see continuity in the weighted Sobolev norm, approximate $\na_x w$ in $L_x^{r'}+L_x^r$ by smooth compactly supported kernels. In $\na_x\mathbf E=-\na_xw*\na_x\rh_f$, the uniform $L_x^r\cap L_x^{r'}$ bound on $\na_x\rh_f$ controls the kernel approximation error. For a fixed smooth kernel, move the derivative to the kernel and use strong convergence of the densities. Thus the forces and their first derivatives converge uniformly on $[0,S]\times\R^3$. The characteristic representation and continuity of composition with the resulting $C^1$ flows give the claimed time continuity; see also \cite[Chapter~3]{Bahouri Chemin Danchin 2011}.

The characteristic flow preserves volume because its vector field $(p,\mathbf E(t,x))$ is divergence free. The force estimates prove \eqref{eq: decay of Vlasov potential}, and Lemma~\ref{lemma: scattering of classical wave operator} gives the $C^1$ bounds in part~\textup{(ii)}, together with
\[
\|\mathcal{W}_t^{-1}-\mathcal{W}_\infty^{-1}\|_{C_z}
\lesssim\frac{\eta_*}{\langle t\rangle^{a-1}}.
\]
The characteristic representation gives $g(t)=f_0\circ\mathcal W_t^{-1}$. Set $f_+:=f_0\circ\mathcal W_\infty^{-1}$. Interpolation in \eqref{eq:density-comparison-classical-assumption} yields $\|\na_z f_0\|_{L_z^2}\lesssim\eta_*$. For fixed $t\geq0$, define
\[
\Psi_\theta(z):=(1-\theta)\mathcal{W}_\infty^{-1}(z)+\theta\mathcal{W}_t^{-1}(z),
\qquad 0\leq\theta\leq1.
\]
The uniform first-order bounds allow us to choose $\eta_*$ so that $\|\na_z\Psi_\theta-\mathbb I_6\|_{C_z}\leq\frac12$, with the matrix operator norm, uniformly in $t$ and $\theta$. Consequently, $|\Psi_\theta(z)-\Psi_\theta(z')|\sim |z-z'|$. Surjectivity follows by applying the contraction mapping theorem to $z\mapsto y-(\Psi_\theta(z)-z)$ for each $y\in\R^6$. Thus $\Psi_\theta$ is a global bi-Lipschitz $C^1$ diffeomorphism with $\det\na_z\Psi_\theta(z)\sim 1$. These bounds justify a uniform change of variables when estimating the integral furnished by the fundamental theorem of calculus. Applying this argument first to smooth approximations of $f_0$, and then passing to the limit, we obtain 
\[
\|g(t)-f_+\|_{L_z^2}
\lesssim
\|\na_zf_0\|_{L_z^2}
\|\mathcal{W}_t^{-1}-\mathcal{W}_\infty^{-1}\|_{C_z}
\lesssim\frac{\eta_*^2}{\langle t\rangle^{a-1}}.
\]
This proves part~\textup{(iii)} and completes the sketch.
\end{proof}

\end{document}